\documentclass[11pt,onecolumn]{article}
\usepackage[utf8]{inputenc}
\usepackage{latexsym}
\usepackage{framed,multirow,amsmath,amsthm,amssymb,amsfonts}
\usepackage[normalem]{ulem}
\usepackage{tikz}
\usetikzlibrary{arrows.meta,positioning}
\usepackage{algorithm}
\usepackage{algpseudocode}
\usepackage[caption=false]{subfig}
\usepackage{caption}
\usepackage{booktabs}
\usepackage{graphicx}
\usepackage{newunicodechar}

\usepackage{booktabs}
\usepackage{diagbox}
\usepackage{array} 

\usepackage{tabularx}
\usepackage{array}
\usepackage{makecell}
\usepackage{empheq}
\usepackage{url}
\usepackage{listings}
\usepackage{float}
\usepackage[shortlabels]{enumitem}
\usepackage[dvipsnames]{xcolor}
\usepackage{threeparttable}
\usepackage{mathrsfs}

\usepackage{titlesec}
\titlespacing*{\section}{0pt}{1.6ex}{1ex}
\titlespacing*{\subsection}{0pt}{1.2ex}{0.8ex}
\titlespacing*{\subsubsection}{0pt}{1.0ex}{0.6ex}

\titleformat{\section}
{\normalfont\large\bfseries}
{\thesection}{1em}{}
\titlespacing*{\section}
{0pt}{2.5ex plus 0.5ex minus 0.2ex}{1.2ex plus 0.2ex}

\titleformat{\subsection}
{\normalfont\normalsize\bfseries}
{\thesubsection}{1em}{}
\titlespacing*{\subsection}
{0pt}{2ex plus 0.5ex minus 0.2ex}{0.8ex plus 0.2ex}

\titleformat{\subsubsection}
{\normalfont\normalsize\bfseries}
{\thesubsubsection}{1em}{}
\titlespacing*{\subsubsection}
{0pt}{1.5ex plus 0.5ex minus 0.2ex}{0.5ex plus 0.2ex}

\definecolor{sintefblue}{RGB/cmyk}{0,60,101/1,.57,0,.4}
\definecolor{sintefgrey}{RGB/cmyk}{235,235,230/0,0,0,.1}
\colorlet{sintefgray}{sintefgrey}
\definecolorset{RGB/cmyk}{sintef}{}{lightgreen, 205,250,225/.23, 0,.20, 0;%
                                    green,       20,185,120/.73, 0,.67, 0;%
                                    darkgreen,    0, 70, 40/.93,.43,.92,.52}
\definecolorset{RGB/cmyk}{sintef}{}{yellow, 200,155,20/20, 36,98, 8;%
                                    red,    190, 60,55/19, 86,77, 8;%
                                    lilla,  120,  0,80/48,100,27,31}
\definecolorset{HTML}{sintef}{}{cyan,      22A7E5;%
                                magenta,   EC008C;%
                                lightgrey, D8D0C7}
\colorlet{sinteflightgray}{sinteflightgrey}



\newtheorem{theorem}{Theorem}[section]

\newtheorem{remark}{Remark}[section]

\newtheorem{proposition}{Proposition}[section]

\usepackage{bm}

\newcommand\abs[1]{\left|#1\right|}
\newcommand\norm[1]{\left\lVert#1\right\rVert}
\newcommand{\Ty}{{\bm{y}}}
\newcommand{\T}{\mathrm{T}}
\newcommand{\R}{\mathbb{R}}

\newcommand{\Tz}{{\bm{z}}}

\newcommand{\Tv}{{\bm{v}}}

\newcommand{\Te}{{\bm{e}}}

\newcommand{\Tf}{{\bm{f}}}

\newcommand{\Tg}{{\bm{g}}}
\newcommand{\ds}{\mathrm{d}s}

\newcommand{\grad}{\mathrm{grad}\,}
\newcommand{\hess}{\mathrm{Hess\,}}

\makeatletter
\@addtoreset{equation}{section}
\@addtoreset{figure}{section}
\@addtoreset{table}{section}
\@addtoreset{lemma}{section}
\makeatother

\titleformat{\part}
{\large\bfseries}
{Part \thepart}
{1em}
{}

\definecolor{newcolor}{rgb}{.2,.3,.7}

\definecolor{newred}{rgb}{0.59, 0.0, 0.09}
\definecolor{newblue}{rgb}{.2,.3,.7}
\usepackage[
  colorlinks=true,
  linkcolor=newblue,
  citecolor=newred,
  urlcolor=newblue
]{hyperref}

\begin{document}

\begin{center}
\renewcommand{\thefootnote}{\fnsymbol{footnote}}

{\Large \bf Optimization on Affine-Transversal Hilbert Submanifolds:\\ Part II --- Applications to Inextensible Elastic Rods}\\

\bigskip
\medskip

{\bf Yongcun Song}\footnote{\parbox[t]{15.5cm}{
Division of Mathematical Sciences, School of Physical and Mathematical Sciences,
Nanyang Technological University, 21 Nanyang Link, 637371, Singapore. This author was supported by the Ministry of Education, Singapore, under its Academic Research Fund Tier 1 RG24/26. Email: {\color{newblue}yongcun.song@ntu.edu.sg}}\vspace{0.5em}}
\quad
{\bf Luhao Xue}\footnote{\parbox[t]{15.5cm}{
Department of Mathematics, The University of Hong Kong, Hong Kong, China. This author was supported by the Hong Kong PhD Fellowship Scheme. Email: {\color{newblue}luhxue214@connect.hku.hk}}\vspace{0.5em}}
\quad
{\bf Xiaoming Yuan}\footnote{\parbox[t]{15.5cm}{
Department of Mathematics, The University of Hong Kong, Hong Kong, China. This author was supported by the Croucher Senior Research Fellowship. Email: {\color{newblue}xmyuan@hku.hk}}\vspace{0.5em}}
\quad
{\bf Hangrui Yue}\footnote{\parbox[t]{15.5cm}{
School of Mathematical Sciences, Nankai University, Tianjin 300071, China. This author was supported by the National Natural Science Foundation of
China (No. 12301399) and the Natural Science Foundation of Tianjin (No. 25JCZDJC00970). Email: {\color{newblue}yuehangrui@gmail.com}}}

\bigskip
{\today}

\renewcommand{\thefootnote}{\arabic{footnote}}
\setcounter{footnote}{0}

\end{center}

\bigskip

\noindent\rule{\textwidth}{0.4pt}
\par\vspace{6pt}
\noindent\textbf{Abstract:} We focus on the large-displacement equilibrium problem of inextensible elastic rods and translate the theoretical foundations established in \cite{song2026optimization1} into a concrete and efficient algorithm for a specific optimization problem on a given affine-transversal Hilbert submanifold. A continuous--discrete--algebraic computational paradigm is proposed, and each task needs meticulous design in collaboration with the theory in \cite{song2026optimization1}. In particular, the affine-transversal properties of the submanifold, the constructed projection and retraction, and the projection-induced metric are carried over consistently from function-space theory to the design of finite-element discretizations and solvers for the resulting numerical algebraic systems in finite-dimensional spaces. We show how to design a matrix-form Riemannian trust-region method, and apply it to cantilever and clamped--clamped rod benchmarks for the torsion-free dead-load problem, as well as to illustrative extensions involving nonconservative loading, dynamical problems, and torsional effects. With the theory in \cite{song2026optimization1}, the Riemannian trust-region method preserves feasibility with respect to the discrete constraints, inherits the metric scaling, and implements the associated algebraic operations through explicit matrices. These features make it numerically efficient; fast convergence in millisecond-scale CPU times and robust numerical behavior under mesh refinement are observed in our experiments. Moreover, close agreement with the physically realistic rod configurations is also observed. These encouraging results affirmatively validate the advantages of the theoretical foundations in \cite{song2026optimization1}, particularly the discrete feasibility-preserving feature, for optimization problems on affine-transversal Hilbert submanifolds. It also becomes promising to consider truly real-time algorithms for emerging applications of this kind in industry.
\par\vspace{5pt}
\par\vspace{5pt}
\par\vspace{4pt}
\noindent\rule{\textwidth}{0.4pt}
\par\vspace{12pt}

% 65K10: Numerical optimization and variational techniques

% 90C48: Programming in abstract spaces

% 74K10: Rods, beams, columns, shafts, arches, rings, etc.

% 58B20: Riemannian, Finsler and other geometric structures on infinite-dimensional manifolds

% 58E30: Variational principles in infinite-dimensional spaces

% 74S05: Finite element methods applied to problems in solid mechanics

%%%%
% 65N30: Finite element, Rayleigh--Ritz and Galerkin methods for boundary value problems involving PDEs

\setcounter{tocdepth}{2}

\section{Introduction}\label{sec:intro}

An elastic rod model provides a one-dimensional continuum representation of a slender elastic body whose cross-sectional dimensions are small relative to its length \cite{antman2005nonlinear,audoly2010elasticity}. The rod configuration is described by field variables defined along a one-dimensional material coordinate, with their precise form determined by the kinematic assumptions of the model \cite{antman2005nonlinear,simo1985finite,simo1986three}. Within the broad class of elastic rod models, torsion-free inextensible rod models describe the bending of an arc-length-parameterized centerline \cite{bartels2013simple,bourgat1980large,glowinski1989augmented}, whereas bending--torsion models augment the centerline with directors to represent the orientation and twisting of the cross sections \cite{simo1986three,bartels2020numerical}. More general finite-strain rod models may additionally account for axial extension and transverse shear \cite{simo1985finite,simo1986three}. Independently of these kinematic distinctions, static rod problems may involve prescribed dead loads \cite{bourgat1980large,glowinski1989augmented} or configuration-dependent nonconservative loads \cite{morison1950force,kim2019instability}, while dynamical rod problems additionally incorporate inertia and time evolution \cite{simo1985finite}. Applications of elastic rod models include DNA loops and biological filaments in molecular and cellular biophysics \cite{balaeff2006modeling,bouchiat1998elasticity,qian2008shape}; flexible pipelines \cite{bourgat1980large} and fluid-conveying risers in subsea engineering \cite{kim2019instability}; soft and continuum robots \cite{rucker2011statics,till2019real}; and filamentary objects such as knots, sutures, and hair in computer graphics \cite{bergou2008discrete,daviet2023interactive}. The principal model studied in our work is the static torsion-free inextensible elastic rod under prescribed dead loading.

\subsection{Variational Formulation of Inextensible Elastic Rods}

We consider a static torsion-free inextensible elastic rod of length \(L\), subject to a prescribed dead load and prescribed endpoint positions and tangent directions. Let \(s\in[0,L]\) denote the reference arc-length coordinate, and let \(\bm{y}(s)\in\mathbb{R}^3\) represent the deformed centerline. Throughout, \(\langle\cdot,\cdot\rangle\) and \(|\cdot|\) denote the Euclidean inner product and norm on \(\mathbb R^3\), and \(\mathbb S^2:=\{v\in\mathbb R^3\mid |v|=1\}\). Following the classical variational formulation used in \cite{glowinski1989augmented}, stable configurations are characterized as local minimizers of the total potential energy functional:
\begin{equation}\label{E_f}
    \min_{\bm{y} \in K}\;
    \mathscr{E}(\bm{y}) =
    \frac{1}{2}\int_0^L EI\,|\bm{y}''(s)|^2\,\mathrm{d}s
    - \int_0^L \bm{f}(s)\cdot\bm{y}(s)\,\mathrm{d}s,
\end{equation}
where the admissible set \(K\) and the underlying affine space \(Y\) are defined respectively by
\begin{equation}\label{K_f}
    K =
    \bigl\{\bm{y}\in Y \;\bigm|\; |\bm{y}'(s)|=1
    \text{ for all } s\in[0,L]\bigr\},
\end{equation}
and
\begin{equation}\label{Y_f}
    Y =
    \bigl\{\bm{y}\in H^2(0,L;\mathbb{R}^3) \,\bigm|\,
        \bm{y}(0)=\bm{y}_0,\ \bm{y}'(0)=\bm{e}_0,\
        \bm{y}(L)=\bm{y}_L,\ \bm{y}'(L)=\bm{e}_L
    \bigr\}.
\end{equation}
Here, \(EI>0\) denotes the bending stiffness, with \(E>0\) representing Young's modulus and \(I\) the area moment of inertia. The distributed force \(\bm f\) is modeled as a dead load prescribed independently of the configuration \(\bm y\), ensuring the linearity of the load potential in \eqref{E_f}. The load \(\bm{f}\) belongs to a suitable space ensuring that the load potential is well defined; the precise functional setting is specified in Section~\ref{subsec:reformulation}. The pointwise condition \(|\bm y'(s)|=1\) enforces exact inextensibility along the centerline. The boundary vectors \(\bm y_0,\bm y_L\in\mathbb R^3\) prescribe the endpoint positions, while \(\bm e_0,\bm e_L\in\mathbb R^3\) (with \(|\bm e_0|=|\bm e_L|=1\)) prescribe the endpoint tangent conditions, assuming compatible data such that \(K\neq\emptyset\), which necessitates the geometric condition \(|\bm y_L-\bm y_0|\le L\).

\subsection{Existing Numerical Approaches and Motivation}

The centerline-based problem \eqref{E_f}--\eqref{Y_f} is a classical variational formulation for the equilibrium of torsion-free inextensible elastic rods; a closely related problem is the director-based rod formulation in which the cross-sectional orientation is represented by an \(\mathrm{SO}(3)\)-valued rotation field and the corresponding rotation constraint must be respected \cite{antman2005nonlinear,simo1985finite,simo1986three}. 

Existing methods for centerline-based and director-based formulations can be broadly grouped into three representative categories. The first approach operates in function spaces and uses augmented Lagrangian methods to relax kinematic constraints such as \eqref{K_f} using Lagrange multipliers and quadratic penalties \cite{glowinski1982numerical,glowinski1984numerical}. In this setting, intermediate iterates are generally infeasible, with constraint residuals vanishing only upon asymptotic convergence \cite{bourgat1980large,glowinski1989augmented}. The second approach performs algorithmic design after spatial discretization, and preserves the \(\mathrm{SO}(3)\) rotation constraint through exponential-map updates within Newton-type iterations based on consistently linearized rotational increments \cite{simo1985finite,simo1986three}. The third approach, also formulated after spatial discretization, uses finite-element gradient-flow schemes whose increments satisfy the linearized unit-length constraints at the preceding iterate, without a guarantee of exact feasibility and with control on constraint violation by the time-step sizes \cite{bartels2013simple,bartels2020numerical}.

% The approaches reviewed above have been applied to the numerical solution of elastic rod models. 

For contemporary applications, including emerging problems in industry such as digital twins and large-scale interactive environments, computational demands of rod simulation become particularly pronounced. One representative application is hair simulation, for which assemblies of several thousand elastic rods should be computed in real time \cite{daviet2023interactive}. Digital twins, in turn, use data and simulators for real-time prediction, optimization, monitoring, and control, and therefore require their underlying models to be evaluated and updated rapidly \cite{rasheed2020digital,tao2018digital}. In both settings, rod simulation must strictly satisfy two computational requirements: preservation of the constraints defining admissible rod configurations throughout the iteration \cite{antman2005nonlinear,simo1985finite,simo1986three,bergou2008discrete}, and efficient numerical implementation for large-scale or frequently updated simulations, particularly when real-time performance is sought \cite{daviet2023interactive,rasheed2020digital,tao2018digital}. These demanding requirements make methods in the literature less directly applicable to such large-scale settings. 
Indeed, for an algorithm designed after spatial discretization, as in the second and third approaches above, it may not retain the metric scaling of the underlying function-space problem. Also, for bending-dominated energies, the resulting discrete systems may become increasingly ill-conditioned under mesh refinement, with a corresponding increase in computational cost and runtime \cite{bank1989conditioning,borzi2011computational}. Exact feasibility is also a concern: intermediate iterates of the first approach need not satisfy inextensibility \cite{bourgat1980large}, whereas final iterates of the third approach may retain constraint violations \cite{bartels2013simple,bartels2020numerical}. In both cases, infeasible iterates represent kinematically inadmissible rod configurations and may therefore compromise the physical fidelity of the computed configurations \cite{antman2005nonlinear,panneerselvam2020constrained,jabbarzadeh2020numerical}.

Our goal is to develop an easily implementable and numerically efficient algorithm for \eqref{E_f}--\eqref{Y_f} that could preserve feasibility on the discrete feasible manifold and retain the metric scaling of the model in a function space. We also expect the algorithm to avoid solving increasingly ill-conditioned algebraic systems and exhibit robust numerical behavior under mesh refinement, and its numerical efficiency suggests potential for parallel large-scale implementations. We will demonstrate that the inextensible elastic rod (\ref{E_f})-(\ref{Y_f}) is a special case of the generic optimization model on an affine-transversal Hilbert submanifold considered in \cite{song2026optimization1}, and then show how to translate the theoretical foundations therein into such an algorithm. In our analysis, how the theoretical assertions in \cite{song2026optimization1} lead to feasibility-preserving projection and retraction operators, inherited metric scaling, and a projection-induced metric for efficient algebraic computation will be highlighted.

\subsection{Reformulation of Optimization on an Affine-Transversal Hilbert Submanifold}
\label{subsec:reformulation}
We reformulate the model \eqref{E_f}--\eqref{Y_f} by replacing the centerline with its tangent field, thereby making explicit the distinct geometric roles of the pointwise inextensibility condition as a manifold constraint and the global endpoint-position condition as an affine constraint. Set \(\mathcal{E}:=H^1(0,L;\mathbb R^3)\). By the Sobolev embedding theorem in \cite{adams2003sobolev}, it holds that
\begin{equation}\label{embedding}
    H^1(0,L;\mathbb{R}^3) \hookrightarrow C([0,L];\mathbb{R}^3)\mbox{ continuously.}
\end{equation}
Thus, pointwise constraints and endpoint values are meaningful for elements of \(\mathcal E\).

Introducing the tangent field \(\bm{x}(s) := \bm{y}'(s)\), the centerline is uniquely reconstructed from \(\bm{x}\) via \(\bm{y}(s) = \bm{y}_0 + \int_0^s \bm{x}(t)\,\mathrm{d}t\), since \(\bm{y}(0) = \bm{y}_0\) is prescribed. Under this change of variables, the inextensibility condition \(|\bm{y}'(s)|=1\) becomes \(|\bm{x}(s)|=1\) for all \(s\in[0,L]\), while the endpoint tangent conditions become \(\bm{x}(0)=\bm{e}_0\) and \(\bm{x}(L)=\bm{e}_L\). Since \(\bm{y}(0)=\bm{y}_0\) is incorporated into the reconstruction, the remaining endpoint condition \(\bm{y}(L)=\bm{y}_L\) is equivalent to the global linear constraint
\[
    \int_0^L \bm{x}(s)\,\mathrm{d}s
    = \bm{y}_L-\bm{y}_0.
\]
Setting \(\bm{c}:=\bm{y}_L-\bm{y}_0\in\mathbb{R}^3\) and defining the bounded linear operator \(B:\mathcal{E}\to\mathbb{R}^3\) by
\begin{equation}\label{defn:B application}
B\bm{x}:=\int_0^L\bm{x}(s)\,\mathrm{d}s,
\end{equation}
we introduce
\begin{equation}\label{M}
\mathcal{M}:=\left\{\bm{x}\in\mathcal{E}\;\middle|\;|\bm{x}(s)|=1\ \forall\,s\in[0,L],\quad \bm{x}(0)=\bm{e}_0,\quad \bm{x}(L)=\bm{e}_L\right\},
\end{equation}
and
\begin{equation*}
\mathcal{A}:=\left\{\bm{x}\in\mathcal{E}\;\middle|\;B\bm{x}=\bm{c}\right\}.
\end{equation*}
Under the tangent-field identification \(\bm{x}=\bm{y}'\), the admissible set \(K\) in \eqref{K_f} is represented by
\begin{equation*}
\mathcal{M}^B:=\mathcal{M}\cap\mathcal{A}=\mathcal{M}\cap\left\{\bm{x}\in\mathcal{E}\mid B\bm{x}=\bm{c}\right\}.
\end{equation*}
By \eqref{embedding} and the smoothness of \(\mathbb{S}^2\), the set \(\mathcal{M}\) is a smooth embedded Hilbert submanifold of \(\mathcal{E}\) \cite{ebin1970groups, lang2012fundamentals}. The affine-transversal structure of \(\mathcal{M}^B\) for the present rod model is verified in the nondegenerate regime \(|\bm y_L-\bm y_0|<L\) later in Section~\ref{subsec:MB_geometry}.

For the objective functional, define the Volterra operator \(C : \mathcal{E} \to \mathcal{E}\) by 
\begin{equation*}
    (C\bm{x})(s) := \int_0^s \bm{x}(\tau)\,\mathrm{d}\tau
\end{equation*}
so that \(\bm{y} = \bm{y}_0 + C\bm{x}\). Since \(\bm{x}=\bm{y}'\), we have \(\bm{y}''=\bm{x}'\), and the bending energy in \eqref{E_f} can be written in terms of \(\bm{x}'\).

We assume \(\bm f\in\mathcal E^*\) and interpret the dead-load term by means of the Gelfand triple
\[
    \mathcal{E}
    \hookrightarrow L^2(0,L;\mathbb R^3)
    \cong L^2(0,L;\mathbb R^3)^*
    \hookrightarrow \mathcal{E}^*
\]
in \cite{brezis2011functional,lions1972nonhomogeneous}. This setting agrees with the classical integral expression when \(\bm f\in L^2(0,L;\mathbb R^3)\) and also includes weaker loads such as point loads. With \(\bm{y}=\bm{y}_0+C\bm{x}\), the load term is therefore $(\bm{f}, \bm{y})_{\mathcal{E}^*, \mathcal{E}}=(\bm{f}, \bm{y}_0 + C\bm{x})_{\mathcal{E}^*, \mathcal{E}}$. Since \(\bm{y}_0\) is fixed, \((\bm{f}, \bm{y}_0)_{\mathcal{E}^*, \mathcal{E}}\) is constant and may be omitted.

We next make an equivalent modification of the energy in the tangent-field formulation. For any \(\kappa > 0\), the term \(\frac{1}{2}\int_0^L \kappa|\bm{x}(s)|^2\,\mathrm{d}s\) is constant on \(\mathcal{M}^B\) and does not alter the minimizers. Discarding additive constants, we define
\begin{equation*}
J : \mathcal{E} \to \mathbb{R}, \qquad J(\bm{x}) := \frac{1}{2}\int_0^L \left( EI\,|\bm{x}'(s)|^2 + \kappa\,|\bm{x}(s)|^2 \right) \mathrm{d}s - (\bm{f}, C\bm{x})_{\mathcal{E}^*, \mathcal{E}},
\end{equation*}
so that \(J(\bm{x}) = \mathscr{E}(\bm{y}) + \frac{1}{2}\kappa L+(\bm{f}, \bm{y}_0)_{\mathcal{E}^*, \mathcal{E}}\) with \(\bm{x} = \bm{y}'\in\mathcal{M}^B\). Restricting to the feasible set, the rod problem becomes
\begin{equation}\label{Rod optimization problem}
\min_{\bm{x} \in \mathcal{M}^B} J^B(\bm{x}) := J|_{\mathcal{M}^B}(\bm{x}),
\end{equation}
which is the conceptual optimization model on an affine-transversal Hilbert submanifold considered in \cite{song2026optimization1}. 
Note that \(\bm{y} \mapsto \bm{y}'\) is a bijection between the admissible set \(K\) and \(\mathcal{M}^B\), with inverse \(\bm{x} \mapsto \bm{y}_0 + C\bm{x}\), and that \(\mathscr{E}\) and \(J\) differ on \(\mathcal{M}^B\) only by a constant.

\subsection{A Continuous--Discrete--Algebraic Paradigm}
\label{subsec:contributions}

We have just shown that the model \eqref{E_f}--\eqref{Y_f} is a special case of the optimization problem on an affine-transversal Hilbert submanifold \eqref{Rod optimization problem}. Now, we discuss how to translate the theoretical foundations in \cite{song2026optimization1} into a concrete algorithm for solving \eqref{E_f}--\eqref{Y_f}. In \cite{song2026optimization1}, we analytically derive the projection and retraction operators, derivatives of lifted objective functionals, a projection-induced metric, and associated estimates for feasibility-preserving Riemannian algorithms. We also set up the theoretical frameworks for designing Riemannian gradient and trust-region methods with strictly feasible iterates and convergence guarantees. These analytic and geometric properties will be carried over consistently in the algorithmic design for \eqref{E_f}--\eqref{Y_f}. More specifically, the discrete feasibility of iterates is guaranteed by the constructed projection and retraction, mesh-dependent ill-conditioning is alleviated by the inherited ambient metric scaling, and repeated tangent-space Riesz solves are avoided by explicit projection-induced matrix representations. We will discuss how to carry over the affine-transversal structures of the submanifold and the ambient metric consistently from the continuous formulation through finite-element discretization to algebraic implementation. We elaborate on the technical details of each task below.

\emph{(i) Explicit function-space constructions.} Applying the theory in \cite{song2026optimization1} requires not only computable projection and retraction operators, but also uniform operator and derivative estimates on the base manifold $\mathcal{M}$. On \(\mathcal{M}\), we derive explicit projection and retraction operators, establish boundedness and continuity of the projection, and obtain uniform first- and second-order derivative bounds for the retraction on bounded subsets. With \(\bm{P}_{\bm{x}}\) denoting the projection onto \(\T_{\bm{x}}\mathcal{M}\), we then characterize the reduced operator \(L_{\bm{x}}:=B\bm{P}_{\bm{x}}B^*\), verify affine transversality, establish uniform coercivity on bounded subsets, and obtain the corresponding explicit projection and implicit retraction on the rod feasible set \(\mathcal{M}^B\). These results verify the geometric assumptions underlying the convergence theory in \cite{song2026optimization1}, and specify the first- and second-order derivatives of the lifted objective functionals and a computable projection-induced metric that avoids repeated tangent-space Riesz solves.

\emph{(ii) Structure-preserving finite-element discretization.} A direct discretization may fail to preserve compatibility with either the constraint geometry or the ambient function-space metric. The former may lead to constraint errors and inconsistent discrete derivative formulas, whereas the latter may lead to conditioning deterioration under mesh refinement. Accordingly, we adopt the \(H^1\)-conforming nodal finite-element approximation compatible with both the constraint geometry and the ambient \(H^1\) metric. The nodal sphere and endpoint tangent constraints are enforced directly through the degrees of freedom, while the affine integral constraint admits a natural discrete representation. Together, these constraints define the discrete feasible set. The discrete projection and retraction ensure that the accepted iterates remain feasible, while the discrete \(H^1\) inner-product matrix retains the scaling of the function-space formulation and mitigates conditioning deterioration under mesh refinement. We emphasize that the metric scaling is inherited from the function-space formulation, not introduced as an after-the-fact algebraic adjustment. Also, since the constraint preservation is enforced through the discrete projection and retraction, rather than a particular polynomial degree, our construction can be adapted to a range of finite-element spaces and nodal representations.

\emph{(iii) Efficient computation for algebraic systems.} The computationally convenient projection operator is nonorthogonal. Thus, a direct algebraic implementation of the resulting Riemannian trust-region method typically entails repeated tangent-space Riesz solves in the trust-region subproblems and stopping tests, thereby creating substantial computational overhead. For the new algorithm to be derived, the projection-induced metric is incorporated directly into the trust-region subproblems and stopping criteria; hence, repeated tangent-space Riesz solves can be avoided. That is, the theoretical analysis in \cite{song2026optimization1}  enables us to obtain the Riesz representatives required in the CG--Steihaug iteration through explicit matrix operations. Indeed, this principal algebraic feature contributes to the very fast computation of the algorithm to be proposed.  

It should be mentioned that this computational paradigm is formulated in terms of the affine-transversal structure of the submanifold in (\ref{E_f})-(\ref{Y_f}). It carries over function-space geometry and metric information consistently into both the finite-element discretization and the corresponding algebraic implementation. It also provides a template for developing implementable numerical methods for other infinite-dimensional optimization problems with affine-transversal submanifold structures, in addition to the inextensible elastic rod (\ref{E_f})-(\ref{Y_f}).

\subsection{Contribution}

We specify the theoretical foundations in \cite{song2026optimization1} for the inextensible elastic rod (\ref{E_f})-(\ref{Y_f}), derive a matrix-form Riemannian trust-region method, and test its efficiency for multiple applications. Our numerical results provide evidence consistent with the theoretical assertions in \cite{song2026optimization1} and show efficient numerical performance in the tested problems. The validation of the theoretical foundations in \cite{song2026optimization1} also justifies the preference for studying the geometrical and analytic properties of the underlying submanifold in the functional space before discretization and then exploiting them effectively for the resulting algebraic systems after discretization, not the other way around. 

\subsection{Organization}

The rest of this paper is organized as follows. In {Section~\ref{sec:function_space_analysis}, for the inextensible elastic rod (\ref{E_f})-(\ref{Y_f}), we follow the results in \cite{song2026optimization1} to establish the analytic properties of the objective functional \(J\) and develop the geometric constructions and analysis for \(\mathcal M\) and \(\mathcal M^B\), including verification of the Hilbert-submanifold structure and uniform coercivity, construction of projection and retraction operators on both \(\mathcal M\) and \(\mathcal M^B\), and first- and second-order derivative formulas for lifted objective functionals.} In Section~\ref{sec:fe_discretization}, we introduce numerical discretizations by finite-element methods and specify the Riemannian trust-region method in ~\cite{song2026optimization1} as a matrix-form Riemannian trust-region method for the inextensible elastic rod (\ref{E_f})-(\ref{Y_f}).  Section~\ref{sec:extensions} extends the methodology to more general settings, including alternative boundary conditions, nonconservative loads, dynamical systems, and rod models with torsion. Section~\ref{sec:numerical_exp} presents numerical experiments assessing approximation accuracy, constraint preservation, iteration counts, and computational cost for the resulting rod algorithms. Finally, some conclusions are drawn in Section~\ref{sec:conclusions}.

\section{\texorpdfstring{Function-Space Analysis and Geometry of \eqref{Rod optimization problem}}{}}\label{sec:function_space_analysis}

This section establishes the analytic and geometric ingredients required to apply \cite{song2026optimization1} to \eqref{Rod optimization problem}: properties of \(J\), projection and retraction operators on \(\mathcal M\), the Hilbert-submanifold structure of \(\mathcal M^B\), the corresponding projection and retraction on \(\mathcal M^B\), and derivative formulas for lifted objective functionals.

\subsection{\texorpdfstring{Properties of the Objective Functional \(J\)}{}}
\label{subsec:objective_functional}

We equip \(\mathcal{E}\) with the inner product
\[
(\bm{x}, \bm{z}) := \int_0^L \left( \langle \bm{x}(s), \bm{z}(s) \rangle + \langle \bm{x}'(s), \bm{z}'(s) \rangle \right) \mathrm{d}s
\]
and induced norm \(\|\bm{x}\| := (\bm{x}, \bm{x})^{1/2}\), and set \(\mathcal{E}_0 := H^1_0(0,L;\mathbb{R}^3)\). We also use the standard \(L^2\)-inner product \((\bm{x}, \bm{z})_{L^2} := \int_0^L \langle \bm{x}(s), \bm{z}(s) \rangle \,\mathrm{d}s\) with induced norm \(\|\cdot\|_{L^2}\).

We establish the analytic properties of the objective functional \(J\), thereby verifying the objective-functional assumptions required in \cite{song2026optimization1}. Write \(J(\bm{x}) = \frac{1}{2}a(\bm{x}, \bm{x}) + l(\bm{x})\), where
\[
a(\bm{x}, \bm{z}) := \int_0^L \left( EI\,\bm{x}'(s) \cdot \bm{z}'(s) + \kappa\,\bm{x}(s) \cdot \bm{z}(s) \right) \mathrm{d}s, \qquad l(\bm{x}) := -(\bm{f}, C\bm{x})_{\mathcal{E}^*, \mathcal{E}}.
\]
The bilinear form \(a\) satisfies \(\min\{EI, \kappa\}\|\bm{x}\|^2 \leq a(\bm{x}, \bm{x}) \leq \max\{EI, \kappa\}\|\bm{x}\|^2\), hence is continuous and coercive on \(\mathcal{E}\). The Volterra operator \(C\) is bounded on \(\mathcal{E}\): setting \(\bm{v} := C\bm{x}\), one has \(\bm{v}' = \bm{x}\) and \(\bm{v}(0) = 0\), so by Cauchy--Schwarz,
\[
|\bm{v}(s)|
=
\left|\int_0^s \bm{x}(\tau)\,\mathrm{d}\tau\right|
\leq
\sqrt{s}\,\|\bm{x}\|_{L^2}
\leq
\sqrt{L}\,\|\bm{x}\|_{L^2},
\]
which gives \(\|\bm{v}\|_{L^2} \leq L\|\bm{x}\|_{L^2}\) and hence
\[
\|C\bm{x}\|^2
=
\|\bm{v}\|_{L^2}^2 + \|\bm{v}'\|_{L^2}^2
\leq
(L^2+1)\|\bm{x}\|^2.
\]
Consequently, \(|l(\bm{x})| \leq \|\bm{f}\|_{\mathcal{E}^*}\|C\bm{x}\| \leq C_1\|\bm{x}\|\) for some constant \(C_1 > 0\), so \(l\) is a bounded linear functional on \(\mathcal{E}\). By the Riesz representation theorem, there exist a unique bounded self-adjoint operator \(A \in \mathcal{L}(\mathcal{E};\mathcal{E})\) and a unique element \(\bm{l} \in \mathcal{E}\) such that \(a(\bm{x}, \bm{z}) = (A\bm{x}, \bm{z})_{\mathcal{E}}\) and \(l(\bm{x}) = (\bm{l}, \bm{x})_{\mathcal{E}}\). Accordingly,
\begin{equation}\label{eqn:J_grad_hess}
\grad J(\bm{x}) = A\bm{x} + \bm{l}\mbox{ and }\hess J(\bm{x}) = A.
\end{equation}
In particular, \(J \in \mathcal{C}^\infty(\mathcal{E})\subset\mathcal{C}^2(\mathcal{E})\). Moreover, for every bounded subset \(S\subset\mathcal{E}\),
\begin{equation}\label{eqn:J_uniform_bounds}
\sup_{\bm{x}\in S}\|\grad J(\bm{x})\|
\leq
\|A\|\sup_{\bm{x}\in S}\|\bm{x}\|+\|\bm{l}\|<\infty,
\qquad
\sup_{\bm{x}\in S}\|\hess J(\bm{x})\|
=\|A\|<\infty.
\end{equation}
Thus, \(\grad J\) and \(\hess J\) map bounded subsets of \(\mathcal{E}\) into bounded subsets of their respective codomains, as required in \cite{song2026optimization1}. Finally, the estimate 
\begin{equation}\label{eqn:J_coercive_lower_bound}
J(\bm{x}) \geq \frac{c_0}{2}\|\bm{x}\|^2 - C_0\|\bm{x}\|
\end{equation}
for suitable constants \(c_0, C_0 > 0\) shows that \(J\) is bounded from below and coercive on \(\mathcal{E}\), so all sublevel sets are bounded. Provided \(\mathcal{M}^B \neq \varnothing\), the functional \(J\) therefore satisfies all assumptions imposed on the objective functional of the theoretical framework in \cite{song2026optimization1}.

\subsection{Base Manifold \texorpdfstring{$\mathcal{M}$}{}: Tangent Space, Projection, and Retraction}
\label{subsec:base_manifold}

We begin by recalling the standard geometry of \(\mathbb{S}^2\) as a Riemannian submanifold of \(\mathbb{R}^3\), which will be lifted pointwise to the Hilbert manifold \(\mathcal{M}\). The tangent space at \(x \in \mathbb{S}^2\) is \(\mathrm{T}_x \mathbb{S}^2 = \left\{ v \in \mathbb{R}^3 \mid \langle x, v \rangle = 0 \right\}\), equipped with the Riemannian metric \(\langle \cdot, \cdot \rangle_x := \langle \cdot, \cdot \rangle\) inherited from \(\mathbb{R}^3\). The orthogonal projection \(P_x^S: \mathbb{R}^3 \to \mathrm{T}_x \mathbb{S}^2\) is given by
\[
P_x^S u = u - \left(x^\top u\right)x = \left(I_3 - xx^\top\right)u, \quad \forall u \in \mathbb{R}^3,
\]
which is self-adjoint with respect to \(\langle \cdot, \cdot \rangle\). For any \(x\in \mathbb{S}^2\), the normalization retraction \(\mathrm{R}_{x}: \mathrm{T}_x \mathbb{S}^2 \to \mathbb{S}^2\) is defined by \(\mathrm{R}_x(v) = \frac{x + v}{\lvert x + v \rvert}\), \(\forall v \in \mathrm{T}_x \mathbb{S}^2\), and satisfies \(P_x^S \frac{d^2}{d\alpha^2}\mathrm{R}_x(\alpha v)\big|_{\alpha=0} = 0_{\mathbb{R}^3}\).

Having introduced the basic geometric ingredients on \(\mathbb{S}^2\), we lift them pointwise to \(\mathcal{M}\). Since \(\mathcal{M}\) is defined by the pointwise constraint \(\bm{x}(s)\in \mathbb{S}^2\), together with the boundary conditions \(\bm{x}(0)=\bm{e}_0\) and \(\bm{x}(L)=\bm{e}_L\), its tangent space and associated operators admit natural pointwise characterizations. The tangent space of \(\mathcal{M}\) at \(\bm{x}\in\mathcal{M}\) is
\begin{equation*}
\mathrm{T}_{\bm{x}}\mathcal{M}
=
\left\{
\bm{v}\in \mathcal{E}
\;\middle|\;
\bm{x}(s)^\top \bm{v}(s)=0\ \text{for a.e.}\ s\in[0,L],\quad
\bm{v}(0)=\bm{v}(L)=0_{\mathbb{R}^3}
\right\},
\end{equation*}
with Riemannian metric \((\cdot,\cdot)_{\mathcal{M},\bm{x}} := (\cdot,\cdot)\). In particular, \(\mathrm{T}_{\bm{x}}\mathcal{M}\subset \mathcal{E}_0\) for all \(\bm{x}\in\mathcal{M}\).

% and \(\mathcal{M}\) is equipped with the Riemannian metric \((\cdot,\cdot)_{\mathcal{M},\bm{x}} := (\cdot,\cdot)\) inherited from \(\mathcal{E}\). In particular, \(\mathrm{T}_{\bm{x}}\mathcal{M}\subset \mathcal{E}_0\) for all \(\bm{x}\in\mathcal{M}\).

\subsubsection{Projection onto \texorpdfstring{\(\mathrm{T}_{\bm{x}}\mathcal{M}\)}{}}

The tangent space \(\mathrm{T}_{\bm{x}}\mathcal{M}\) is characterized by two constraints: the pointwise tangency condition and the endpoint
condition. Accordingly, we construct the projection onto \(\mathrm{T}_{\bm{x}}\mathcal{M}\) in two steps. We first apply the \(H^1\)-orthogonal projection onto \(\mathcal{E}_0\) to enforce the endpoint condition. We then apply the pointwise orthogonal projection onto \(\mathrm{T}_{\bm{x}(s)}\mathbb{S}^2\), which preserves the zero endpoint values and enforces the pointwise tangency condition.

% The tangent space \(\mathrm{T}_{\bm{x}}\mathcal{M}\) is characterized by two constraints: the pointwise tangency condition and the endpoint condition. Accordingly, we construct the projection onto \(\mathrm{T}_{\bm{x}}\mathcal{M}\) in two steps: we first apply the pointwise orthogonal projection onto \(\mathrm{T}_{\bm{x}(s)}\mathbb{S}^2\), and then enforce the endpoint condition via an orthogonal projection onto \(\mathcal{E}_0\).

For any \(\bm{x}\in\mathcal{M}\), define the pointwise operator \(\bm{P}_{\bm{x}}^S:\mathcal{E}\to\mathcal{E}\) by
\begin{equation}\label{pointwise projection}
\left(\bm{P}_{\bm{x}}^{S} \bm{u}\right)(s)
=
P_{\bm{x}(s)}^S(\bm{u}(s))
=
\bm{u}(s) - \left(\bm{x}(s)^\top \bm{u}(s)\right)\bm{x}(s),
\quad s\in [0,L],\quad \forall \bm{u} \in \mathcal{E}.
\end{equation}
This operator enforces the pointwise tangency condition at each point of the rod.

\begin{proposition}\label{prop:boundedness of Px}
For any \(\bm{x}\in \mathcal{M}\), the operator \(\bm{P}_{\bm{x}}^S\) is a bounded linear operator from \(\mathcal{E}\) to \(\mathcal{E}\). Furthermore, there exists a constant \(C_{ps}>0\), depending only on \(L\) and the embedding constant in \eqref{embedding}, such that
\begin{equation}\label{upper bound for norm Pxpw}
\norm{\bm{P}_{\bm{x}}^S} \le C_{ps}\norm{\bm{x}}.
\end{equation}
\end{proposition}

\begin{proof}
Linearity is immediate from \eqref{pointwise projection}. By \eqref{embedding}, there exists a constant \(C_e > 0\) such that
\begin{equation}\label{eqn:embedding inequality}
\norm{\bm{w}}_{L^\infty} \le C_e \norm{\bm{w}}, \qquad \forall\,\bm{w}\in\mathcal{E}.
\end{equation}
Let \(\bm{x}\in \mathcal{M}\) and \(\bm{u}\in\mathcal{E}\). Using the product rule in the weak sense, we estimate
\begin{equation}\label{upper bound for Pxpw}
\begin{aligned}
\norm{\bm{P}_{\bm{x}}^S\bm{u}}
&= \norm{\bm{u}-(\bm{x}^\top\bm{u})\bm{x}} \\
&\le \norm{\bm{u}} + \norm{(\bm{x}^\top\bm{u})\bm{x}} \\
&\le \norm{\bm{u}}  + \left(\int_0^L\abs{(\bm{x}^\top\bm{u})\bm{x}(s)}^2\,\mathrm{d}s
+ \int_0^L\abs{((\bm{x}')^\top\bm{u})\bm{x}(s)+(\bm{x}^\top\bm{u}')\bm{x}(s)+(\bm{x}^\top\bm{u})\bm{x}'(s)}^2\,\mathrm{d}s\right)^{\frac{1}{2}} \\
&\le \norm{\bm{u}}  + \left(\int_0^L\abs{\bm{u}(s)}^2\norm{\bm{x}}_{L^\infty}^2\,\mathrm{d}s
+ 3\int_0^L \left(2\abs{\bm{x}'(s)}^2\norm{\bm{u}}_{L^\infty}^2+\norm{\bm{x}}_{L^\infty}^2\abs{\bm{u}'(s)}^2\right)\,\mathrm{d}s\right)^{\frac{1}{2}} \\
&\le \norm{\bm{u}} + \left(C_e^2\norm{\bm{x}}^2\int_0^L\abs{\bm{u}(s)}^2\,\mathrm{d}s
+ 6C_e^2\norm{\bm{u}}^2\int_0^L\abs{\bm{x}'(s)}^2\,\mathrm{d}s
+ 3C_e^2\norm{\bm{x}}^2\int_0^L\abs{\bm{u}'(s)}^2\,\mathrm{d}s\right)^{\frac{1}{2}} \\
&\le \norm{\bm{u}} + \sqrt{10}\,C_e\norm{\bm{x}}\norm{\bm{u}}.
\end{aligned}
\end{equation}
Since \(\bm{x}(s)\in \mathbb{S}^2\) for all \(s\in[0,L]\), we have \(\norm{\bm{x}}^2 = \int_0^L \left(\abs{\bm{x}(s)}^2+\abs{\bm{x}'(s)}^2\right)\,\mathrm{d}s \ge L\), and therefore \(\norm{\bm{x}}\ge \sqrt{L}\), so \(\norm{\bm{u}}\le L^{-1/2}\norm{\bm{x}}\norm{\bm{u}}\). Substituting into \eqref{upper bound for Pxpw} yields \(\norm{\bm{P}_{\bm{x}}^S\bm{u}}
\le
\left(\sqrt{10}\,C_e+L^{-1/2}\right)\norm{\bm{x}}\norm{\bm{u}}\), which proves \eqref{upper bound for norm Pxpw} with \(C_{ps}:=\sqrt{10}\,C_e+L^{-1/2}\).
\end{proof}

The pointwise projection \(\bm{P}_{\bm{x}}^S\), however, does not by itself enforce the endpoint condition in \(\mathrm{T}_{\bm{x}}\mathcal{M}\). For instance, if \(\bm{u}\in\mathcal{E}\) satisfies \(\bm{x}(0)^\top\bm{u}(0)=0\) and \(\bm{u}(0)\neq 0_{\mathbb{R}^3}\), then \((\bm{P}_{\bm{x}}^S \bm{u})(0) = \bm{u}(0)\neq0_{\mathbb{R}^3}\). On \(\mathcal{E}_0\), however, the endpoint condition is already built in, and \(\bm{P}_{\bm{x}}^S\) acts as a projection onto \(\mathrm{T}_{\bm{x}}\mathcal{M}\): for every \(\bm{u}\in\mathcal{E}_0\), \(\bm{x}(s)^\top(\bm{P}_{\bm{x}}^S\bm{u})(s)=0\), while \(\bm{P}_{\bm{x}}^S\bm{v}=\bm{v}\) for every \(\bm{v}\in\mathrm{T}_{\bm{x}}\mathcal{M}\). Therefore,
\begin{equation}\label{pointwise projection on E0}
\bm{P}_{\bm{x}}^S |_{\mathcal{E}_0} \bm{u} \in \mathrm{T}_{\bm{x}}\mathcal{M}
\quad \text{for all } \bm{u}\in \mathcal{E}_0,
\qquad
\bm{P}_{\bm{x}}^S |_{\mathcal{E}_0}\bm{v} = \bm{v}
\quad \text{for all } \bm{v}\in \mathrm{T}_{\bm{x}}\mathcal{M}.
\end{equation}

To remove endpoint traces of a general \(\bm{u}\in\mathcal{E}\), we introduce \(\bm{Q}:\mathcal{E}\to\mathcal{E}_0\) defined by
\begin{equation}\label{projection Q}
\bm{Q}\bm{u} = \bm{u} - \bm{u}(0)\phi_0 - \bm{u}(L)\phi_L,
\end{equation}
where
\[
\phi_0(s) := \frac{e^{s-L}-e^{L-s}}{e^{-L}-e^L},
\qquad
\phi_L(s) := \frac{e^{s}-e^{-s}}{e^L-e^{-L}}.
\]

\begin{proposition}\label{prop:Q is orthogonal projection}
The operator \(\bm{Q}\) defined by \eqref{projection Q} is the orthogonal projection from \(\mathcal{E}\) onto \(\mathcal{E}_0\) with respect to \((\cdot,\cdot)\), and satisfies \(\norm{\bm{Q}}=1\).
\end{proposition}

\begin{proof}
Linearity is immediate. A direct computation gives \(\phi_0(0)=1\), \(\phi_0(L)=0\), \(\phi_L(0)=0\), \(\phi_L(L)=1\), so \(\bm{Q}\bm{u}\in\mathcal{E}_0\) for every \(\bm{u}\in \mathcal{E}\). Moreover, for every \(\bm{v}\in\mathcal{E}_0\),
\begin{equation}\label{eqn:Qv=v}
\bm{Q}\bm{v} = \bm{v},
\end{equation}
since \(\bm{v}(0)=\bm{v}(L)=0_{\mathbb{R}^3}\). In particular, \(\bm{Q}\) maps \(\mathcal{E}\) onto \(\mathcal{E}_0\) and is idempotent, i.e., \(\bm{Q}^2\bm{u}=\bm{Q}\bm{u}\) for all \(\bm{u}\in\mathcal{E}\). To show orthogonality, let \(\bm{v}\in \mathcal{E}\). Since \(\phi_0''=\phi_0\), integration by parts gives
\begin{equation}\label{eqn:H1 inner phi0 v}
\int_0^L \left(\phi_0(s)\bm{v}(s)+\phi_0'(s)\bm{v}'(s)\right)\,\mathrm{d}s
=
\frac{2}{e^{-L}-e^{L}}\bm{v}(L)-\frac{e^{-L}+e^{L}}{e^{-L}-e^{L}}\bm{v}(0).
\end{equation}
Similarly, since \(\phi_L''=\phi_L\),
\begin{equation}\label{eqn:H1 inner phiL v}
\int_0^L \left(\phi_L(s)\bm{v}(s)+\phi_L'(s)\bm{v}'(s)\right)\,\mathrm{d}s
=
\frac{e^L+e^{-L}}{e^{L}-e^{-L}}\bm{v}(L)-\frac{2}{e^{L}-e^{-L}}\bm{v}(0).
\end{equation}
If \(\bm{v}\in\mathcal{E}_0\), then \eqref{eqn:H1 inner phi0 v} and \eqref{eqn:H1 inner phiL v} reduce to
\[
\int_0^L \left(\phi_0\bm{v}+\phi_0'\bm{v}'\right)\,\mathrm{d}s
=
0_{\mathbb{R}^3},
\qquad
\int_0^L \left(\phi_L\bm{v}+\phi_L'\bm{v}'\right)\,\mathrm{d}s
=
0_{\mathbb{R}^3}.
\]
Therefore, for any \(\bm{u}\in \mathcal{E}\) and any \(\bm{v}\in \mathcal{E}_0\),
\begin{equation*}
\begin{aligned}
(\bm{Q}\bm{u},\bm{v})
&=
(\bm{u},\bm{v})
-
\bm{u}(0)^\top \int_0^L \left(\phi_0\bm{v}+\phi_0'\bm{v}'\right)\,\mathrm{d}s
-
\bm{u}(L)^\top \int_0^L \left(\phi_L\bm{v}+\phi_L'\bm{v}'\right)\,\mathrm{d}s
=
(\bm{u},\bm{v}),
\end{aligned}
\end{equation*}
which gives \((\bm{u}-\bm{Q}\bm{u},\bm{v})=0\) for all \(\bm{v}\in \mathcal{E}_0\). Since \(\bm{Q}\bm{u}\in\mathcal{E}_0\), this confirms that \(\bm{Q}\) is the orthogonal projection onto \(\mathcal{E}_0\). The norm bound \(\|\bm{Q}\bm{u}\|\le\|\bm{u}\|\) follows from taking \(\bm{v}=\bm{Q}\bm{u}\) in the above identity, and equality is attained on \(\mathcal{E}_0\) by \eqref{eqn:Qv=v}, so \(\|\bm{Q}\|=1\).
\end{proof}

We now construct the projection onto \(\mathrm{T}_{\bm{x}}\mathcal{M}\). For any \(\bm{x}\in\mathcal{M}\), set
\begin{equation}\label{projection Px}
\bm{P}_{\bm{x}} := \bm{P}_{\bm{x}}^S\bm{Q}.
\end{equation}
Since \(\bm{Q}\bm{u}\in\mathcal{E}_0\) for every \(\bm{u}\in\mathcal{E}\), property \eqref{pointwise projection on E0} gives \(\bm{P}_{\bm{x}}\bm{u} = \bm{P}_{\bm{x}}^S(\bm{Q}\bm{u}) \in \mathrm{T}_{\bm{x}}\mathcal{M}\). Moreover, for \(\bm{v}\in \mathrm{T}_{\bm{x}}\mathcal{M}\subset\mathcal{E}_0\), \eqref{eqn:Qv=v} and \eqref{pointwise projection on E0} give \(\bm{P}_{\bm{x}}\bm{v} = \bm{P}_{\bm{x}}^S\bm{v} = \bm{v}\). Hence \(\bm{P}_{\bm{x}}\) is a bounded linear projection from \(\mathcal{E}\)
onto \(\mathrm{T}_{\bm{x}}\mathcal{M}\), i.e.,
\(\bm{P}_{\bm{x}}^2=\bm{P}_{\bm{x}}\) and
\(\operatorname{Ran}(\bm{P}_{\bm{x}})=\mathrm{T}_{\bm{x}}\mathcal{M}\).
Combining Proposition~\ref{prop:boundedness of Px} with \(\|\bm{Q}\|=1\), we obtain
\begin{equation}\label{eqn:bound value of Px}
\norm{\bm{P}_{\bm{x}}}
\le
\norm{\bm{P}_{\bm{x}}^S}\,\norm{\bm{Q}}
\le
C_{ps}\norm{\bm{x}},
\end{equation}
so that \(\sup_{\bm{x}\in S}\norm{\bm{P}_{\bm{x}}}<\infty\) for every bounded set \(S\subset\mathcal{M}\). Hence the mapping \(\bm{x}\mapsto \bm{P}_{\bm{x}}\) is bounded on bounded subsets of \(\mathcal{M}\).

It remains to verify the continuity of \(\bm{x}\mapsto\bm{P}_{\bm{x}}\) as a mapping into \(\mathcal{L}(\mathcal{E};\mathcal{E})\). To this end, by the product estimate in Proposition~\ref{prop:ell_bound} below, there exists \(C_{\mathrm{tr}}>0\) such that
\[
    \bigl\|(\bm{a}^{\top}\bm{b})\bm{c}\bigr\|
    \le C_{\mathrm{tr}}\|\bm{a}\|\,\|\bm{b}\|\,\|\bm{c}\|,
    \qquad
    \bm{a},\bm{b},\bm{c}\in\mathcal{E}.
\]
Let \(\bm{x},\bm{y}\in\mathcal{M}\) and \(\bm{u}\in\mathcal{E}\). From \eqref{pointwise projection},
\[
    \bigl(\bm{P}_{\bm{x}}^S-\bm{P}_{\bm{y}}^S\bigr)\bm{u}=-(\bm{x}^{\top}\bm{u})\bm{x}+(\bm{y}^{\top}\bm{u})\bm{y}=
-\bigl((\bm{x}-\bm{y})^{\top}\bm{u}\bigr)\bm{x}-(\bm{y}^{\top}\bm{u})(\bm{x}-\bm{y}).
\]
Applying the product estimate to the two terms gives
\[
    \bigl\|
    \bigl(\bm{P}_{\bm{x}}^S-\bm{P}_{\bm{y}}^S\bigr)\bm{u}
    \bigr\|
    \le
    C_{\mathrm{tr}}\bigl(\|\bm{x}\|+\|\bm{y}\|\bigr)
    \|\bm{x}-\bm{y}\|\,\|\bm{u}\|.
\]
Since \(\bm{P}_{\bm{x}}=\bm{P}_{\bm{x}}^S\bm{Q}\) and \(\|\bm{Q}\|=1\), it follows that
\begin{equation}\label{eq:continuity-Px}
    \bigl\|\bm{P}_{\bm{x}}-\bm{P}_{\bm{y}}\bigr\|
    \le
    C_{\mathrm{tr}}\bigl(\|\bm{x}\|+\|\bm{y}\|\bigr)
    \|\bm{x}-\bm{y}\|.
\end{equation}
In particular, if \(S\subset\mathcal{M}\) is bounded and \(P_S:=\sup_{\bm{z}\in S}\|\bm{z}\|<\infty\), then
\[
    \bigl\|\bm{P}_{\bm{x}}-\bm{P}_{\bm{y}}\bigr\|
    \le
    2C_{\mathrm{tr}}P_S\|\bm{x}-\bm{y}\|,
    \qquad \bm{x},\bm{y}\in S.
\]
Therefore, \(\bm{x}\mapsto\bm{P}_{\bm{x}}\) is Lipschitz continuous on bounded subsets of \(\mathcal{M}\). Together with \eqref{eqn:bound value of Px}, this verifies the boundedness and continuity requirements in \cite[Assumption~5.2]{song2026optimization1}. We emphasize that \(\bm{P}_{\bm{x}}\) is not orthogonal with respect to the ambient inner product \((\cdot,\cdot)\) in general.

\subsubsection{Retraction on \texorpdfstring{\(\mathcal{M}\)}{}}

For any \(\bm{x}\in\mathcal{M}\), define the retraction \(\bm{R}_{\bm{x}}:\mathrm{T}_{\bm{x}}\mathcal{M}\to\mathcal{M}\) pointwise by
\begin{equation}\label{Rod retraction R}
\bm{R}_{\bm{x}}(\bm{v})(s)
:=\mathrm{R}_{\bm{x}(s)}(\bm{v}(s))
=\frac{\bm{x}(s)+\bm{v}(s)}{\abs{\bm{x}(s)+\bm{v}(s)}},
\qquad \forall\,\bm{v}\in \mathrm{T}_{\bm{x}}\mathcal{M},\ s\in[0,L].
\end{equation}
Since \(\bm{x}\cdot\bm{v}=0\), we have
\(\abs{\bm{x}+\bm{v}}^2=1+\abs{\bm{v}}^2\ge 1\) on \([0,L]\).
As \(z\mapsto z/|z|\) is smooth away from zero, the Sobolev
\(\Omega\)-lemma \cite[Section~2, pp.~107--108]{ebin1970groups}
implies that \(\bm{R}_{\bm{x}}\) is smooth on
\(\mathrm{T}_{\bm{x}}\mathcal{M}\).
Moreover, \(\bm{v}(0)=\bm{v}(L)=0_{\mathbb{R}^3}\) implies \(\bm{R}_{\bm{x}}(\bm{v})(0)=\bm{e}_0\) and \(\bm{R}_{\bm{x}}(\bm{v})(L)=\bm{e}_L\), hence \(\bm{R}_{\bm{x}}(\bm{v})\in\mathcal{M}\).

\begin{proposition}\label{prop:retraction_M}
For any \(\bm{x}\in\mathcal{M}\), the map \(\bm{R}_{\bm{x}}:\mathrm{T}_{\bm{x}}\mathcal{M}\to \mathcal{M}\) defined by \eqref{Rod retraction R} is a retraction of \(\mathcal{M}\) at \(\bm{x}\). Moreover, for any \(\bm{v}\in\mathrm{T}_{\bm{x}}\mathcal{M}\) and \(\bm{c}(\alpha):=\bm{R}_{\bm{x}}(\alpha\bm{v})\),
\begin{equation*}
\left. \frac{d^2}{d \alpha^2}\bm{c}(\alpha) \right|_{\alpha=0} = -\bm{x} \abs{\bm{v}}^2.
\end{equation*}
\end{proposition}

\begin{proof}
For any \(\bm{v}\in \mathrm{T}_{\bm{x}}\mathcal{M}\) and \(s\in[0,L]\), the orthogonality \(\bm{x}(s)\cdot\bm{v}(s)=0\) gives
\[
\bm{R}_{\bm{x}}(\alpha\bm{v})(s)
=\frac{\bm{x}(s)+\alpha\bm{v}(s)}{\sqrt{1+\alpha^2\abs{\bm{v}(s)}^2}}.
\]
In particular, \(\bm{R}_{\bm{x}}(\bm{0}_{\mathcal{E}})=\bm{x}\). Differentiating at \(\alpha=0\) and using \(|\bm{x}|=1\), \(\bm{x}\cdot\bm{v}=0\) yields \(D\bm{R}_{\bm{x}}(\bm{0}_{\mathcal{E}})[\bm{v}]=\bm{v}\), so \(D\bm{R}_{\bm{x}}(\bm{0}_{\mathcal{E}}) = \mathrm{Id}_{\mathrm{T}_{\bm{x}}\mathcal{M}}\). Hence \(\bm{R}_{\bm{x}}\) is a retraction. The second derivative follows by direct differentiation:
\[
\frac{d^2}{d\alpha^2}\bm{c}(\alpha)(s)
=
\abs{\bm{v}(s)}^2
\frac{-\bm{x}(s)-3\alpha\bm{v}(s)+2\alpha^2\abs{\bm{v}(s)}^2\bm{x}(s)}
{(1+\alpha^2\abs{\bm{v}(s)}^2)^{5/2}},
\]
which at \(\alpha=0\) gives \(\left.\frac{d^2}{d\alpha^2}\bm{c}(\alpha)\right|_{\alpha=0} = -\bm{x}\abs{\bm{v}}^2\).
\end{proof}

The second-order term \(-(\bm{v}^\top\bm{u})\bm{x}\) arising in the above proposition defines, in the notation of \cite[Section~2]{song2026optimization1}, the bilinear map \(\ell_{\bm{x}}\). We isolate this as a bounded bilinear operator.

\begin{proposition}\label{prop:ell_bound}
For any \(\bm{x}\in \mathcal{E}\), define the symmetric bilinear map \(\ell_{\bm{x}} \colon \mathcal{E} \times \mathcal{E} \to \mathcal{E}\) by \(\ell_{\bm{x}}(\bm{u}, \bm{v}) := -(\bm{v}^\top\bm{u})\bm{x}\). There exists a constant \(C>0\) such that
\[
\norm{\ell_{\bm{x}}(\bm{u},\bm{v})}
=
\norm{(\bm{v}^\top\bm{u})\bm{x}}
\le C\norm{\bm{x}}\norm{\bm{u}}\norm{\bm{v}},
\]
and in particular \(\norm{\ell_{\bm{x}}} \le C\norm{\bm{x}}\).
\end{proposition}

\begin{proof}
Let \(C_e>0\) be the embedding constant in \eqref{eqn:embedding inequality}. Set \(\bm{T}:=(\bm{v}^\top\bm{u})\bm{x}\). Then
\[
\norm{\bm{T}}_{L^2}
\le \norm{\bm{v}}_{L^\infty}\norm{\bm{u}}_{L^\infty}\norm{\bm{x}}_{L^2}
\le C_e^2\norm{\bm{x}}\norm{\bm{u}}\norm{\bm{v}}.
\]
Since \(\bm{T}' = (\bm{v}'^\top\bm{u})\bm{x} + (\bm{v}^\top\bm{u}')\bm{x} + (\bm{v}^\top\bm{u})\bm{x}'\), we have
\[
\norm{\bm{T}'}_{L^2}
\le
\norm{\bm{v}'}_{L^2}\norm{\bm{u}}_{L^\infty}\norm{\bm{x}}_{L^\infty}
+\norm{\bm{v}}_{L^\infty}\norm{\bm{u}'}_{L^2}\norm{\bm{x}}_{L^\infty}
+\norm{\bm{v}}_{L^\infty}\norm{\bm{u}}_{L^\infty}\norm{\bm{x}'}_{L^2}
\le 3C_e^2\norm{\bm{x}}\norm{\bm{u}}\norm{\bm{v}}.
\]
Hence \(\norm{(\bm{v}^\top\bm{u})\bm{x}} = \norm{\bm{T}} \le 4C_e^2\norm{\bm{x}}\norm{\bm{u}}\norm{\bm{v}}\), and the result holds with \(C:=4C_e^2\).
\end{proof}

We next verify the uniform derivative bounds of \(\bm{R}_{\bm{x}}\) required by \cite[Assumption~5.3]{song2026optimization1}.

\begin{proposition}\label{prop:retraction_derivatives}
For any \(\bm{x}\in \mathcal{M}\) and \(\bm{u},\bm{v},\bm{w}\in\mathrm{T}_{\bm{x}}\mathcal{M}\), let \(\bm{z}:=\bm{x}+\bm{u}\). The first- and second-order Fréchet derivatives of the retraction map \(\bm{R}_{\bm{x}}\) are given by
\begin{equation}\label{eqn:S2 retraction first-order derivative}
D\bm{R}_{\bm{x}}(\bm{u})[\bm{v}] = \frac{\bm{v}}{\abs{\bm{z}}} - \frac{(\bm{z}\cdot \bm{v})\bm{z}}{\abs{\bm{z}}^3},
\end{equation}
and
\begin{equation}\label{eqn:S2 retraction second-order derivative}
D^2 \bm{R}_{\bm{x}}(\bm{u})[\bm{v}, \bm{w}] =
-\frac{(\bm{z} \cdot \bm{w}) \bm{v}}{\abs{\bm{z}}^3}
-\frac{(\bm{z} \cdot \bm{v}) \bm{w}}{\abs{\bm{z}}^3}
-\frac{(\bm{v} \cdot \bm{w}) \bm{z}}{\abs{\bm{z}}^3}
+ 3 \frac{(\bm{z} \cdot \bm{v})(\bm{z} \cdot \bm{w}) \bm{z}}{\abs{\bm{z}}^5}.
\end{equation}
Moreover, their operator norms satisfy the bounds
\begin{equation}\label{eqn:first_order_bound}
\norm{D\bm{R}_{\bm{x}}(\bm{u})} \le 4 + 6 C_e \norm{\bm{x}} + 6 C_e \norm{\bm{u}},
\end{equation}
and
\begin{equation}\label{eqn:second_order_bound}
\norm{D^2\bm{R}_{\bm{x}}(\bm{u})} \le 18 C_e + 36 C_e^2 \norm{\bm{x}} + 36 C_e^2 \norm{\bm{u}},
\end{equation}
where \(C_e>0\) is the embedding constant in \eqref{eqn:embedding inequality}.
\end{proposition}

\begin{proof}
The explicit formulas \eqref{eqn:S2 retraction first-order derivative} and \eqref{eqn:S2 retraction second-order derivative} follow from direct differentiation of the map \(\bm{u}\mapsto (\bm{x}+\bm{u})/\abs{\bm{x}+\bm{u}}\). We focus on establishing the \(H^1\)-bounds \eqref{eqn:first_order_bound} and \eqref{eqn:second_order_bound}. Since \(\bm{u}\in \mathrm{T}_{\bm{x}}\mathcal{M}\), we have \(\bm{x}\cdot \bm{u}=0\) pointwise, so that \(\abs{\bm{z}}^2 = \abs{\bm{x}}^2+\abs{\bm{u}}^2 = 1+\abs{\bm{u}}^2 \ge 1\), whence \(1/\abs{\bm{z}}\le 1\). Let \(C_e>0\) be the Sobolev embedding constant from \eqref{eqn:embedding inequality}, so that \(\norm{\bm{k}}_{L^\infty}\le C_e\norm{\bm{k}}\) for all \(\bm{k}\in H^1([0,L];\R^3)\). Throughout, we repeatedly use \(1/\abs{\bm{z}}\le 1\) and \(\abs{\bm{z}\cdot\bm{k}}\le \abs{\bm{z}}\abs{\bm{k}}\) for \(\bm{k}\in\{\bm{v},\bm{w},\bm{z}'\}\) without further comment.

\medskip
\noindent\textit{Estimate of the first-order derivative.} Write \(D\bm{R}_{\bm{x}}(\bm{u})[\bm{v}] = \bm{T}_1-\bm{T}_2\), where \(\bm{T}_1:=\bm{v}/\abs{\bm{z}}\) and \(\bm{T}_2:=(\bm{z}\cdot\bm{v})\bm{z}/\abs{\bm{z}}^3\). Both terms satisfy \(\norm{\bm{T}_i}_{L^2}\le \norm{\bm{v}}_{L^2}\), \(i=1,2\). Differentiating,
\[
\bm{T}_1'
=\frac{\bm{v}'}{\abs{\bm{z}}}
-\frac{\bm{v}(\bm{z}\cdot\bm{z}')}{\abs{\bm{z}}^3},
\qquad
\bm{T}_2'
=\frac{\bm{z}'(\bm{z}\cdot\bm{v})}{\abs{\bm{z}}^3}
+\frac{\bm{z}(\bm{z}'\cdot\bm{v})}{\abs{\bm{z}}^3}
+\frac{\bm{z}(\bm{z}\cdot\bm{v}')}{\abs{\bm{z}}^3}
-3\frac{\bm{z}(\bm{z}\cdot\bm{v})(\bm{z}\cdot\bm{z}')}{\abs{\bm{z}}^5},
\]
so that, bounding each term using the embedding inequality and the relations above,
\[
\norm{\bm{T}_1'}_{L^2}
\le \norm{\bm{v}'}_{L^2}
+\norm{\bm{v}}_{L^\infty}\norm{\bm{z}'}_{L^2}
\le \norm{\bm{v}} + C_e\norm{\bm{v}}\norm{\bm{z}},
\]
\[
\norm{\bm{T}_2'}_{L^2}
\le
2\norm{\bm{z}'}_{L^2}\norm{\bm{v}}_{L^\infty}
+\norm{\bm{v}'}_{L^2}
+3\norm{\bm{v}}_{L^\infty}\norm{\bm{z}'}_{L^2}
\le
5C_e\norm{\bm{z}}\norm{\bm{v}}+\norm{\bm{v}}.
\]
Hence \(\norm{\bm{T}_1}\le \norm{\bm{T}_1}_{L^2}+\norm{\bm{T}_1'}_{L^2}\le (2+C_e\norm{\bm{z}})\norm{\bm{v}}\) and \(\norm{\bm{T}_2}\le (2+5C_e\norm{\bm{z}})\norm{\bm{v}}\). Combining these with \(\norm{\bm{z}}\le \norm{\bm{x}}+\norm{\bm{u}}\) gives
\eqref{eqn:first_order_bound}:
\[
\norm{D\bm{R}_{\bm{x}}(\bm{u})[\bm{v}]}
\le \norm{\bm{T}_1}+\norm{\bm{T}_2}
\le (4+6C_e\norm{\bm{z}})\norm{\bm{v}}
\le \left(4 + 6 C_e \norm{\bm{x}} + 6 C_e \norm{\bm{u}}\right)\norm{\bm{v}}.
\]
\par\medskip
\noindent\textit{Estimate of the second-order derivative.}
In \eqref{eqn:S2 retraction second-order derivative}, set
\[
\bm{S}_1:=\frac{(\bm{z}\cdot\bm{w})\bm{v}}{\abs{\bm{z}}^3},\qquad
\bm{S}_2:=\frac{(\bm{z}\cdot\bm{v})\bm{w}}{\abs{\bm{z}}^3},\qquad
\bm{S}_3:=\frac{(\bm{v}\cdot\bm{w})\bm{z}}{\abs{\bm{z}}^3},
\]
and \(\bm{L}:=3(\bm{z}\cdot\bm{v})(\bm{z}\cdot\bm{w})\bm{z}/\abs{\bm{z}}^5\).
For each \(i=1,2,3\), the product rule and \(\abs{\bm{z}}\ge 1\) give
\[
\abs{\bm{S}_i}\le \abs{\bm{v}}\abs{\bm{w}},\qquad
\abs{\bm{S}_i'}\le \abs{\bm{v}'}\abs{\bm{w}}+\abs{\bm{v}}\abs{\bm{w}'}
+4\abs{\bm{z}'}\abs{\bm{v}}\abs{\bm{w}}.
\]
The coefficient \(4\) is the sum of \(1\) from differentiating the numerator and \(3\) from differentiating \(\abs{\bm{z}}^{-3}\).
By \eqref{eqn:embedding inequality},
\[
\norm{\bm{S}_i}_{L^2}\le C_e\norm{\bm{v}}\norm{\bm{w}},\qquad
\norm{\bm{S}_i'}_{L^2}\le
\left(2C_e+4C_e^2\norm{\bm{z}}\right)\norm{\bm{v}}\norm{\bm{w}},
\]
which gives
\begin{equation}\label{eqn:estimate of S}
\norm{\bm{S}_i}
\le \left(3C_e+4C_e^2\norm{\bm{z}}\right)\norm{\bm{v}}\norm{\bm{w}}.
\end{equation}
For the last term, we have \(\norm{\bm{L}}_{L^2}\le 3C_e\norm{\bm{v}}\norm{\bm{w}}\).
Differentiating \(\bm{L}\) gives
\begin{multline*}
\bm{L}'
=
\frac{3}{\abs{\bm{z}}^5}
\Bigl[
(\bm{z}'\cdot \bm{v})(\bm{z}\cdot \bm{w})\bm{z}
+(\bm{z}\cdot \bm{v}')(\bm{z}\cdot \bm{w})\bm{z}
+(\bm{z}\cdot \bm{v})(\bm{z}'\cdot \bm{w})\bm{z}
+(\bm{z}\cdot \bm{v})(\bm{z}\cdot \bm{w}')\bm{z}
+(\bm{z}\cdot \bm{v})(\bm{z}\cdot \bm{w})\bm{z}'
\Bigr]\\
-15\frac{(\bm{z}\cdot \bm{v})(\bm{z}\cdot \bm{w})\bm{z}(\bm{z}\cdot \bm{z}')}{\abs{\bm{z}}^7}.
\end{multline*}
The terms involving \(\bm{v}'\) and \(\bm{w}'\) contribute
\[
3\norm{\bm{v}'}_{L^2}\norm{\bm{w}}_{L^\infty}
+3\norm{\bm{w}'}_{L^2}\norm{\bm{v}}_{L^\infty}
\le 6C_e\norm{\bm{v}}\norm{\bm{w}},
\]
while the remaining terms, all involving \(\bm{z}'\), contribute
\[
(3\cdot 3+15)\norm{\bm{z}'}_{L^2}\norm{\bm{v}}_{L^\infty}\norm{\bm{w}}_{L^\infty}
\le 24C_e^2\norm{\bm{z}}\norm{\bm{v}}\norm{\bm{w}}.
\]
Combining the two contributions, \(\norm{\bm{L}'}_{L^2}\le \left(6C_e+24C_e^2\norm{\bm{z}}\right)\norm{\bm{v}}\norm{\bm{w}}\), and hence
\begin{equation}\label{eqn:estimate of L}
\norm{\bm{L}}
\le \left(9C_e+24C_e^2\norm{\bm{z}}\right)\norm{\bm{v}}\norm{\bm{w}}.
\end{equation}
Combining \eqref{eqn:estimate of S} for \(i=1,2,3\) with \eqref{eqn:estimate of L} and using \(\norm{\bm{z}}\le \norm{\bm{x}}+\norm{\bm{u}}\), we conclude that
\begin{multline*}
\norm{D^2\bm{R}_{\bm{x}}(\bm{u})[\bm{v},\bm{w}]}
\le \sum_{i=1}^3\norm{\bm{S}_i}+\norm{\bm{L}}
\le \left(18C_e+36C_e^2\norm{\bm{z}}\right)\norm{\bm{v}}\norm{\bm{w}}\\
\le \left(18 C_e + 36 C_e^2 \norm{\bm{x}} + 36 C_e^2 \norm{\bm{u}}\right)\norm{\bm{v}}\norm{\bm{w}},
\end{multline*}
which is \eqref{eqn:second_order_bound}. This completes the proof.
\end{proof}

The estimates \eqref{eqn:first_order_bound} and \eqref{eqn:second_order_bound} show that the first- and second-order Fréchet derivatives of \(\bm{R}_{\bm{x}}\) are uniformly bounded when \((\bm{x},\bm{u})\) ranges over a bounded subset of the retraction domain in \(\mathrm{T}\mathcal{M}\), verifying \cite[Assumption~5.3]{song2026optimization1}. Moreover, evaluating \eqref{eqn:S2 retraction second-order derivative} at \(\bm{u}=\bm{0}_{\mathcal{E}}\) gives \(D^2\bm{R}_{\bm{x}}(\bm{0}_{\mathcal{E}})[\bm{v},\bm{w}] = -(\bm{v}^\top\bm{w})\bm{x} = \ell_{\bm{x}}(\bm{v},\bm{w})\), confirming that \(\ell_{\bm{x}}\) is precisely the symmetric bilinear term in the second-order expansion of the retraction at \(\bm{x}\), as required by \cite[Section~2]{song2026optimization1}.

\subsection{Geometric Analysis of \texorpdfstring{\(\mathcal{M}^B\)}{}}
\label{subsec:MB_geometry}

Having constructed the projection and retraction operators on \(\mathcal{M}\) and established their basic estimates, we now verify the conditions under which the results in~\cite{song2026optimization1} apply to \(\mathcal{M}^B\). Specifically, we compute the adjoint \(B^*\), derive an explicit formula for the operator \(L_{\bm{x}} = B\bm{P}_{\bm{x}}B^*\), establish its invertibility in the nondegenerate regime, and prove a uniform coercivity estimate on bounded subsets of \(\mathcal{M}^B\). These verify \cite[Assumptions~3.1 and~5.1]{song2026optimization1}, from which the Hilbert submanifold structure of \(\mathcal{M}^B\) and the associated uniform operator bounds follow directly.

The adjoint map \(B^*:\mathbb{R}^3\to\mathcal{E}\) is defined by
\begin{equation*}
\left(B^*\delta,\bm{v}\right)_{\mathcal{E}} = \left\langle \delta,B\bm{v} \right\rangle,
\qquad \forall\,\delta\in\mathbb{R}^3,\ \forall\,\bm{v}\in\mathcal{E}.
\end{equation*}

\begin{proposition}\label{prop:b* and phi}
For any \(\delta \in \mathbb{R}^3\), \((B^*\delta)(s)=\delta\) for all \(s\in [0,L]\).
\end{proposition}

\begin{proof}
Define \(\bm{u}\in\mathcal{E}\) by \(\bm{u}(s)\equiv \delta\). Since \(\bm{u}'(s)=0\), for any \(\bm{v}\in\mathcal{E}\),
\[
\left\langle \delta,B\bm{v}\right\rangle
=\left\langle \delta,\int_0^L \bm{v}(s)\,\mathrm{d}s\right\rangle
=\int_0^L \langle \delta,\bm{v}(s)\rangle\,\mathrm{d}s
=(\bm{u},\bm{v})_{\mathcal{E}}.
\]
Hence \(B^*\delta = \bm{u}\), i.e., \((B^*\delta)(s)=\delta\) for all \(s\in[0,L]\).
\end{proof}

With \(B^*\) identified, we define $L_{\bm{x}}:=B\bm{P}_{\bm{x}}B^*$, and compute its explicit form. Using \eqref{defn:B application}, \eqref{pointwise projection}, \eqref{projection Q}, \eqref{projection Px}, and Proposition~\ref{prop:b* and phi}, we obtain
\begin{equation}\label{Lx rod expression}
L_{\bm{x}}\delta
= \int_0^L \phi(s)P_{\bm{x}(s)}^S\delta\,\mathrm{d}s,
\end{equation}
where
\begin{equation}\label{phi definition}
\phi(s) := 1 - \frac{e^{s-L}-e^{L-s}}{e^{-L}-e^{L}} - \frac{e^{s}-e^{-s}}{e^{L}-e^{-L}}.
\end{equation}
Thus \(L_{\bm{x}}\) is a \(\phi\)-weighted integral of the pointwise projections \(P_{\bm{x}(s)}^S\).

\begin{proposition}\label{prop:phi properties}
The function \(\phi\) defined in \eqref{phi definition} satisfies:
\begin{enumerate}
\item[(1)] \(\phi(s)=\phi(L-s)\) for all \(s\in[0,L]\);
\item[(2)] \(\phi\) is strictly increasing on \([0,L/2]\) and strictly decreasing on \([L/2,L]\);
\item[(3)] \(\phi(s)>0\) for all \(s\in(0,L)\), with \(\phi(0)=\phi(L)=0\).
\end{enumerate}
\end{proposition}

\begin{proof}
Property (1) follows by direct substitution. Since
\[
\phi'(s)=\frac{(1-e^{-L})(e^{L}-e^{2s})}{e^s(e^{L}-e^{-L})},
\]
we have \(\phi'(s)>0\) on \((0,L/2)\) and \(\phi'(s)<0\) on \((L/2,L)\), proving (2). The boundary values \(\phi(0)=\phi(L)=0\) follow by direct evaluation, and (3) then follows from (2).
\end{proof}

\begin{proposition}[Invertibility and self-adjointness of \(L_{\bm{x}}\)]\label{prop:Lx invertible and self adjoint}
For any \(\bm{x} \in \mathcal{M}^B\), the operator \(L_{\bm{x}}: \mathbb{R}^3 \to \mathbb{R}^3\) is self-adjoint. It is invertible if and only if \(\bm{x}\) is not constant on \([0,L]\).
\end{proposition}

\begin{proof}
Self-adjointness follows from \eqref{Lx rod expression} and the self-adjointness of \(P_{\bm{x}(s)}^S\):
\[
\langle L_{\bm{x}}\delta_1,\delta_2\rangle
= \int_0^L \phi(s)\,\langle P_{\bm{x}(s)}^S\delta_1,\delta_2\rangle\,\mathrm{d}s
= \int_0^L \phi(s)\,\langle \delta_1,P_{\bm{x}(s)}^S\delta_2\rangle\,\mathrm{d}s
= \langle \delta_1,L_{\bm{x}}\delta_2\rangle.
\]

For invertibility, suppose \(L_{\bm{x}}\delta=0\) for some nonzero \(\delta\in\mathbb{R}^3\) with \(|\delta|=1\). Then
\[
0
= \langle L_{\bm{x}}\delta,\delta\rangle
= \int_0^L \phi(s)\bigl(1-\langle \bm{x}(s),\delta\rangle^2\bigr)\,\mathrm{d}s.
\]
Since \(\phi(s)>0\) on \((0,L)\) by Proposition~\ref{prop:phi properties} and the integrand is continuous and nonnegative, we conclude \(1-\langle \bm{x}(s),\delta\rangle^2=0\) for all \(s\in(0,L)\). Hence \(\bm{x}(s)=\pm\delta\), and continuity on the connected interval \([0,L]\) implies \(\bm{x}\) is constant. Conversely, if \(\bm{x}\equiv\delta\), then \(P_{\bm{x}(s)}^S\delta=0\) for all \(s\), so \(L_{\bm{x}}\delta=0\) and \(L_{\bm{x}}\) is singular. Therefore, \(L_{\bm{x}}\) is invertible if and only if \(\bm{x}\) is nonconstant.
\end{proof}

\begin{remark}\label{rem:singular case of Lx}
In terms of the rod geometry, a constant tangent field $\bm{x}\equiv\delta$ corresponds to the straight-rod configuration $\bm{y}(s)=\bm{y}_0+s\delta$, for which $|\bm{y}_L-\bm{y}_0|=L$. Thus, $L_{\bm{x}}$ is singular precisely when the endpoint distance equals the total arc length, i.e., the rod is fully extended. This degenerate configuration is naturally excluded from our numerical implementation. Because it admits a direct closed-form solution, bypassing it avoids redundant computations and safeguards the algorithm against numerical singularities.
\end{remark}

\begin{proposition}[Uniform coercivity]\label{prop:coercive estimate}
Assume \(|\bm{y}_L-\bm{y}_0| =: L_c < L\). Then \(L_{\bm{x}}\) is invertible for every \(\bm{x}\in\mathcal{M}^B\), and for any bounded subset \(S\subset \mathcal{M}^B\) there exists a constant \(C_S>0\) such that
\[
\langle L_{\bm{x}}\delta,\delta\rangle\ge C_S |\delta|^2,
\qquad
\forall\,\bm{x}\in S,\ \forall\,\delta\in\mathbb{R}^3.
\]
\end{proposition}

\begin{proof}
The assumption \(L_c<L\) excludes constant configurations by Remark~\ref{rem:singular case of Lx}, so \(L_{\bm{x}}\) is invertible for every \(\bm{x}\in\mathcal{M}^B\) by Proposition~\ref{prop:Lx invertible and self adjoint}.

For the uniform estimate, suppose for contradiction that no such \(C_S\) exists. Then there exist sequences \(\{\bm{x}_n\}\subset S\) and \(\{\delta_n\}\subset\mathbb{R}^3\) with \(|\delta_n|=1\) such that \(\langle L_{\bm{x}_n}\delta_n,\delta_n\rangle\to 0\). Since \(S\) is bounded in \(H^1(0,L;\mathbb{R}^3)\), after passing to a subsequence, there exists \(\bm{x}_\infty\in H^1(0,L;\mathbb{R}^3)\) such that \(\bm{x}_n\rightharpoonup\bm{x}_\infty\) in \(H^1(0,L;\mathbb{R}^3)\) and \(\bm{x}_n\to\bm{x}_\infty\) in \(C^0([0,L];\mathbb{R}^3)\), where the strong convergence follows from the compact embedding \(H^1(0,L;\mathbb{R}^3)\hookrightarrow C^0([0,L];\mathbb{R}^3)\). The uniform convergence preserves the pointwise sphere constraint and the endpoint conditions, and also yields \(B\bm{x}_\infty=\lim_{n\to\infty}B\bm{x}_n=\bm{c}\). Hence \(\bm{x}_\infty\in\mathcal{M}^B\). After passing to a further subsequence, we may also assume that \(\delta_n\to\delta_\infty\) with \(|\delta_\infty|=1\). Passing to the limit in \eqref{Lx rod expression} gives
\[
0 = \int_0^L \phi(s)\bigl(1-\langle \bm{x}_\infty(s),\delta_\infty\rangle^2\bigr)\,\mathrm{d}s,
\]
which, by the same argument as in Proposition~\ref{prop:Lx invertible and self adjoint}, implies \(\bm{x}_\infty\) is constant. This contradicts \(L_c<L\). Hence there exists \(C_S>0\) such that \(\langle L_{\bm{x}}\delta,\delta\rangle\ge C_S\) for all \(\bm{x}\in S\) and all \(\delta\in\mathbb{R}^3\) with \(|\delta|=1\), and the general estimate follows by homogeneity.
\end{proof}

Henceforth, we restrict to the nondegenerate regime \(|\bm{y}_L-\bm{y}_0|<L\). Proposition~\ref{prop:Lx invertible and self adjoint} verifies \cite[Assumption~3.1]{song2026optimization1}, and Proposition~\ref{prop:coercive estimate} verifies \cite[Assumption~5.1]{song2026optimization1}. By \cite[Corollary~3.1]{song2026optimization1}, \(\mathcal{M}^B\) is a \(\mathcal{C}^2\) Hilbert submanifold of \(\mathcal{E}\) with tangent space
\begin{equation*}
\mathrm{T}_{\bm{x}}\mathcal{M}^B
=\mathrm{T}_{\bm{x}}\mathcal{M}\cap \ker(B)
=\left\{\bm{v}\in \mathrm{T}_{\bm{x}}\mathcal{M}\mid B\bm{v}=0_{\mathbb{R}^3}\right\},
\end{equation*}
and for every bounded subset \(S\subset \mathcal{M}^B\), the uniform bound \(\|L_{\bm{x}}^{-1}\|\le C_S^{-1}\) holds for all \(\bm{x}\in S\).
Together with the properties of \(J\) established in
Subsection~\ref{subsec:objective_functional} and the projection
and retraction estimates in Subsection~\ref{subsec:base_manifold},
the uniform bound on \(\|L_{\bm{x}}^{-1}\|\) implied by
Proposition~\ref{prop:coercive estimate} yields a uniform retraction radius and the required
estimates for the lifted objective functional on bounded subsets of
\(\mathcal{M}^B\)
\cite[Theorems~5.1--5.5 and Proposition~5.2]{song2026optimization1}.
Since the algorithm below is formulated as a Riemannian trust-region method, these estimates, together with the Cauchy-decrease condition for the trust-region subproblem solver, place the method within the convergence framework of \cite[Theorem~8.1]{song2026optimization1}.

\subsection{Retraction and Projection on \texorpdfstring{\(\mathcal{M}^B\)}{}}
\label{subsection:numerical retraction and derivative}
\label{subsec:retraction_projection_MB}

The geometric structure of \(\mathcal{M}^B\) established in Section~\ref{subsec:MB_geometry} allows the abstract constructions in \cite{song2026optimization1} to be instantiated explicitly for the rod model. We record the implicit form for the retraction and explicit formula for projection on \(\mathcal{M}^B\), which will serve as the computational building blocks for the Riemannian algorithms in subsequent sections.

By \cite[Lemma~3.1]{song2026optimization1}, for each \(\bm{x}\in \mathcal{M}^B\) there exist a radius \(r_{\bm{x}}>0\) and a \(\mathcal{C}^2\) map \(\delta_{\bm{x}}:V_{\bm{x}}^B(r_{\bm{x}})\to \mathbb{R}^3\), where
\[
V_{\bm{x}}^B(r_{\bm{x}})
:=
\left\{\bm{v}\in \mathrm{T}_{\bm{x}}\mathcal{M}^B \;\middle|\; \|\bm{v}\|_{\bm{x}}<r_{\bm{x}}\right\},
\]
such that the local retraction \(\bm{R}_{\bm{x}}^B:V_{\bm{x}}^B(r_{\bm{x}})\to \mathcal{M}^B\), defined by
\[
\bm{R}_{\bm{x}}^B(\bm{v})
:=
\bm{R}_{\bm{x}}\!\left(\bm{v}-\bm{P}_{\bm{x}}B^* \delta_{\bm{x}}(\bm{v})\right),
\]
satisfies \(B\bm{R}_{\bm{x}}^B(\bm{v})=\bm{c}\), where \(\delta_{\bm{x}}(\bm{v})\) is the unique local solution of
\[
B\bm{R}_{\bm{x}}\!\left(\bm{v}-\bm{P}_{\bm{x}}B^*\delta\right)=\bm{c},
\qquad
\delta_{\bm{x}}(\bm{0}_{\mathcal{E}})=0_{\mathbb{R}^3}.
\]
By \cite[Theorem~3.1]{song2026optimization1}, for any \(\bm{v}\in \mathrm{T}_{\bm{x}}\mathcal{M}^B\), the second-order directional derivative of \(\bm{R}_{\bm{x}}^B\) at the origin is
\[
\frac{d^2}{d\alpha^2}\bm{R}_{\bm{x}}^B(\alpha\bm{v})\bigg|_{\alpha=0}
=
-\Lambda_{\bm{x}}\!\left(|\bm{v}|^2\bm{x}\right),
\]
where 
\begin{equation}\label{eqn:Lambda}
    \Lambda_{\bm{x}} := \mathrm{Id}_{\mathcal{E}}-\bm{P}_{\bm{x}}B^*L_{\bm{x}}^{-1}B,
\end{equation}
making explicit how the linear constraint modifies the ambient retraction via the correction operator \(\bm{P}_{\bm{x}}B^*L_{\bm{x}}^{-1}B\). By \cite[Proposition~3.2]{song2026optimization1}, the operator
\[
\bm{P}_{\bm{x}}^B
:=
\bm{P}_{\bm{x}}
-
\bm{P}_{\bm{x}}B^*L_{\bm{x}}^{-1}B\bm{P}_{\bm{x}}
\]
is a projection from \(\mathcal{E}\) onto \(\mathrm{T}_{\bm{x}}\mathcal{M}^B\), providing the explicit formula needed to project ambient vectors onto admissible tangent directions.

\subsection{Derivative Formulas for the Lifted Objective Functional}
\label{subsec:derivatives}

A standard strategy in Riemannian optimization is to lift the objective functional \(J^B\) from \(\mathcal{M}^B\) to the tangent space \(\mathrm{T}_{\bm{x}}\mathcal{M}^B\) at each iterate via the retraction \(\bm{R}_{\bm{x}}^B\). The resulting lifted objective functional is
\begin{equation*}
J_{\bm{x}}^B:V_{\bm{x}}^B(r_{\bm{x}}) \to \mathbb{R},
\qquad
J_{\bm{x}}^B(\bm{v})
:=
J^B\!\left(\bm{R}_{\bm{x}}^B(\bm{v})\right).
\end{equation*}
Since \(J^B\) and \(\bm{R}_{\bm{x}}^B\) are of class \(\mathcal{C}^2\), the pullback \(J_{\bm{x}}^B\in\mathcal{C}^2(V_{\bm{x}}^B(r_{\bm{x}}))\). Here, \((\cdot,\cdot)_{\bm{x}}:=(\cdot,\cdot)\) denotes the ambient-induced Riemannian metric on \(\mathrm{T}_{\bm{x}}\mathcal{M}^B\), and the Riemannian gradient \(\operatorname{grad}J^B(\bm{x})\in\mathrm{T}_{\bm{x}}\mathcal{M}^B\) is the unique vector satisfying
\[
\bigl(\operatorname{grad}J^B(\bm{x}),\bm{v}\bigr)_{\bm{x}}
=DJ^B(\bm{x})[\bm{v}],
\qquad
\forall\,\bm{v}\in\mathrm{T}_{\bm{x}}\mathcal{M}^B.
\]
The defining properties of the retraction,
\[
\bm{R}_{\bm{x}}^B(\bm{0}_{\mathcal{E}})=\bm{x},
\qquad
D\bm{R}_{\bm{x}}^B(\bm{0}_{\mathcal{E}})=\mathrm{Id}_{\mathrm{T}_{\bm{x}}\mathcal{M}^B},
\]
imply that \(\operatorname{grad} J_{\bm{x}}^B(\bm{0}_{\mathcal{E}})\) equals the Riemannian gradient of \(J^B\) at \(\bm{x}\) \cite{boumal2023introduction}, while \(\operatorname{Hess} J_{\bm{x}}^B(\bm{0}_{\mathcal{E}})\) determines the quadratic term in the local Taylor expansion of \(J^B\circ \bm{R}_{\bm{x}}^B\). By \cite[Theorem~4.1]{song2026optimization1}, these satisfy
\begin{align}
\left(\operatorname{grad} J^B({\bm{x}}), \bm{v}\right)_{\bm{x}}=\left(\operatorname{grad} J_{\bm{x}}^B(\bm{0}_{\mathcal{E}}), \bm{v}\right)_{\bm{x}}
&=
\left(\operatorname{grad} J(\bm{x}), \bm{v}\right)
=
\left(A\bm{x}+\bm{l}, \bm{v}\right),
\label{first-order derivative of J in rod}
\\
\left(\operatorname{Hess} J_{\bm{x}}^B(\bm{0}_{\mathcal{E}})[\bm{v}], \bm{v}\right)_{\bm{x}}
&=
\left(\left[A+\bm{\pi}_{\bm{x}}\right]\bm{v}, \bm{v}\right),
\label{second-order derivative of J in rod}
\end{align}
for all \(\bm{v}\in\mathrm{T}_{\bm{x}}\mathcal{M}^B\), where the curvature-induced operator \(\bm{\pi}_{\bm{x}}\) is characterized on \(\mathrm{T}_{\bm{x}}\mathcal{M}^B\) by
\[
\left(\bm{\pi}_{\bm{x}}\bm{u}_1,\bm{u}_2\right)
=
\left(
\operatorname{grad} J(\bm{x}),
\Lambda_{\bm{x}}(\ell_{\bm{x}}(\bm{u}_1,\bm{u}_2))
\right)
=
-\left(
\operatorname{grad} J(\bm{x}),
\Lambda_{\bm{x}}\bigl((\bm{u}_1^\top\bm{u}_2)\bm{x}\bigr)
\right),
\quad
\forall \bm{u}_1,\bm{u}_2\in\mathrm{T}_{\bm{x}}\mathcal{M}^B.
\]
By \cite[Theorem~5.5]{song2026optimization1}, both \(\operatorname{grad} J^B(\bm{x})\) and \(\operatorname{Hess} J_{\bm{x}}^B(\bm{0}_{\mathcal{E}})\) are uniformly bounded on every bounded subset of \(\mathcal{M}^B\).

\begin{remark}
For the assembly of the discrete Hessian in the finite element setting, it is convenient to write the same curvature-induced bilinear expression in a more explicit form.

Suppose that the first variation at \(\bm{x}\) can be represented through the \(L^2\)-duality pairing by a density \(g_{\bm{x}}\) with point values in \(\mathbb R^3\); that is,
\[
\left(\operatorname{grad}J(\bm{x}),\bm{z}\right)
=
\int_0^L \langle g_{\bm{x}}(s),\bm{z}(s)\rangle\,\mathrm{d}s.
\]
Using \eqref{Lx rod expression}, \eqref{eqn:Lambda}, and the identity
\[
\bm{P}_{\bm{x}}B^*\delta
=
\phi\,P^S_{\bm{x}}\delta,
\qquad \delta\in\mathbb{R}^3,
\]
we obtain, for \(\eta(s):=\bm{u}_1(s)^\top\bm{u}_2(s)\),
\[
\Lambda_{\bm{x}}\bigl(\eta\bm{x}\bigr)(s)
=
\eta(s)\bm{x}(s)
-
\phi(s)P^S_{\bm{x}(s)}L_{\bm{x}}^{-1}
\int_0^L \eta(t)\bm{x}(t)\,\mathrm{d}t.
\]
Consequently,
\[
\left(
\grad J(\bm{x}),
\Lambda_{\bm{x}}\bigl((\bm{u}_1^\top\bm{u}_2)\bm{x}\bigr)
\right)
=
\int_0^L
\hat{\pi}_{\bm{x}}(s)\,
\bm{u}_1(s)^\top\bm{u}_2(s)\,\mathrm{d}s,
\]
where
\[
\hat{\pi}_{\bm{x}}(s)
:=
\bm{x}(s)^\top
\left[
g_{\bm{x}}(s)
-
L_{\bm{x}}^{-1}
\int_0^L
\phi(t)P^S_{\bm{x}(t)}g_{\bm{x}}(t)\,\mathrm{d}t
\right].
\]
Thus the curvature contribution depends on \(\bm{u}_1\) and \(\bm{u}_2\) only through their pointwise scalar product. In particular,
\[
\left(\bm{\pi}_{\bm{x}}\bm{u}_1,\bm{u}_2\right)
=
-
\int_0^L
\hat{\pi}_{\bm{x}}(s)\,
\bm{u}_1(s)^\top\bm{u}_2(s)\,\mathrm{d}s.
\]
This continuous identity is not used as a definition in the finite-dimensional algorithm; rather, it indicates the structure of the nodal formula derived in Section~\ref{sec:discrete_operators_FE} and provides a consistency check for the discrete Hessian expression.

\end{remark}
We now pass the function-space geometric and differential operators developed in this section to a finite-element setting and derive their computable matrix representations.

\section{Finite-Element Discretization and Algorithm Implementation}\label{sec:fe_discretization}

In this section, we carry over the affine-transversal structure and the ambient metric consistently from the continuous formulation of Problem~\eqref{Rod optimization problem} through finite-element discretization to algebraic implementation. We first introduce finite-element approximations of \(\mathcal{M}\) and \(\mathcal{M}^B\), together with the corresponding discrete projections and retractions. We then derive discrete first- and second-order derivative formulas and their matrix representations, and formulate the corresponding Riemannian trust-region method in implementable form.

\subsection{Finite element approximation of \texorpdfstring{\eqref{Rod optimization problem}}{}}\label{sec:fe_spaces}

We begin with a quadratic finite element approximation of the ambient space \(\mathcal{E}=H^1(0,L;\mathbb{R}^3)\). Let \(\mathcal{T}_h=\{s_i\}_{i=0}^{n_h}\) denote a partition of \([0,L]\), \(0=s_0<s_1<\cdots<s_{n_h}=L\), and, for each \(0\le i\le n_h-1\), let \(P_2(s_i,s_{i+1})\) be the space of \(\mathbb{R}^3\)-valued polynomials of degree at most two on \([s_i,s_{i+1}]\). The finite element approximation of \(\mathcal{E}\) is
\begin{equation*}
E_h := \left\{ \bm{v}_h \in C^0([0,L];\mathbb{R}^3)\;\Big|\; \bm{v}_h|_{[s_i,s_{i+1}]} \in P_2(s_i,s_{i+1}),\ 0\le i\le n_h-1 \right\},
\end{equation*}
whose degrees of freedom are the values
\[
\left\{\bm{v}_h(s_i)\right\}_{i=0}^{n_h}
\quad\text{and}\quad
\left\{\bm{v}_h\left(\tfrac{s_i+s_{i+1}}{2}\right)\right\}_{i=0}^{n_h-1}.
\]
The corresponding approximation of \(\mathcal{E}_0=H_0^1(0,L;\mathbb{R}^3)\) is
\[
E_h^0
:=
\left\{
\bm{v}_h\in E_h\;\big|\;
\bm{v}_h(s_0)=\bm{v}_h(s_{n_h})=0_{\mathbb{R}^3}
\right\}.
\]
Let \(S_h\) and \(S_h^0\) denote the corresponding scalar finite-element spaces, so that \(E_h=(S_h)^3\) and \(E_h^0=(S_h^0)^3\). We write \(Q_h^{\rm sc}:S_h\to S_h^0\) for the scalar \(H^1\)-orthogonal projection; the vector projection \(\bm{Q}_h:E_h\to E_h^0\) is its componentwise extension.

Since every function in \(E_h\) is uniquely determined by its values at the vertices and midpoints of \(\mathcal{T}_h\), it is convenient to enumerate all such nodes by \(N=\{t_i\}_{i=0}^{2n_h}\), where \(t_0=s_0\), \(t_{2i}=s_i\), and \(t_{2i-1}=\tfrac{s_{i-1}+s_i}{2}\) for \(i=1,\dots,n_h\).
Let \(\{\varphi_i\}_{i=0}^{2n_h}\) denote the standard scalar quadratic nodal basis, characterized by
\(\varphi_i(t_j)=\delta_{ij}\), \(0\le i,j\le 2n_h\). For any \(\bm{x}\in\mathcal{E}\), its nodal interpolant in \(E_h\) is \(\bm{x}_h=\sum_{i=0}^{2n_h}\bm{x}(t_i)\varphi_i\).

To ensure that the nonlinear algebraic operations encountered below remain inside \(E_h\), we introduce the discrete (nodal) product
\[
(\bm{u}_h^\top\bm{v}_h)\bm{x}_h
:=
\sum_{i=0}^{2n_h}
\left(\bm{u}_h(t_i)^\top\bm{v}_h(t_i)\right)\bm{x}_h(t_i)\,\varphi_i.
\]

The construction of a discrete manifold requires special care, since standard finite element spaces are linear and do not preserve nonlinear pointwise constraints. To address this issue, we employ a nodal projection strategy and enforce the manifold constraint only at the finite element nodes. Similar ideas have been widely used in the discretization of manifold-valued problems and have been rigorously analyzed in the numerical analysis literature. We refer to Bartels \cite{bartels2015numerical} for an overview of nodal projection techniques and to Sander \cite{sander2012geodesic} for intrinsic alternatives based on geodesic finite elements.

Following the nodal projection approach, the manifold \(\mathcal{M}\) is approximated by the nodal manifold
\[
\mathcal{M}_h
:=
\left\{
\bm{x}_h\in E_h\;\Big|\;
\bm{x}_h(t_i)\in \mathbb{S}^2\ \forall t_i\in N,\ 
\bm{x}_h(t_0)=\bm{e}_0,\ 
\bm{x}_h(t_{2n_h})=\bm{e}_L
\right\}.
\]
The corresponding tangent space at \(\bm{x}_h\in\mathcal{M}_h\) is
\[
\mathrm{T}_{\bm{x}_h}\mathcal{M}_h
:=
\left\{
\bm{v}_h\in E_h^0\;\Big|\;
\bm{v}_h(t_i)\in \mathrm{T}_{\bm{x}_h(t_i)}\mathbb{S}^2\ \forall t_i\in N
\right\}.
\]

We next discretize the pointwise projection \(\bm{P}^S\) defined in \eqref{pointwise projection}. For \(\bm{x}_h\in\mathcal{M}_h\), the discrete operator
\(\bm{P}_{h,\bm{x}_h}^S:E_h\to E_h\) is defined by nodal projection,
\[
\bm{P}_{h,\bm{x}_h}^S\bm{u}_h=\bm{z}_h\in E_h,
\quad
\bm{z}_h(t_i)=P^S_{\bm{x}_h(t_i)}(\bm{u}_h(t_i))=\bm{u}_h(t_i)-\bigl(\bm{u}_h(t_i)^\top\bm{x}_h(t_i)\bigr)\bm{x}_h(t_i),
\quad \forall t_i\in N.
\]
It is straightforward to verify that, for \(\bm{u}_h\in E_h^0\) and \(\bm{v}_h\in \mathrm{T}_{\bm{x}_h}\mathcal{M}_h\),
\begin{equation*}
\bm{P}_{h,\bm{x}_h}^S\bm{u}_h\in \mathrm{T}_{\bm{x}_h}\mathcal{M}_h,
\qquad
\bm{P}_{h,\bm{x}_h}^S\bm{v}_h=\bm{v}_h,
\end{equation*}
and consequently
\begin{equation}\label{PxhSEh0=TxMh}
\bm{P}_{h,\bm{x}_h}^S E_h^0=\mathrm{T}_{\bm{x}_h}\mathcal{M}_h.
\end{equation}

To obtain the discrete analogue of \(\bm{P}_{\bm{x}}\) defined in \eqref{projection Px}, denote by \(\bm{Q}_h:E_h\to E_h^0\) the \(H^1\)-orthogonal projection onto \(E_h^0\), and set
\[
\bm{P}_{h,\bm{x}_h}:=\bm{P}_{h,\bm{x}_h}^S\bm{Q}_h.
\]
The properties relating \(\bm{P}_{h,\bm{x}_h}\), \(\bm{P}_{h,\bm{x}_h}^S\), and \(B^*\) are collected in Proposition~\ref{prop:discrete_projection_identities}.

We now turn to the discretization of the linear constraint operator \(B\). Since every \(\bm{u}_h\in E_h\) is piecewise quadratic, \(B\) admits the exact nodal representation
\begin{equation}\label{eqn:B}
B\bm{u}_h=\sum_{i=0}^{2n_h}w_i\bm{u}_h(t_i),
\qquad \forall \bm{u}_h\in E_h,    
\end{equation}
where
$
w_i:=\int_0^L \varphi_i(s)\,\mathrm{d}s.
$
The adjoint \(B^*:\mathbb{R}^3\to E_h\), defined by
\[
\bigl(B^*\delta,\bm{z}_h\bigr)=\bigl\langle \delta,B\bm{z}_h\bigr\rangle,
\qquad \forall \delta\in \mathbb{R}^3,\ \bm{z}_h\in E_h,
\]
is given nodally by
\[
[B^*\delta](t_i)=\delta,
\qquad \forall \delta\in\mathbb{R}^3,\ \forall t_i\in N.
\]

We are now in a position to formulate the fully discrete optimization 
problem. The discrete feasible set is defined by
\[
\mathcal{M}_h^B
:=
\mathcal{M}_h\cap
\left\{
\bm{x}_h\in E_h\mid B\bm{x}_h=\bm{y}_L-\bm{y}_0
\right\}.
\]
Thus, discrete feasibility refers to the nodal sphere and endpoint tangent constraints together with the discrete affine constraint above.
We define
\[
J_h(\bm x_h)
:=
\frac{EI}{2}\int_0^L|\bm x_h'(s)|^2\,\mathrm ds
+\frac{\kappa}{2}\sum_{i=0}^{2n_h}w_i|\bm x_h(t_i)|^2
-(\bm f,C\bm x_h)_{\mathcal E^*,\mathcal E},
\qquad
J_h^B:=J_h|_{\mathcal M_h^B}.
\]
The fully discrete counterpart of \eqref{Rod optimization problem} reads as follows.
\begin{equation}\label{J^B_h}
\min_{\bm{x}_h\in\mathcal{M}_h^B}\quad J_h^B(\bm{x}_h).
\end{equation}

Since \(\sum_iw_i=L\) and \(|\bm x_h(t_i)|=1\) on \(\mathcal M_h^B\), \(\frac{\kappa}{2}\sum_{i=0}^{2n_h}w_i|\bm x_h(t_i)|^2=\frac{\kappa L}{2}\). Thus, this term is constant on \(\mathcal M_h^B\).

\subsection{Discrete projections and retractions on \texorpdfstring{\(\mathcal{M}_h^B\)}{Mh\^{}B}}\label{sec:retraction projection discrete}

We now transfer the constrained geometric constructions developed in \cite{song2026optimization1} to the finite element setting.

For \(\bm{x}_h\in\mathcal{M}_h\) and \(\bm{v}_h\in \mathrm{T}_{\bm{x}_h}\mathcal{M}_h\), the discrete ambient retraction
\[
\bm{R}_{h,\bm{x}_h}:\mathrm{T}_{\bm{x}_h}\mathcal{M}_h\longrightarrow\mathcal{M}_h
\]
is defined nodewise by
\[
\bm{R}_{h,\bm{x}_h}(\bm{v}_h)=\bm{z}_h\in E_h,
\qquad
\bm{z}_h(t_i)=R_{\bm{x}_h(t_i)}\bigl(\bm{v}_h(t_i)\bigr),
\quad \forall\,t_i\in N,
\]
where \(R_{x}:\mathrm{T}_x \mathbb{S}^2\to \mathbb{S}^2\) denotes the pointwise retraction on the sphere defined in \eqref{Rod retraction R}. By direct analogy with the continuous setting, we introduce the discrete reduced operator \(L_{\bm{x}_h}:=B\bm{P}_{h,\bm{x}_h}B^*:\mathbb{R}^3\to\mathbb{R}^3\), which plays the same role as the continuous reduced operator \(L_{\bm{x}}\) in Section~\ref{subsec:MB_geometry}.

The next proposition records the elementary projection identities used in the construction of \(L_{\bm{x}_h}\) and in the implicit retraction below.

\begin{proposition}\label{prop:discrete_projection_identities}

Let \(\bm{x}_h\in\mathcal{M}_h\), let \(1_h\in S_h\) be the scalar finite-element function whose nodal values are all equal to \(1\), and set \(w_h^*:=Q_h^{\rm sc}1_h\in S_h^0\), \(w_i^*:=w_h^*(t_i)\).
Then
\begin{equation}\label{PxhEh0=PxSEh0}
\bm{P}_{h,\bm{x}_h}\bm{v}_h
=
\bm{P}_{h,\bm{x}_h}^S\bm{v}_h,
\qquad
\forall\,\bm{v}_h\in E_h^0,
\end{equation}
and
\begin{equation}\label{PxhEh=TxMh}
\bm{P}_{h,\bm{x}_h}E_h
=
\mathrm{T}_{\bm{x}_h}\mathcal{M}_h.
\end{equation}
Moreover, for every \(\delta\in\mathbb{R}^3\),
\begin{equation}\label{eqn:QB*}
\bm{Q}_hB^*\delta=w_h^*\,\delta,
\qquad
\bm{P}_{h,\bm{x}_h}B^*\delta
=
\bm{P}_{h,\bm{x}_h}^S(w_h^*\,\delta),
\end{equation}
or, equivalently, at the nodes,
\begin{equation}\label{eqn:PhBstar_nodes}
[\bm{Q}_hB^*\delta](t_i)=w_i^*\,\delta,
\qquad
[\bm{P}_{h,\bm{x}_h}B^*\delta](t_i)
=
P^S_{\bm{x}_h(t_i)}(w_i^*\delta),
\qquad i=0,\ldots,2n_h.
\end{equation}
In particular, \(w_0^*=w_{2n_h}^*=0\).

\end{proposition}

\noindent
Indeed, \(\bm{Q}_h\bm{v}_h=\bm{v}_h\) on \(E_h^0\), which gives \eqref{PxhEh0=PxSEh0}; combining this with \eqref{PxhSEh0=TxMh} gives \eqref{PxhEh=TxMh}. Also, \(B^*\delta\) has the constant nodal value \(\delta\), i.e. \(B^*\delta=1_h\delta\) in nodal form. Since \(\bm{Q}_h\) is the componentwise extension of \(Q_h^{\rm sc}\), we have \(\bm{Q}_h(1_h\delta)=(Q_h^{\rm sc}1_h)\delta=w_h^*\delta\). Applying \(\bm{P}_{h,\bm{x}_h}=\bm{P}_{h,\bm{x}_h}^S\bm{Q}_h\) gives \eqref{eqn:QB*}--\eqref{eqn:PhBstar_nodes}. The explicit computation of the coefficients \((w_i^*)_{i=0}^{2n_h}\) is postponed to Section~\ref{sec:matrix_representation}.

Combining \eqref{eqn:B} with \eqref{eqn:PhBstar_nodes} yields the explicit representation
\begin{equation*}
L_{\bm{x}_h}
=
\sum_{i=0}^{2n_h}w_i\,w_i^*\,P^S_{\bm{x}_h(t_i)}
=
\sum_{i=0}^{2n_h}w_i\,w_i^*\,
\bigl(I_3-\bm{x}_h(t_i)\bm{x}_h(t_i)^\top\bigr),
\end{equation*}
which expresses \(L_{\bm{x}_h}\) as a weighted sum of the orthogonal projections onto the tangent planes \(\mathrm{T}_{\bm{x}_h(t_i)}\mathbb{S}^2\), with weights \(w_iw_i^*\).

% \begin{proposition}
%
% For every \(\bm{x}_h\in\mathcal{M}_h^B\), the operator \(L_{\bm{x}_h}\) is self-adjoint. Let \(a_i:=w_iw_i^*\) and \(I_*:=\{i:a_i>0\}\). Since \(w_0^*=w_{2n_h}^*=0\), the endpoint nodes are inactive. Assume that \(a_i\ge0\) for all \(i\) and that \(I_*\) is nonempty. If the active nodal directions do not lie in a single unoriented line, equivalently if there is no \(\delta\in\mathbb{S}^2\) such that \(\bm{x}_h(t_i)=\pm\delta\) for all \(i\in I_*\), then \(L_{\bm{x}_h}\) is invertible. In this case \(L_{\bm{x}_h}^{-1}\) is self-adjoint.
%
% \end{proposition}
% \noindent
% For any \(\delta\in\mathbb{R}^3\),
% \[
% \langle L_{\bm{x}_h}\delta,\delta\rangle
% =
% \sum_{i=0}^{2n_h} a_i\bigl(|\delta|^2-(\bm{x}_h(t_i)^\top\delta)^2\bigr).
% \]
% Since \(a_i\ge0\), this quadratic form vanishes for a nonzero \(\delta\) precisely when \(\delta\) is parallel to every active nodal direction \(\bm{x}_h(t_i)\), \(i\in I_*\). The stated condition is therefore equivalent to positive definiteness of \(L_{\bm{x}_h}\) on \(\mathbb{R}^3\). Invertibility follows, and the inverse of a self-adjoint positive definite matrix is self-adjoint.

\begin{proposition}\label{prop:discrete_Lx_invertibility}
For any \(\bm{x}_h\in\mathcal{M}_h^B\), the operator \(L_{\bm{x}_h}\) is self-adjoint and positive semidefinite.

For the present quadratic finite-element discretization with the exact \(H^1\) inner product, the coefficients \(a_i:=w_iw_i^*\) satisfy
\[
a_0=a_{2n_h}=0,
\qquad
a_i>0,\quad i=1,\ldots,2n_h-1.
\]
Consequently, \(L_{\bm{x}_h}\) is invertible if and only if the interior nodal directions do not lie in a single unoriented line, equivalently, if and only if there is no \(\delta\in\mathbb{S}^2\) such that
\[
\bm{x}_h(t_i)=\pm\delta,
\qquad i=1,\ldots,2n_h-1.
\]
In this case, \(L_{\bm{x}_h}\) is positive definite and \(L_{\bm{x}_h}^{-1}\) is self-adjoint.
\end{proposition}

Set \(\bm c:=\bm y_L-\bm y_0\), \(\eta:=L-|\bm c|>0\), \(h:=\max_j(s_j-s_{j-1})\), and consider the initial sublevel set on which the bending energy is bounded by a mesh-independent constant \(C_b\). If \(L_{\bm x_h}\) is singular, Proposition~\ref{prop:discrete_Lx_invertibility} gives \(\bm x_h(t_i)=\sigma_i\delta\) at every interior node, with \(\delta\in\mathbb S^2\) and \(\sigma_i\in\{-1,1\}\). If two consecutive interior signs differ, then \(\ell_i:=t_{i+1}-t_i\le h/2\), and
\[
\frac{EI}{2}\int_0^L |\bm x_h'|^2\,\mathrm ds
\geq \frac{EI}{2}\frac{|\bm x_h(t_{i+1})-\bm x_h(t_i)|^2}{\ell_i}
\geq \frac{4EI}{h}.
\]
If all interior signs agree, say \(\sigma_i=\sigma\), exact quadrature gives
\[
\eta
\leq |L\sigma\delta-\bm c|
\leq 2(w_0+w_{2n_h})
\leq \frac{2h}{3}.
\]
Thus \(L_{\bm x_h}\) is invertible on this sublevel set whenever
\begin{equation}\label{eq:mesh_energy_condition_Lx}
h<\min\left\{\frac{3\eta}{2},\frac{4EI}{C_b}\right\}.
\end{equation}
Following the argument in
\cite[Proposition~3.1]{song2026optimization1},
the invertibility of \(L_{\bm{x}_h}\) implies that
\(B|_{\mathrm{T}_{\bm{x}_h}\mathcal{M}_h}\)
is surjective. Thus, by the implicit function theorem,
\(\mathcal{M}_h^B\) is a smooth submanifold of
\(\mathcal{M}_h\) in a neighborhood of \(\bm{x}_h\),
with tangent space
\(\mathrm{T}_{\bm{x}_h}\mathcal{M}_h^B
=\mathrm{T}_{\bm{x}_h}\mathcal{M}_h\cap\ker(B)\).

For any \(\bm{x}_h\) in this nondegenerate set, the discrete counterpart of the argument in \cite[Lemma~3.1]{song2026optimization1} yields a radius \(r_{\bm{x}_h}>0\) and a smooth correction map
\[
\delta_{\bm{x}_h}: U_{\bm{x}_h}\subset\mathrm{T}_{\bm{x}_h}\mathcal{M}_h^B\to \mathbb{R}^3,
\]
defined on a neighborhood \(U_{\bm{x}_h}\) of \(0_{\mathcal{E}}\), such that
\[
\bm{R}_{h,\bm{x}_h}\Bigl(
\bm{v}_h-\bm{P}_{h,\bm{x}_h}B^*\delta_{\bm{x}_h}(\bm{v}_h)
\Bigr)\in\mathcal{M}_h^B
\quad\text{for all}\ \bm{v}_h\in U_{\bm{x}_h}\ \text{with}\ \|\bm{v}_h\|< r_{\bm{x}_h}.
\]

Using the nodal identity for \(\bm{P}_{h,\bm{x}_h}B^*\) in Proposition~\ref{prop:discrete_projection_identities}, \(\delta_{\bm{x}_h}(\bm{v}_h)\) is determined numerically by solving the nonlinear equation
\begin{equation*}
\sum_{i=0}^{2n_h}
w_i
R_{\bm{x}_h(t_i)}
\Bigl(
\bm{v}_h(t_i)-P^S_{\bm{x}_h(t_i)}\,w_i^*\delta
\Bigr)
=
\bm{y}_L-\bm{y}_0,
\qquad \delta\in\mathbb{R}^3.
\end{equation*}
Since the unknown is only \(\delta\in\mathbb{R}^3\), this correction step is low-dimensional compared with the trust-region subproblem.

Accordingly, the discrete retraction
\(\bm{R}_{h,\bm{x}_h}^B:U_{\bm{x}_h}\subset\mathrm{T}_{\bm{x}_h}\mathcal{M}_h^B\to\mathcal{M}_h^B\) is defined by
\[
\bm{R}_{h,\bm{x}_h}^B(\bm{v}_h)
:=
\bm{R}_{h,\bm{x}_h}\Bigl(
\bm{v}_h-\bm{P}_{h,\bm{x}_h}B^*\delta_{\bm{x}_h}(\bm{v}_h)
\Bigr).
\]

\begin{theorem}
For each \(\bm{x}_h\in\mathcal{M}_h^B\) satisfying the nondegeneracy condition in Proposition~\ref{prop:discrete_Lx_invertibility}, the mapping \(\bm{R}_{h,\bm{x}_h}^B\) is a local retraction on \(\mathcal{M}_h^B\). More precisely, there exists \(r_{\bm{x}_h}>0\) such that
\[
\bm{R}_{h,\bm{x}_h}^B(\bm{v}_h)\in\mathcal{M}_h^B
\qquad\text{for all}\ \bm{v}_h\in \mathrm{T}_{\bm{x}_h}\mathcal{M}_h^B\ \text{with}\ \|\bm{v}_h\|< r_{\bm{x}_h},
\]
and
\[
\bm{R}_{h,\bm{x}_h}^B(0)=\bm{x}_h,
\qquad
\left.\frac{\mathrm{d}}{\mathrm{d}\alpha}\bm{R}_{h,\bm{x}_h}^B(\alpha\bm{v}_h)\right|_{\alpha=0}
=
\bm{v}_h,
\qquad \forall \bm{v}_h\in \mathrm{T}_{\bm{x}_h}\mathcal{M}_h^B.
\]
\end{theorem}

\begin{proof}
Since \(D\bm{R}_{h,\bm{x}_h}(0)\) is the identity on
\(\mathrm{T}_{\bm{x}_h}\mathcal{M}_h\), the partial derivatives of the correction
equation at \((\bm{v}_h,\delta)=(0,0)\) with respect to \(\delta\) and
\(\bm{v}_h\) are \(-L_{\bm{x}_h}\) and
\(B|_{\mathrm{T}_{\bm{x}_h}\mathcal{M}_h^B}=0\), respectively.
The implicit function theorem therefore gives a smooth local correction
with \(\delta_{\bm{x}_h}(0)=0\) and \(D\delta_{\bm{x}_h}(0)=0\).
The retraction properties follow by substitution and the chain rule.
\end{proof}

Henceforth, we restrict the geometric constructions on \(\mathcal{M}_h^B\) to its regular part, where \(L_{\bm{x}_h}\) is invertible.
The discrete projection onto the constrained tangent space is defined by
\[
\bm{P}_{h,\bm{x}_h}^B
:=
\bm{P}_{h,\bm{x}_h}
-
\bm{P}_{h,\bm{x}_h}B^*L_{\bm{x}_h}^{-1}B\bm{P}_{h,\bm{x}_h},
\qquad \bm{x}_h\in\mathcal{M}_h^B,
\quad \lambda_{\min}(L_{\bm{x}_h})>0.
\]

\begin{proposition}\label{prop:projection discretize properties}
For every \(\bm{x}_h\in\mathcal{M}_h^B\) satisfying \(\lambda_{\min}(L_{\bm{x}_h})>0\), the operator \(\bm{P}_{h,\bm{x}_h}^B:E_h\to E_h\) satisfies
\[
\bm{P}_{h,\bm{x}_h}^B\bm{u}_h \in \mathrm{T}_{\bm{x}_h}\mathcal{M}_h^B,
\qquad \forall \bm{u}_h\in E_h,
\]
and
\[
\bm{P}_{h,\bm{x}_h}^B\bm{v}_h=\bm{v}_h,
\qquad \forall \bm{v}_h\in \mathrm{T}_{\bm{x}_h}\mathcal{M}_h^B.
\]
In particular, \(\bigl(\bm{P}_{h,\bm{x}_h}^B\bigr)^2=\bm{P}_{h,\bm{x}_h}^B\).
\end{proposition}
\noindent The proof follows the lines of Proposition~3.2 in \cite{song2026optimization1}.

As a consequence of Proposition~\ref{prop:projection discretize properties}, we obtain the characterization
\begin{equation*}
\mathrm{T}_{\bm{x}_h}\mathcal{M}_h^B
=
\bm{P}_{h,\bm{x}_h}^B E_h.
\end{equation*}

For later use, the lifted (or pulled-back) objective associated with \(J_h^B\) at \(\bm{x}_h\in\mathcal{M}_h^B\) is defined by
\[
J_{h,\bm{x}_h}^B(\bm{\xi}_h)
:=
J_h^B\Bigl(\bm{R}_{h,\bm{x}_h}^B(\bm{\xi}_h)\Bigr),
\qquad
\bm{\xi}_h\in \mathrm{T}_{\bm{x}_h}\mathcal{M}_h^B,
\]
which is well-defined whenever \(\bm{\xi}_h\) lies in the domain of the local retraction \(\bm{R}_{h,\bm{x}_h}^B\).

\subsection{Discrete first- and second-order derivatives}\label{sec:discrete_operators_FE}

In this subsection, we derive nodal expressions for the discrete first- and second-order derivatives required by the trust-region method. These expressions will subsequently be transferred to matrix form in Section~\ref{sec:matrix_representation}. Define \(A_h:E_h\to E_h\) by
\[
(A_h\bm u_h,\bm v_h)
=EI\int_0^L\bm u_h'(s)\cdot\bm v_h'(s)\,\mathrm ds
+\kappa\sum_{i=0}^{2n_h}w_i\bm u_h(t_i)\cdot\bm v_h(t_i),
\qquad \bm u_h,\bm v_h\in E_h.
\]
We denote by \(\grad J_h\) the gradient of \(J_h\) with respect to the same \(H^1\) inner product.

For \(\bm{x}_h\in\mathcal{M}_h^B\), the discrete Riemannian gradient satisfies
\begin{equation}\label{tangent riesz solve}
\bigl(\grad J_h^B(\bm{x}_h),\bm{u}_h\bigr)_{\bm{x}_h}
=
\bigl(\grad J_h(\bm{x}_h),\bm{u}_h\bigr),
\qquad
\forall \bm{u}_h\in \mathrm{T}_{\bm{x}_h}\mathcal{M}_h^B.
\end{equation}
For each nodal basis function \(\varphi_i\), define the discrete load vector \(\bm f_i\in\mathbb{R}^3\) directly from \(\bm f\in\mathcal E^*\) by
\begin{equation}\label{eq:assembled_load_vector}
\bm f_i\cdot\bm{a}
:=
\bigl(\bm{f},C(\varphi_i\bm{a})\bigr)_{\mathcal{E}^*,\mathcal{E}},
\qquad \forall\,\bm{a}\in\mathbb{R}^3.
\end{equation}
Thus, for \(\bm{u}_h=\sum_{i=0}^{2n_h}\bm{u}_h(t_i)\varphi_i\),
\[
\bigl(\bm{f},C\bm{u}_h\bigr)_{\mathcal{E}^*,\mathcal{E}}
=
\sum_{i=0}^{2n_h}\bm f_i\cdot\bm{u}_h(t_i).
\]
Consequently, for any \(\bm{u}_h\in E_h\),
\begin{multline*}
\bigl(\grad J_h(\bm{x}_h),\bm{u}_h\bigr)
=
\sum_{i=0}^{2n_h}
\Biggl\langle
\sum_{j=0}^{2n_h}
\left(
EI\int_0^L\varphi_i'(s)\varphi_j'(s)\,\mathrm{d}s
+\kappa w_i\delta_{ij}
\right)\bm{x}_h(t_j)
-\bm f_i,
\bm{u}_h(t_i)
\Biggr\rangle.
\end{multline*}
This motivates the definition of the weighted nodal representative \(g_{\bm{x}_h}\in E_h\) of the first variation by
\begin{equation}\label{eq:gxh_discrete_revised}
g_{\bm{x}_h}(t_i)
:=
\frac{1}{w_i}
\left[
\sum_{j=0}^{2n_h}
\left(
EI\int_0^L\varphi_i'(s)\varphi_j'(s)\,\mathrm{d}s
+\kappa w_i\delta_{ij}
\right)\bm{x}_h(t_j)
-\bm f_i
\right],
\end{equation}
so that
\begin{equation}\label{eq:first_derivative_FE_revised}
\bigl(\grad J_h^B(\bm{x}_h),\bm{u}_h\bigr)_{\bm{x}_h}
=
\bigl(\grad J_h(\bm{x}_h),\bm{u}_h\bigr)
=
\sum_{i=0}^{2n_h} w_i
\bigl\langle g_{\bm{x}_h}(t_i),\bm{u}_h(t_i)\bigr\rangle,
\qquad
\forall \bm{u}_h\in \mathrm{T}_{\bm{x}_h}\mathcal{M}_h^B.
\end{equation}

The discrete counterpart of \(\Lambda_{\bm{x}}\) in \eqref{eqn:Lambda} is given by
\[
\Lambda_{h,\bm{x}_h}
:=
\operatorname{Id}_{E_h}
-\bm{P}_{h,\bm{x}_h}B^*L_{\bm{x}_h}^{-1}B.
\]
The Hessian of the discrete pullback at the origin, \(\hess J_{h,\bm{x}_h}^B(0)\), is characterized by
\[
\bigl(\hess J_{h,\bm{x}_h}^B(0)[\bm{u}_h],\bm{v}_h\bigr)_{\bm{x}_h}=\bigl(A_h\bm{u}_h,\bm{v}_h\bigr)-\bigl(\grad J_h(\bm{x}_h),
\Lambda_{h,\bm{x}_h}\bigl((\bm{u}_h^\top\bm{v}_h)\bm{x}_h\bigr)\bigr),\quad\forall \bm{u}_h,\bm{v}_h\in\mathrm{T}_{\bm{x}_h}\mathcal{M}_h^B.
\]
Accordingly,
\[
\Lambda_{h,\bm{x}_h}\bigl((\bm{u}_h^\top\bm{v}_h)\bm{x}_h\bigr)
=
\sum_{i=0}^{2n_h}
\left(
(\bm{u}_h(t_i)^\top\bm{v}_h(t_i))\,\bm{x}_h(t_i)
-
P^S_{\bm{x}_h(t_i)}w_i^*L_{\bm{x}_h}^{-1}
\sum_{j=0}^{2n_h}
w_j\,(\bm{u}_h(t_j)^\top\bm{v}_h(t_j))\,\bm{x}_h(t_j)
\right)\varphi_i,
\]
and a direct computation, using the self-adjointness of \(L_{\bm{x}_h}^{-1}\) and \(P^S_{\bm{x}_h(t_i)}\), gives
\[
\begin{aligned}
&\bigl(\grad J_h(\bm{x}_h), \Lambda_{h,\bm{x}_h}\bigl((\bm{u}_h^\top\bm{v}_h)\bm{x}_h\bigr)\bigr)\\
=&\sum_{i=0}^{2n_h} w_i\left\langle g_{\bm{x}_h}(t_i),\, (\bm{u}_h(t_i)^\top\bm{v}_h(t_i))\,\bm{x}_h(t_i)-P_{\bm{x}_h(t_i)}^Sw_i^*L_{\bm{x}_h}^{-1}\sum_{j=0}^{2n_h}w_j\, (\bm{u}_h(t_j)^\top\bm{v}_h(t_j))\,\bm{x}_h(t_j)\right\rangle\\
=&\sum_{i=0}^{2n_h}\left\langle \bm{x}_h(t_i)^\top\left[ w_ig_{\bm{x}_h}(t_i)- w_iL_{\bm{x}_h}^{-1}\sum_{j=0}^{2n_h}w_jw_j^* P_{\bm{x}_h(t_j)}^Sg_{\bm{x}_h}(t_j)\right]\bm{u}_h(t_i),\, \bm{v}_h(t_i)\right\rangle.
\end{aligned}
\]
Therefore,
\[
\bigl(
\grad J_h(\bm{x}_h),
\Lambda_{h,\bm{x}_h}\bigl((\bm{u}_h^\top\bm{v}_h)\bm{x}_h\bigr)
\bigr)
=
\sum_{i=0}^{2n_h}
w_i\,\hat{\pi}_{\bm{x}_h}(t_i)\,
\bigl\langle \bm{u}_h(t_i),\bm{v}_h(t_i)\bigr\rangle,
\]
where \(\hat{\pi}_{\bm{x}_h}\) is the scalar nodal finite element function
\begin{equation*}
\hat{\pi}_{\bm{x}_h}(t_i)
:=
\bm{x}_h(t_i)^\top
\left[
g_{\bm{x}_h}(t_i)
-
L_{\bm{x}_h}^{-1}
\sum_{j=0}^{2n_h} w_jw_j^* P^S_{\bm{x}_h(t_j)} g_{\bm{x}_h}(t_j)
\right].
\end{equation*}
Combining these identities, the discrete Hessian bilinear form admits the closed-form expression
\begin{multline}\label{eq:second_derivative_FE_revised}
\bigl(\hess J_{h,\bm{x}_h}^B(0)[\bm{u}_h],\bm{v}_h\bigr)_{\bm{x}_h}=\sum_{i,j=0}^{2n_h}\left(EI\int_0^L\varphi_i'(s)\varphi_j'(s)\,\mathrm{d}s+\kappa w_i\delta_{ij}\right)\bigl\langle \bm{u}_h(t_i),\bm{v}_h(t_j)\bigr\rangle \\
-\sum_{i=0}^{2n_h} w_i\bigl\langle\hat{\pi}_{\bm{x}_h}(t_i)\,\bm{u}_h(t_i),\bm{v}_h(t_i)\bigr\rangle.
\end{multline}
The remaining task is to identify each finite element function with its nodal-value matrix and rewrite the resulting trust-region method entirely in matrix form.

\subsection{Matrix representation of the discrete operators}
\label{sec:matrix_representation}

Applying the nodal identification map
\[
\mathfrak{I}_h:E_h\to \mathbb{R}^{(2n_h+1)\times 3},
\qquad
\mathfrak{I}_h(\bm{u}_h)=U=
\begin{bmatrix}
\bm{u}_h(t_0)^\top\\
\bm{u}_h(t_1)^\top\\
\vdots\\
\bm{u}_h(t_{2n_h})^\top
\end{bmatrix},
\]
we identify every finite element function with its nodal-value matrix. Here, \(\bm{x}_h,\bm{u}_h,\bm{v}_h,\bm{p}_h\in E_h\) 
are represented by their nodal-value matrices 
\(X,U,V,P\in\mathbb{R}^{(2n_h+1)\times 3}\), with rows
\[
X=
\begin{bmatrix}
x_0^\top\\
\vdots\\
x_{2n_h}^\top
\end{bmatrix},
\qquad
U=
\begin{bmatrix}
u_0^\top\\
\vdots\\
u_{2n_h}^\top
\end{bmatrix},
\qquad 
V=
\begin{bmatrix}
v_0^\top\\
\vdots\\
v_{2n_h}^\top
\end{bmatrix},
\qquad
P=
\begin{bmatrix}
p_0^\top\\
\vdots\\
p_{2n_h}^\top
\end{bmatrix},
\qquad
x_i,u_i,v_i,p_i\in\mathbb{R}^3.
\]
We further introduce the constant vectors
\[
\mathbf{1}:=(1,\ldots,1)^\top\in\mathbb{R}^{2n_h+1},
\qquad
\bm{w}:=(w_0,\ldots,w_{2n_h})^\top,
\]
and the diagonal matrices
\[
D_w:=\operatorname{diag}(w_0,\dots,w_{2n_h}),
\qquad
W_*:=\operatorname{diag}(w_0^*,\dots,w_{2n_h}^*).
\]
Note that \(\mathbf{1}\) is precisely the nodal-value vector of \(1_h\).

\medskip
\noindent\textbf{Stiffness, mass, and inner products.}
We introduce the \(H^1\) Gram matrix 
\begin{equation*}
M=\bigl[m_{ij}\bigr],\qquad
m_{ij}=\int_0^L\bigl(\varphi_i'(s)\varphi_j'(s)+\varphi_i(s)\varphi_j(s)\bigr)\,\mathrm{d}s,
\end{equation*}
and the matrix of the ambient second variation
\begin{equation}\label{eq:H_matrix_revised}
H=\bigl[h_{ij}\bigr],\qquad
h_{ij}=EI\int_0^L\varphi_i'(s)\varphi_j'(s)\,\mathrm{d}s+\kappa w_i\delta_{ij}.
\end{equation}
The matrix \(M\) endows \(\mathbb{R}^{(2n_h+1)\times 3}\) with the inner 
product
\begin{equation*}
\langle U,V\rangle_M:=\operatorname{tr}\bigl(U^\top M V\bigr),
\qquad
\|U\|_M:=\sqrt{\langle U,U\rangle_M}.
\end{equation*}
Moreover, since \(\sum_{j=0}^{2n_h}\varphi_j\equiv 1\), the identity 
\(M\mathbf{1}=\bm{w}\) holds.

The scalar projection \(Q_h^{\rm sc}\) and its componentwise extension \(\bm{Q}_h\) share the nodal matrix
\begin{equation*}
Q=WM,
\qquad
W=
\begin{bmatrix}
0 & 0 & 0\\
0 & M_{I_h,I_h}^{-1} & 0\\
0 & 0 & 0
\end{bmatrix},
\end{equation*}
where \(I_h:=\{1,\dots,2n_h-1\}\) indexes the interior nodes. Thus
\(\mathfrak{I}_h(\bm{Q}_h\bm{u}_h)=QU\) for every \(\bm{u}_h\in E_h\).
The block form of \(W\) and the symmetry of \(M\) give \(W^\top=W\) and \(WMW=W\).
Since \(Q^\top=MW\), we have \(M^{-1}Q^\top=W\).

\medskip
\noindent\textbf{Computation of \(\bm{w}^*\).}
Recall that the scalar function \(w^*_h=Q_h^{\rm sc}1_h\in S_h^0\) was introduced in Proposition~\ref{prop:discrete_projection_identities} together with its nodal values \(w_i^*=w^*_h(t_i)\). The nodal-value vector of \(w^*_h\) is
\begin{equation}\label{eq:wstar_matrix_revised}
\bm{w}^*:=(w_0^*,\dots,w_{2n_h}^*)^\top
=Q\mathbf{1}=WM\mathbf{1}=W\bm{w},
\end{equation}
so that \(\bm{w}^*_{I_h}=M_{I_h,I_h}^{-1}\bm{w}_{I_h}\) and 
\(w_0^*=w_{2n_h}^*=0\), in agreement with Proposition~\ref{prop:discrete_projection_identities}.

\medskip
\noindent\textbf{Operator $B$ and its adjoint.}
Under the nodal identification map, \(B:E_h\to\mathbb{R}^3\) becomes
\begin{equation*}
\mathcal{B}(U):=U^\top \bm{w}=\sum_{i=0}^{2n_h}w_i u_i\in\mathbb{R}^3,
\end{equation*}
whereas its adjoint \(B^*:\mathbb{R}^3\to E_h\) is represented by
\begin{equation}\label{eq:Bstar_matrix_realization}
\mathcal{B}^*(\delta):=\mathbf{1}\delta^\top\in\mathbb{R}^{(2n_h+1)\times 3},
\qquad
\forall \delta\in\mathbb{R}^3.
\end{equation}
Combining \eqref{eq:Bstar_matrix_realization} with 
\eqref{eq:wstar_matrix_revised} gives the matrix realization of 
\(\bm{Q}_hB^*\),
\[
Q\,\mathcal{B}^*(\delta)=Q\mathbf{1}\delta^\top=\bm{w}^*\delta^\top,
\]
whose \(i\)-th row equals \((w_i^*\delta)^\top\), in agreement with 
\eqref{eqn:QB*}.

\medskip
\noindent\textbf{Projection on \(\mathcal{M}^B_h\).}
The projection \(\bm{P}_{h,\bm{x}_h}^B\) takes the form
\begin{equation*}
\mathcal{P}_X^B:=\widehat{\mathcal{P}}_X\, Q,
\end{equation*}
where \(\widehat{\mathcal{P}}_X:\mathbb{R}^{(2n_h+1)\times 3}\to\mathbb{R}^{(2n_h+1)\times 3}\) is given rowwise by
\begin{equation*}
\bigl[\widehat{\mathcal{P}}_X(U)\bigr]_i
=
P^S_{x_i}u_i
-
P^S_{x_i}\,w_i^{*}L_X^{-1}\sum_{j=0}^{2n_h}w_j\, P^S_{x_j}u_j,
\qquad
i=0,\dots,2n_h,
\end{equation*}
where
\begin{equation*}
L_X
=
\sum_{i=0}^{2n_h}w_i w_i^{*} P^S_{x_i}
=
\sum_{i=0}^{2n_h}w_i w_i^{*}\bigl(I_3-x_i x_i^\top\bigr).
\end{equation*}
For \(X=\mathfrak{I}_h(\bm{x}_h)\) with \(\bm{x}_h\in\mathcal{M}_h^B\) and \(L_X\) invertible, the two tangent spaces have the matrix representations
\begin{equation*}
\T_X:=\mathfrak{I}_h(\mathrm{T}_{\bm{x}_h}\mathcal{M}_h),
\qquad
\T_X^B:=\mathfrak{I}_h(\mathrm{T}_{\bm{x}_h}\mathcal{M}_h^B)
=\T_X\cap\ker\mathcal{B}
=\operatorname{ran}\mathcal{P}_X^B.
\end{equation*}

Let \((\bm{P}_{h,\bm{x}_h}^B)^{*}\) denote the adjoint of \(\bm{P}_{h,\bm{x}_h}^B\) with respect to the inner product \((\cdot,\cdot)\) on \(E_h\), characterized by
\begin{equation*}
\left(\bm{P}_{h,\bm{x}_h}^B \bm{u}_h,\,\bm{v}_h\right)
=
\left(\bm{u}_h,\,(\bm{P}_{h,\bm{x}_h}^B)^{*}\bm{v}_h\right),
\qquad
\forall\,\bm{u}_h,\bm{v}_h\in E_h.
\end{equation*}
Under the isomorphism \(\mathfrak{I}_h\), the inner product \((\cdot,\cdot)\) corresponds to the \(M\)-weighted inner product \(\langle\cdot,\cdot\rangle_M\) on \(\mathbb{R}^{(2n_h+1)\times 3}\). Accordingly, $(\bm P_{h,\bm{x}_h}^B)^*$ corresponds to the $M$-adjoint of $\mathcal P_X^B$, namely the unique operator \((\mathcal{P}_X^B)^{*}\) satisfying
\begin{equation*}
\bigl\langle \mathcal{P}_X^B U,\,V \bigr\rangle_M
=
\bigl\langle U,\,(\mathcal{P}_X^B)^{*} V \bigr\rangle_M,
\qquad
\forall\,U,V\in\mathbb{R}^{(2n_h+1)\times 3}.
\end{equation*}
Let \(\widehat{\mathcal{P}}_X^\dagger\) denote the adjoint of \(\widehat{\mathcal{P}}_X\) with respect to the Frobenius inner product
\(\langle U,V\rangle_F:=\operatorname{tr}(U^\top V)\).
Since \(\mathcal{P}_X^B=\widehat{\mathcal{P}}_X Q\) and \(\langle U,V\rangle_M=\langle U,MV\rangle_F\), we obtain
\begin{equation*}
(\mathcal{P}_X^B)^{*}=M^{-1}Q^{\top}\widehat{\mathcal{P}}_X^{\dagger}\, M
\mathrel{=}W\widehat{\mathcal{P}}_X^\dagger M,
\end{equation*}
where
\begin{equation*}
\bigl[\widehat{\mathcal{P}}_X^{\dagger}(U)\bigr]_i
=
P^S_{x_i}u_i
-
P^S_{x_i}\,w_i\, L_X^{-1}\sum_{j=0}^{2n_h}w_j^* P^S_{x_j}u_j,
\qquad
i=0,\dots,2n_h.
\end{equation*}

\medskip
\noindent\textbf{Retraction on $\mathcal{M}^B_h$.} For the retraction formula, we distinguish the nodal sphere projection
\[
\bigl[\mathcal{P}_X^S(U)\bigr]_i:=P^S_{x_i}u_i,\qquad i=0,\ldots,2n_h,
\]
from the projection \(\mathcal{P}_X^B\). The affine correction in the implicit retraction uses the base-manifold projection, not the projection \(\mathcal{P}_X^B\).
Under the nodal identification, Proposition~\ref{prop:discrete_projection_identities} gives
\[
\mathfrak{I}_h(\bm{P}_{h,\bm{x}_h}B^*\delta)
=
\mathcal{P}_X^S(W_*\mathbf{1}\delta^\top),
\qquad \delta\in\mathbb{R}^3.
\]

The base retraction \(\bm{R}_{h,\bm{x}_h}\) is realized by
\begin{equation*}
\mathcal{R}_X(V)
=
\begin{bmatrix}
R_{x_0}(v_0)^\top\\
R_{x_1}(v_1)^\top\\
\vdots\\
R_{x_{2n_h}}(v_{2n_h})^\top
\end{bmatrix},
\qquad
V=
\begin{bmatrix}
v_0^\top\\
\vdots\\
v_{2n_h}^\top
\end{bmatrix}\in \T_X.
\end{equation*}
For \(V\in\T_X^B\) sufficiently close to zero, the retraction
\(\bm{R}_{h,\bm{x}_h}^B\) on \(\mathcal{M}_h^B\) is represented by
\begin{equation*}
\mathcal{R}_X^B(V)
=
\mathcal{R}_X\bigl(V-\mathcal{P}_X^S(W_*\mathbf{1}\delta_X(V)^\top)\bigr),
\end{equation*}
where \(\delta_X(V)\in\mathbb{R}^3\) is the unique solution near zero of the equation
\(F_X(V,\delta)=\bm{y}_L-\bm{y}_0\), with
\begin{equation}\label{eq:FXV_definition_revised}
F_{X}(V,\delta)
:=
\sum_{i=0}^{2n_h}
w_i
R_{x_i}\bigl(v_i-P^S_{x_i}(w_i^*\delta)\bigr).
\end{equation}

\medskip
\noindent\textbf{First variation and ambient gradient.}
Collect the load vectors defined in \eqref{eq:assembled_load_vector} into the assembled load matrix
\[
L_{\bm f}
:=
\begin{bmatrix}
\bm f_0^\top\\
\vdots\\
\bm f_{2n_h}^\top
\end{bmatrix}
\in\mathbb{R}^{(2n_h+1)\times3}.
\]
We approximate a continuous distributed load \(\bm f\) by its nodal interpolant
\(\bm f_h=\sum_{j=0}^{2n_h}\bm f(t_j)\varphi_j\).
Evaluating \eqref{eq:assembled_load_vector} with \(\bm f_h\) in place of \(\bm f\) gives
\[
\bm f_i[\bm f_h]
\mathrel{=}\int_0^L\bm f_h(s)(C\varphi_i)(s)\,\mathrm{d}s
=
\sum_{j=0}^{2n_h}
\left(\int_0^L\varphi_j(s)
\int_0^s\varphi_i(t)\,\mathrm{d}t\,\mathrm{d}s\right)\bm f(t_j),
\qquad i=0,\ldots,2n_h.
\]
Here \(C\) acts on the basis functions or, equivalently, its \(L^2\)-adjoint acts on \(\bm f_h\).
When \(J_h\) uses the interpolated load, \(L_{\bm f_h}\) replaces \(L_{\bm f}\) in the formulas below.
For a point load \(\bm f_*\) applied at \(s_*\), namely \(\bm f=\bm f_*\delta_{s_*}\), \eqref{eq:assembled_load_vector} directly gives
\[
\bm f_i
=
\left(\int_0^{s_*}\varphi_i(t)\,\mathrm{d}t\right)\bm f_*,
\qquad i=0,\ldots,2n_h;
\]
in particular, an endpoint load at \(s_*=L\) gives \(\bm f_i=w_i\bm f_*\).

The nodal-value matrix of \(g_{\bm{x}_h}\) defined in 
\eqref{eq:gxh_discrete_revised} admits the representation
\[
G_X:=\mathfrak{I}_h(g_{\bm{x}_h})=D_w^{-1}(HX-L_{\bm f}),
\]
or equivalently \(D_wG_X=HX-L_{\bm f}\). Thus \(G_X\) is the weighted nodal representative of the first variation. Set
\[
\widetilde{G}_X^1:=D_wG_X=HX-L_{\bm f},\qquad 
G_X^1:=M^{-1}\widetilde{G}_X^1=M^{-1}(HX-L_{\bm f}),
\]
identity \eqref{eq:first_derivative_FE_revised} becomes
\begin{equation*}
\bigl(\grad J_h(\bm{x}_h),\bm{u}_h\bigr)=\langle G_X^1,U\rangle_M.
\end{equation*}

\medskip
\noindent\textbf{Matrix form of \(\hat{\pi}_{\bm{x}_h}\) and the Hessian.}
Collect the nodal values of \(\hat{\pi}_{\bm{x}_h}\) into the vector
\[
\hat{\pi}_X
:=\bigl(\hat{\pi}_{\bm{x}_h}(t_0),\ldots,\hat{\pi}_{\bm{x}_h}(t_{2n_h})\bigr)^\top
\in\mathbb{R}^{2n_h+1},
\]
where
\[
\hat{\pi}_{\bm{x}_h}(t_i)=\bm{x}_h(t_i)^\top g_{\bm{x}_h}(t_i)-\bm{x}_h(t_i)^\top L_X^{-1}\left(\sum_{j=0}^{2n_h}w_j w_j^*\,P^S_{\bm{x}_h(t_j)}\,g_{\bm{x}_h}(t_j)\right),
\qquad i=0,\dots,2n_h.
\]
The weighted diagonal curvature matrix entering the Hessian is
\begin{equation*}
\Pi_X
:=\operatorname{diag}\bigl(w_0\hat{\pi}_{\bm{x}_h}(t_0),\ldots,w_{2n_h}\hat{\pi}_{\bm{x}_h}(t_{2n_h})\bigr)
=D_w\operatorname{diag}(\hat{\pi}_X).
\end{equation*}
Set
\[
G_X^2:=M^{-1}(H-\Pi_X).
\]
Consequently, \eqref{eq:second_derivative_FE_revised} becomes
\begin{equation*}
\bigl(\hess J_{h,\bm{x}_h}^B(0)[\bm{u}_h],\bm{v}_h\bigr)_{\bm{x}_h}
=
\langle G_X^2 U,V\rangle_M,\qquad \forall\,U,V\in\T_X^B.
\end{equation*}

\medskip
\noindent\textbf{Matrix form of the objective.}
The discrete objective \(J_h^B\) admits the closed-form matrix expression
\begin{equation}\label{eq:JhB_matrix_revised}
\mathcal{J}^B(X)
=
\frac{1}{2}\operatorname{tr}\bigl(X^\top H X\bigr)
-
\operatorname{tr}\bigl(X^\top L_{\bm f}\bigr)=J^B_h(\bm{x}_h),
\qquad
X=\mathfrak{I}_h(\bm{x}_h),\ \bm{x}_h\in\mathcal{M}_h^B,
\end{equation}
where \(H\) is defined in \eqref{eq:H_matrix_revised} and \(L_{\bm f}\) is the assembled load matrix defined above.

% \subsection{Trust-region subproblem in matrix form}\label{sec:matrix_TR_subproblem}
\subsection{Matrix-form Riemannian trust-region method with a projection-induced CG--Steihaug solver}\label{sec:matrix_TR_subproblem}

The fully discrete trust-region subproblem can now be formulated entirely in matrix form. At the current iterate \(X_k\), abbreviate
\[
\T_k^B:=\T_{X_k}^B,\qquad G_k^1:=G_{X_k}^1,\qquad G_k^2:=G_{X_k}^2,\qquad \mathcal{P}_k^B:=\mathcal{P}_{X_k}^B,\qquad (\mathcal{P}_k^B)^*:=(\mathcal{P}_{X_k}^B)^*.
\]
The quadratic model reads
\begin{equation*}
m_k(P)
=
\mathcal{J}^B(X_k)
+
\langle G_k^1,P\rangle_M
+
\frac{1}{2}\langle G_k^2P,P\rangle_M,
\qquad
P\in \T_k^B,
\end{equation*}
and the corresponding subproblem is
\begin{equation}\label{eq:TR_matrix_revised}
\begin{aligned}
\min_{P\in \T_k^B}\quad
&\langle G_k^1,P\rangle_M+\frac{1}{2}\langle G_k^2P,P\rangle_M,\\
\text{s.t.}\quad
&\|P\|_M\le \Delta_k.
\end{aligned}
\end{equation}

Using the matrix representations derived above, we can formulate the complete trust-region method entirely in terms of the nodal matrices. The resulting algorithm consists of an outer trust-region iteration, together with a Newton solver for the retraction and a projection-induced conjugate gradient (PICG)--Steihaug solver for the trust-region subproblem.

\medskip
\noindent\textbf{Main trust-region loop.}
The outer iteration follows the standard trust-region template, with all geometric quantities replaced by their matrix counterparts and the inner product \(\langle\cdot,\cdot\rangle_M\) playing the role of the Riemannian metric. The objective values \(\mathcal{J}^B(X_k)\) and \(\mathcal{J}^B(X_{k,+})\) appearing in the ratio \(\rho_k\) are evaluated using the closed-form expression \eqref{eq:JhB_matrix_revised}.

For a mesh satisfying \eqref{eq:mesh_energy_condition_Lx}, the initial sublevel set
\[
\mathscr{X}_h
:=
\left\{
X=\mathfrak{I}_h(\bm{x}_h)
\;\middle|\;
\bm{x}_h\in\mathcal{M}_h^B,
\ \mathcal{J}^B(X)\le \mathcal{J}^B(X_0)
\right\},
\]
is compact, and the argument leading to \eqref{eq:mesh_energy_condition_Lx} gives the invertibility of \(L_X\) on \(\mathscr{X}_h\). Applying \cite[Theorems~5.1--5.4]{song2026optimization1} in this finite-dimensional setting yields a uniform radius \(\Delta_{\mathrm{RL},h}>0\) such that \(\mathcal{R}_X^B(V)\) is well defined for every \(X\in\mathscr{X}_h\) and \(V\in\T_X^B\) with \(\|V\|_M\le\Delta_{\mathrm{RL},h}\).

\begin{algorithm}[h]
\caption{Matrix-form trust-region method for solving \eqref{J^B_h}}
\label{alg:trust-region-matrix}
\begin{algorithmic}[1]
\State Given \(\bar{\Delta}\in(0,\Delta_{\mathrm{RL},h}]\), \(X_0\in \mathbb{R}^{(2n_h+1)\times 3}\) corresponding to \(\bm{x}_h^0\in\mathcal{M}_h^B\), \(\Delta_0\in(0,\bar{\Delta}]\), and \(r\in[0,\tfrac{1}{4})\).
\State Choose tolerances \(0<\mathrm{tol}_1<1\) and \(\mathrm{tol}_2>0\). Set \(k=0\).
\While{true}
    \State Assemble \(G_k^1\), \(G_k^2\), \(\mathcal{P}_k^B\), and \((\mathcal{P}_k^B)^*\). Set \(\eta_k=\|(\mathcal{P}_k^B)^*G_k^1\|_M\).
    \State \textbf{if} \(\eta_k\le\mathrm{tol}_1\eta_0\) \textbf{then return} \(X_k\).
    \State Compute \(P_k\in \T_k^B\) by approximately solving \eqref{eq:TR_matrix_revised} via Algorithm~\ref{alg:pcg-steihaug-matrix}.
    \State \textbf{if} \(\|P_k\|_M\le\mathrm{tol}_2\) \textbf{then return} \(X_k\) with a small-step flag.
    \State Compute \((\delta_k,\mathrm{flag}_{R,k})\) via Algorithm~\ref{alg:newton-matrix} with \(X=X_k\) and \(V=P_k\).
    \If{\(\mathrm{flag}_{R,k}=\mathrm{failure}\) or \(m_k(P_k)\ge m_k(0)\)}
        \State Set \(X_{k+1}=X_k\), \(\Delta_{k+1}=\tfrac{1}{4}\Delta_k\), \(k\leftarrow k+1\), and continue.
    \EndIf
    \State Set \(X_{k,+}:=\mathcal{R}_{X_k}^B(P_k)\).
    \State Compute \(\rho_k:=\dfrac{\mathcal{J}^B(X_k)-\mathcal{J}^B(X_{k,+})}{m_k(0)-m_k(P_k)}\).
    \If{\(\rho_k<\tfrac{1}{4}\)}
        \State \(\Delta_{k+1}=\tfrac{1}{4}\Delta_k\).
    \Else
        \If{\(\rho_k>\tfrac{3}{4}\) and \(\|P_k\|_M=\Delta_k\)}
            \State \(\Delta_{k+1}=\min(2\Delta_k,\bar{\Delta})\).
        \Else
            \State \(\Delta_{k+1}=\Delta_k\).
        \EndIf
    \EndIf
    \If{\(\rho_k>r\)}
        \State \(X_{k+1}=X_{k,+}\).
    \Else
        \State \(X_{k+1}=X_k\).
    \EndIf
    \State \(k\leftarrow k+1\).
\EndWhile
\end{algorithmic}
\end{algorithm}

\medskip
\noindent\textbf{Termination criterion.} 
The canonical stopping rule for Algorithm~\ref{alg:trust-region-matrix} would monitor the matrix counterpart of \(\|\grad J^B_h(\bm{x}_h)\|\) under the ambient-induced metric; however, evaluating this quantity is computationally expensive, as it requires solving a tangent-space Riesz problem \eqref{tangent riesz solve} to recover \(\grad J^B_h(\bm{x}_h)\) at every iteration. To circumvent this cost, we instead monitor the norm of \((\bm{P}_{h,\bm{x}_h}^B)^{*}\grad J_h(\bm{x}_h)\). As established in Section~6 of~\cite{song2026optimization1}, this quantity is not merely a heuristic surrogate but admits a precise metric-theoretic interpretation: it is the gradient norm of \(J^B_h\) under the projection-induced Riemannian metric introduced in~\cite[Proposition~6.1]{song2026optimization1}.
% Moreover, the uniform equivalence in~\cite[Corollary~6.1]{song2026optimization1}
% \begin{equation*}
% \bigl\|\grad J^B_h(\bm{x}_h)\bigr\|
% \le
% \bigl\|(\bm{P}_{h,\bm{x}_h}^B)^{*}\grad J(\bm{x}_h)\bigr\|
% \le
% K_B\,\bigl\|\grad J^B_h(\bm{x}_h)\bigr\|
% \end{equation*}
% ensures that vanishing of \(\|(\bm{P}_{h,\bm{x}_h}^B)^{*}\grad J(\bm{x}_h)\|\) is equivalent to first-order stationarity.
By the invertibility of \(L_X\) on the compact set \(\mathscr{X}_h\), the equivalence in~\cite[Corollary~6.1]{song2026optimization1} holds uniformly on \(\mathscr{X}_h\): there exists \(K_{B,h}>0\), independent of \(X\in\mathscr{X}_h\), such that
\begin{equation*}
\bigl\|\grad J^B_h(\bm{x}_h)\bigr\|
\le
\bigl\|(\bm{P}_{h,\bm{x}_h}^B)^{*}\grad J_h(\bm{x}_h)\bigr\|
\le
K_{B,h}\,\bigl\|\grad J^B_h(\bm{x}_h)\bigr\|,
\qquad X=\mathfrak{I}_h(\bm{x}_h)\in\mathscr{X}_h.
\end{equation*}
Hence vanishing of \(\|(\bm{P}_{h,\bm{x}_h}^B)^{*}\grad J_h(\bm{x}_h)\|\) is equivalent to first-order stationarity on this set.
Since \(MG_X^1=HX-L_{\bm f}\), the stopping criterion takes the form
\begin{equation}\label{eq:termination_matrix}
\bigl\|(\mathcal{P}_X^B)^{*}G_X^1\bigr\|_M
=
\bigl\|W\widehat{\mathcal{P}}_X^\dagger(HX-L_{\bm f})\bigr\|_M.
\end{equation}
% whose evaluation requires only a matrix--vector product followed by the application of the projection operators. Since \eqref{eq:termination_matrix} is the exact gradient norm under the projection-induced metric, and this metric is uniformly equivalent to the ambient-induced metric on bounded subsets, it provides a rigorous and computationally efficient stopping rule for Algorithm~\ref{alg:trust-region-matrix}.
To apply \(W\) to a matrix \(U\), solve \(M_{I_h,I_h}Z_{I_h}=U_{I_h}\) and set the boundary rows of \(Z\) to zero. The factorization of \(M_{I_h,I_h}\) can be reused across iterations. Evaluating \eqref{eq:termination_matrix} requires no tangent-space Riesz solve.

\medskip
\noindent\textbf{Newton's method for evaluating the retraction.}
For \(X\in\mathscr{X}_h\) and \(V\in\T_X^B\) with \(\|V\|_M\leq\Delta_{\mathrm{RL},h}\), we evaluate \(\mathcal{R}_X^B(V)\) by solving \(F_X(V,\delta)=\bm c\) for \(\delta\in\mathbb{R}^3\). Set
\[
z_i(\delta)
:=
x_i+v_i-w_i^*\delta+w_i^*(x_i^\top\delta)\,x_i,
\qquad i=0,\dots,2n_h.
\]
Using \(R_x(v)=\dfrac{x+v}{|x+v|}\), the residual \(F_{X,V}\) and its Jacobian read
\begin{equation*}
F_{X}(V,\delta)
=
\sum_{i=0}^{2n_h}
w_i\,\frac{z_i(\delta)}{|z_i(\delta)|},
\end{equation*}
\begin{equation*}
\frac{\mathrm{d}}{\mathrm{d}\delta}F_{X}(V,\delta)
=
-\sum_{i=0}^{2n_h}
w_i w_i^*
\left(
\frac{I_3}{|z_i(\delta)|}
-
\frac{z_i(\delta)z_i(\delta)^\top}{|z_i(\delta)|^3}
\right)
\bigl(I_3-x_i x_i^\top\bigr).
\end{equation*}
The correction \(\delta_X(V)\) is then obtained by Newton's method applied to
\begin{equation}\label{eq:newton_target_revised}
F_{X}(V,\delta)=\bm{y}_L-\bm{y}_0.
\end{equation}

\begin{algorithm}[h]
\caption{Newton's method for solving \eqref{eq:newton_target_revised}}
\label{alg:newton-matrix}
\begin{algorithmic}[1]
\State Given \(X\in\mathscr{X}_h\), \(V\in\T_X^B\), a tolerance \(\epsilon_N>0\), and a maximum iteration number \(N_{\max}\).
\State Initialize \(\delta^{(0)}=0_{\mathbb{R}^3}\), \(j=0\), \(\mathrm{flag}_{R}=\mathrm{failure}\), and compute
\(
r^{(0)}:=F_{X}(V,\delta^{(0)})-(\bm{y}_L-\bm{y}_0).
\)
\While{\(\|r^{(j)}\|>\epsilon_N\) and \(j<N_{\max}\)}
    \State Solve
    \(
    \bigl[\tfrac{\mathrm{d}}{\mathrm{d}\delta}F_{X}(V,\delta^{(j)})\bigr]\Delta\delta^{(j)}
    =
    -r^{(j)}.
    \)
    \State Update \(\delta^{(j+1)}=\delta^{(j)}+\Delta\delta^{(j)}\).
    \State Update \(r^{(j+1)}=F_{X}(V,\delta^{(j+1)})-(\bm{y}_L-\bm{y}_0)\).
    \State \(j\leftarrow j+1\).
\EndWhile
\If{\(\|r^{(j)}\|\le \epsilon_N\)}
    \State Set \(\mathrm{flag}_{R}=\mathrm{success}\).
\EndIf
\State \Return \((\delta^{(j)},\mathrm{flag}_{R})\).
\end{algorithmic}
\end{algorithm}
If Algorithm~\ref{alg:newton-matrix} returns a failure flag, the trial point is not used; the outer trust-region loop rejects the step and reduces the trust-region radius. This safeguard is only an implementation-level certification of the implicit retraction solve and does not change the local retraction construction established above.

\medskip
\noindent\textbf{Projection-Induced CG--Steihaug solver.}

As shown in Section~8 of~\cite{song2026optimization1}, a standard intrinsic CG--Steihaug method~\cite{steihaug1983conjugate} can be used to solve~\eqref{eq:TR_matrix_revised}, but its direct matrix realization is not straightforward. Although \(\mathcal{P}_X^B\) maps the ambient matrix space onto \(\T_X^B\), it is generally nonorthogonal with respect to \(\langle\cdot,\cdot\rangle_M\) and does not yield the tangent-space Riesz representatives of the model derivative that serve as the CG residuals. Thus, the initialization and each residual update in the standard realization would require solving a tangent-space Riesz representation problem, which can become a significant computational bottleneck.

Following the projection-induced construction of~\cite[Section~8]{song2026optimization1}, we retain the quadratic model and the \(M\)-norm trust-region constraint in~\eqref{eq:TR_matrix_revised}, but carry out the inner CG recursion with respect to the discrete projection-induced metric
\[
\langle U,Z\rangle_X^{\mathrm{proj}}
:=
\left\langle
\left(
\left.\mathcal{P}_X^B(\mathcal{P}_X^B)^*
\right|_{\T_X^B}
\right)^{-1}U,
Z
\right\rangle_M,
\qquad U,Z\in\T_X^B.
\]
The inverse in this definition characterizes the metric but need not be formed or applied in the implementation. Indeed, for any ambient matrix \(V\) and any \(Z\in\T_X^B\),
\[
\left\langle
\mathcal{P}_X^B(\mathcal{P}_X^B)^*V,Z
\right\rangle_X^{\mathrm{proj}}
=
\langle V,Z\rangle_M.
\]
Thus, \(\mathcal{P}_X^B(\mathcal{P}_X^B)^*V\) is the exact Riesz representative, with respect to \(\langle\cdot,\cdot\rangle_X^{\mathrm{proj}}\), of the functional \(Z\mapsto\langle V,Z\rangle_M\), and the CG residuals can be obtained by explicit operator applications rather than tangent-space solves. Using \(Q=WM\) and \(WMW=W\), we obtain
\begin{equation*}
\mathcal{P}_X^B(\mathcal{P}_X^B)^{*}
\mathrel{=}\widehat{\mathcal{P}}_X\,WMW\,\widehat{\mathcal{P}}_X^\dagger M
=\widehat{\mathcal{P}}_X\,W\,\widehat{\mathcal{P}}_X^{\dagger}\,M,
\end{equation*}
which leads to the following fully explicit realization of the projection-induced CG--Steihaug method.

\begin{algorithm}[h]
\caption{Projection-Induced CG--Steihaug method for approximately solving \eqref{eq:TR_matrix_revised}}
\label{alg:pcg-steihaug-matrix}
\begin{algorithmic}[1]
\State Given \(G_k^1\), \(G_k^2\), \(\mathcal{P}_k^B\), \((\mathcal{P}_k^B)^*\), \(\Delta_k\), a tolerance \(\epsilon_{CG}>0\), and the initial point \(P_0=0_{\mathbb{R}^{(2n_h+1)\times 3}}\).
\State Set \(j=0\) and \(N_0=G_k^1\). Compute \(Y_0=\mathcal{P}_k^B(\mathcal{P}_k^B)^*N_0\), and set \(D_0=-Y_0\).
\State By the test in Algorithm~\ref{alg:trust-region-matrix}, \(\langle N_0,Y_0\rangle_M=\eta_k^2>0\).
\While{true}
    \If{\(\langle G_k^2D_j,D_j\rangle_M\le 0\)}
        \State Find \(\tau\) such that \(P=P_j+\tau D_j\) minimizes \eqref{eq:TR_matrix_revised} and satisfies \(\|P\|_M=\Delta_k\); \Return \(P\).
    \Else
        \State Compute
        \(
        \alpha_j=\dfrac{\langle N_j,Y_j\rangle_M}{\langle G_k^2D_j,D_j\rangle_M}.
        \)
        \State Update \(P_{j+1}=P_j+\alpha_jD_j\).
        \If{\(\|P_{j+1}\|_M\ge \Delta_k\)}
            \State Find \(\tau\ge 0\) such that \(P=P_j+\tau D_j\) satisfies \(\|P\|_M=\Delta_k\); \Return \(P\).
        \EndIf
        \State Compute \(N_{j+1}=N_j+\alpha_j G_k^2D_j\).
        \State Compute \(Y_{j+1}=Y_j+\alpha_j\,\mathcal{P}_k^B(\mathcal{P}_k^B)^*G_k^2D_j\).
        \If{\(\sqrt{\langle N_{j+1},Y_{j+1}\rangle_M} \le \epsilon_{CG}\sqrt{\langle N_0,Y_0\rangle_M}\)}
            \State \Return \(P=P_{j+1}\).
        \EndIf
        \State Compute
        \(
        \beta_{j+1}
        =
        \dfrac{\langle N_{j+1},Y_{j+1}\rangle_M}{\langle N_j,Y_j\rangle_M}.
        \)
        \State Update \(D_{j+1}=-Y_{j+1}+\beta_{j+1}D_j\).
    \EndIf
    \State Set \(j=j+1\).
\EndWhile
\end{algorithmic}
\end{algorithm}

By \cite[Section~8]{song2026optimization1}, the CG--Steihaug method with the projection-induced metric satisfies the standard residual orthogonality, conjugacy, and Cauchy-decrease properties. In the present matrix setting, the identity \(\mathcal{P}_k^B(\mathcal{P}_k^B)^*=\widehat{\mathcal{P}}_{X_k}W\widehat{\mathcal{P}}_{X_k}^{\dagger}M\) shows that \(Y_j=\mathcal{P}_k^B(\mathcal{P}_k^B)^*N_j\) is the projection-induced Riesz representative of the residual functional represented by \(N_j\). Hence Algorithm~\ref{alg:pcg-steihaug-matrix} is the matrix realization of the projection-induced CG--Steihaug method in \cite[Algorithm~5]{song2026optimization1}. Also, \(Y_j\in\T_k^B\), while \(D_j\in\T_k^B\) follows by induction from \(D_0=-Y_0\) and \(D_{j+1}=-Y_{j+1}+\beta_{j+1}D_j\). Moreover, \(\langle N_j,Y_j\rangle_M\) is the squared residual norm under this metric, and the boundary step uses the same \(M\)-norm as in \eqref{eq:TR_matrix_revised}. Thus, the Cauchy-decrease condition required by \cite[Theorem~8.1]{song2026optimization1} follows from \cite[Proposition~8.3 and Remark~8.5]{song2026optimization1}.

\section{Extensions.}\label{sec:extensions}
For clarity, the preceding sections focus on the static torsion-free model with dead loading and clamped boundary data. We now discuss adaptations of the same computational framework to other boundary conditions, nonconservative loads, dynamical problems, and torsional effects.

\subsection{Other boundary conditions.}\label{subsec:4_1}
In the preceding sections, we restricted our consideration to a rod clamped at both ends, which corresponds to the boundary conditions \(\{\Ty(0)=\Ty_0,\, \Ty'(0)=\Te_0,\,\Ty(L)=\Ty_L,\, \Ty'(L)=\Te_L\}\). Introducing ${\bm{x}}=\Ty'$ and recalling the definition of $B$ in \eqref{defn:B application}, the boundary conditions reduce to \(\{\bm{x}(0)=\Te_0,\,\bm{x}(L)=\Te_L,\,B\bm{x}=\bm{y}_L-\bm{y}_0\}\), which are constraints on $\bm{x}$.

Our methodology also covers other boundary conditions, provided they impose analogous or relaxed constraints on $\bm{x}$. Such conditions include the cases \(\{\Ty(0)=\Ty_0\}\) or \(\{\Ty(0)=\Ty_0,\, \Ty'(0)=\Te_0\}\).

In these instances, the endpoint position at \(s=L\) is free, so the affine constraint involving \(B\) is absent. If no endpoint tangent is prescribed, the base projection is simply the pointwise sphere projection. If only \(\Ty'(0)=\Te_0\) is prescribed, \(\bm{Q}\) is replaced by the one-sided \(H^1\)-orthogonal projection onto \(\{\bm{v}\in\mathcal{E}:\bm{v}(0)=0\}\). Algorithms~\ref{alg:trust-region-matrix} and~\ref{alg:pcg-steihaug-matrix} then apply with the corresponding boundary-condition-specific tangent spaces and projections.

The method also applies to problems with boundary conditions similar to those in \eqref{Y_f}. For example, impose \(\Ty(0)=\Ty_0\) and \(\Ty(L)=\Ty_L\).
The resulting optimization problem differs from \eqref{Rod optimization problem} only in the boundary-induced geometric constraints. The definition of the manifold $\mathcal{M}$ in \eqref{M} is modified to relax the boundary constraints on the tangents:
\begin{equation*}
    \mathcal{M}_1 = \left\{\bm{x}\in \mathcal{E} \mid \bm{x}(s)\in \mathbb{S}^2 \text{ for all } s \in [0,L]\right\}.
\end{equation*}

The retraction formula on \(\mathcal{M}_1\) remains identical to \eqref{Rod retraction R}, while the base projection simplifies to \(\bm{P}_{\bm{x}}=\bm{P}_{\bm{x}}^S\). The endpoint-position condition is still represented by \(B\bm{x}=\bm{y}_L-\bm{y}_0\), so the corresponding affine correction is retained. At the discrete level, no endpoint tangent degrees of freedom are removed; equivalently, \(\bm{Q}_h\) is replaced by the identity on \(E_h\), and we use this modified base projection to construct the projection and retraction for fixed endpoint positions.

\subsection{Nonconservative loading}
Consider a configuration-dependent load, as in the case of an underwater pipeline subjected to forces generated by a horizontal stream. We suppose that the stream velocity is time-independent and possibly a function of the depth. The total force is \( \Tf(\Ty)= \Tf_w(\Ty)+\rho \Tg\), where \(\rho>0\) is the linear mass density of the rod, \(\Tg\) is the gravitational acceleration vector, and \(\Tf_w\) is given by the Morison formulas \cite{morison1950force}:
\begin{equation}\label{Morison_formulas}
\Tf_w(\Ty)= \frac{1}{2}\rho_w \pi C_f D|\Tv_t(\Ty)|\Tv_t(\Ty)+\frac{1}{2}\rho_w C_d D|\Tv_n(\Ty)| \Tv_n(\Ty).
\end{equation}
Above, $\rho_w$ is the mass density of the water, $D$ is the diameter of the rod whose cross-section is assumed to be circular, $C_f$ and $C_d$ are the friction and drag coefficients, and $\Tv_t$ and $\Tv_n$ are, respectively, the tangential and normal velocities of the stream, that is, \(\Tv_t(\Ty)=(\Tv \cdot \Ty')\Ty'\) and \(\Tv_n(\Ty)=\Tv-\Tv_t(\Ty)\). These forces depend on the unknown configuration $\Ty$ and are no longer conservative. 

Let the set \(K\) of kinematically admissible configurations be given by
\begin{equation*}
	K = \left\{\Ty \mid \Ty \in H^2(0,L;\mathbb{R}^3),\ \Ty(0) = \Ty_0,\ \Ty(L) = \Ty_L,\ |\Ty'(s)| = 1 \text{ on } [0,L]\right\}.
\end{equation*}

In this scenario, the formulation \eqref{E_f}--\eqref{Y_f} of the static problem must be replaced by its variational counterpart:
\begin{equation}\label{E_fw}
	\left\{
	\begin{aligned}
		&\text{Find~}\bar{\bm{y}}\in K \text{~such that} \\
		&\int_0^L EI \bar{\bm{y}}''\cdot \bm{z}'' \ds = \int_0^L (\Tf_w(\bar{\bm{y}})+\rho \Tg)\cdot \bm{z} \ds, \quad \forall \bm{z}\in \mathrm{d} K(\bar{\bm{y}}),
	\end{aligned}
	\right.
\end{equation}
where \(\mathrm{d}K(\bar{\bm{y}})\) denotes the tangent space to \(K\) at \(\bar{\bm{y}}\) within \(H^2([0,L];\R^3)\), defined as
\[
	\mathrm{d}K(\bar{\bm{y}})=\left\{\bm{z} \in H^2(0,L;\R^3) \mid \bm{z}(0) = \bm{0},\ \bm{z}(L) = \bm{0},\ \bm{z}'(s)\cdot\bar{\bm{y}}'(s) = 0 \text{ on } [0,L]\right\}.
\]

The nonconservative dependence on \(\Ty\) prevents \eqref{E_fw} from being treated as minimization of a fixed potential. We use a Picard-type fixed-point treatment: at each iteration, the force is evaluated at the preceding configuration and treated as a prescribed dead load. Set \(\bm{x}=\Ty'\) and reconstruct \(\Ty_{\bm{x}}:=\Ty_0+C\bm{x}\). If the prescribed stream velocity depends on position, define
\[
\bm{v}_{\bm{x}}(s):=\bm{v}\bigl(\Ty_{\bm{x}}(s)\bigr),
\qquad
\bm{v}_t(\bm{x}):=(\bm{v}_{\bm{x}}\cdot\bm{x})\bm{x},
\qquad
\bm{v}_n(\bm{x}):=\bm{v}_{\bm{x}}-\bm{v}_t(\bm{x}),
\]
and
\[
\bm{f}_w(\bm{x})
:=
\frac{1}{2}\rho_w\pi C_fD\,|\bm{v}_t(\bm{x})|\bm{v}_t(\bm{x})
+\frac{1}{2}\rho_wC_dD\,|\bm{v}_n(\bm{x})|\bm{v}_n(\bm{x}).
\]
For a spatially uniform stream, \(\bm{v}_{\bm{x}}\equiv\bm{v}\), and these formulas reduce to those used in the numerical experiments below. The resulting dead-load subproblem has the same constrained structure as the baseline model.

Given an initial feasible tangent field \(\bm{x}^0\), the next Picard-type fixed-point iterate \(\bm{x}^1\) is obtained by evaluating the configuration-dependent force at \(\bm{x}^0\), treating it as a prescribed dead load, and solving the resulting conservative constrained minimization problem by Algorithm~\ref{alg:trust-region-matrix} to the prescribed tolerance:
\begin{equation*}
	\begin{aligned}
		\min_{\bm{x}\in \mathcal{E}} \quad & \frac{1}{2}\int_0^L \left( EI |\bm{x}'(s)|^2+\kappa \abs{\bm{x}(s)}^2 \right) \ds -\int_0^L \left(\int_{0}^s \bm{x}(\tau)\,\mathrm{d}\tau\right) \cdot \left(\bm{f}_w(\bm{x}^0)+\rho\bm{g} \right)\ds,  \\
		\textrm{s.t.} \quad & \bm{x}\in \mathcal{M}_1,\\
		& B\bm{x}=\bm{y}_L-\bm{y}_0.
	\end{aligned}
\end{equation*}
To compute the next iterate $\bm{x}^2$, the forcing term is updated from $\bm{f}_w(\bm{x}^0)$ to $\bm{f}_w(\bm{x}^1)$, and the optimization step is repeated. This process continues iteratively. At each step $m$, we recover $\Ty^m$ from $\bm{x}^m$ and terminate the procedure when the relative increment falls below a prescribed tolerance $\epsilon$:
\begin{equation}\label{nonconservative terminate}
\frac{\norm{\Ty^m-\Ty^{m-1}}}{\norm{\Ty^{m-1}}}<\epsilon.
\end{equation}

\subsection{Dynamical problems}
We adopt the following notation for the partial derivatives of a given function $\Psi(s,t)$:
$$
\dot{\Psi}=\frac{\partial \Psi}{\partial t},\quad  \ddot{\Psi}=\frac{\partial^2 \Psi}{\partial t^2}, \quad {\Psi}'=\frac{\partial \Psi}{\partial s}, \quad {\Psi}''=\frac{\partial^2 \Psi}{\partial s^2}.
$$ 

We address dynamical rod simulations modeled by the following initial value problem:
\begin{equation}\label{DP}
\left\{
\begin{aligned}
	&\text{Find }\Ty\text{ such that }\Ty(\cdot,t)\in K_t\text{ for }t\in[0,T],\\
	&\int_0^L \left\{\rho \ddot{\Ty}\cdot \Tz+EI { \Ty}'' \cdot \Tz''-\bm{f}\cdot \Tz \right\} \ds=0 \quad \forall \Tz\in \mathrm{d} K_t( \Ty),\quad t \in (0, T),\\
	& \Ty(\cdot,0)=\bm{y}^{\mathrm{in}}, \quad  \dot{ \Ty}(\cdot,0)=\bm{v}^{\mathrm{in}}.
\end{aligned}
\right.
\end{equation}
where $\Ty$ denotes the current rod configuration, $\rho$ and $EI>0$ are, respectively, the linear mass density and the flexural stiffness of the rod, $\bm{f}$ is the linear density of external loads, and $K_t$ is the set of kinematically admissible configurations at time $t$, i.e., 
\begin{multline*}
K_t=\left\{\Ty\in H^2(0,L;\mathbb{R}^3)\;\middle|\;
|\Ty'(s)|=1 \text{ on } [0,L],\right.\\
\left.
\Ty(0)=\bm{p}_0(t),\ \Ty(L)=\bm{p}_L(t),\
\Ty'(0)=\bm{e}_0(t),\ \Ty'(L)=\bm{e}_L(t)
\right\}.
	\end{multline*}
	Above, the condition \(|\Ty'(s)|=1\) on \([0,L]\) imposes inextensibility. Here, \(\bm{p}_0(t),\bm{p}_L(t)\in\mathbb{R}^3\) prescribe the endpoint positions, while \(\bm{e}_0(t),\bm{e}_L(t)\in\mathbb{S}^2\) prescribe the corresponding endpoint tangent directions.
    As in Section~\ref{subsec:MB_geometry}, we assume that \(|\bm{p}_L(t)-\bm{p}_0(t)|<L\) for all \(t\in[0,T]\).
    The tangent set $\mathrm{d} K_t(\Ty)$ to $K_t$ at $\Ty$ is given by 
\begin{equation*}
\mathrm{d} K_t(\Ty)=\{\Tz\in H^2(0,L;\R^3)\mid \Ty'(s,t)\cdot\Tz'(s)=0 \text{ on } [0,L],\ \Tz(0)=\Tz(L)=0,\ \Tz'(0)=\Tz'(L)=0\}.
\end{equation*}

To solve the dynamical problem \eqref{DP}, we follow \cite{glowinski1989augmented} and employ a Houbolt time-integration scheme \cite{houbolt1950recurrence}. Its numerical dissipation damps spurious high-frequency oscillations induced by geometric constraints and improves the robustness of the subsequent optimization solver. Set \(t_j:=j\Delta t\) and \(K_j:=K_{t_j}\). This scheme leads to the following sequence of static problems: given \(\Ty^j \in K_j\) for \(j=0,1,2\); then, for \(n\ge 2\), assuming that \(\Ty^j \in K_j\) are known for \(j=n-2,n-1, n\), we obtain \(\Ty^{n+1} \in K_{n+1}\) as the solution of the following problem:
\begin{equation}\label{VPn}
\left\{  \begin{aligned}
	&\text{~Find~} \Ty^{n+1}\in K_{n+1} \text{~such~that~} \forall \Tz\in \mathrm{d} K_{n+1}(\Ty^{n+1})\\
	&\int_0^L \left\{\frac{\rho}{\Delta t^2}(2\Ty^{n+1}- 5 \Ty^{n}+4 \Ty^{n-1}- \Ty^{n-2})\cdot \Tz+EI (\Ty^{n+1})'' \cdot \Tz''-\bm{f}\cdot \Tz\right\} \ds=0.
\end{aligned}\right.
\end{equation}

Here, \(\Delta t>0\) denotes the time step size. Since the Houbolt scheme is not self-starting, we adopt the initialization procedure based on the Crank--Nicolson scheme~\cite{crank1947practical} described in \cite[Section~8.3.3]{bourgat1980large} and \cite[Chapter~8, Section~6.4]{glowinski1989augmented}. The two averaged starting values, denoted by \(\Ty^1\) and \(\Ty^2\), together with \(\Ty^0=\bm{y}^{\mathrm{in}}\), provide the initial data for \eqref{VPn} and are computed as follows.
\begin{equation}\label{VP1}
\left\{  \begin{aligned}
	&\text{~Find~} \Ty^{1}\in K_1 \text{~such~that~} \forall \Tz\in \mathrm{d} K_1(\Ty^{1})\\
	&\int_0^L \left\{\frac{4 \rho}{3 \Delta t^2}(\Ty^{1}-\bm{y}^{\mathrm{in}}-\Delta t\,\bm{v}^{\mathrm{in}})\cdot \Tz+EI ( \Ty^{1})'' \cdot \Tz''-\bm{f}\cdot \Tz\right\} \ds=0,
\end{aligned}\right.
\end{equation}
\begin{equation}\label{VP2}
\left\{  \begin{aligned}
	&\text{~Find~} \Ty^{2}\in K_2 \text{~such~that~} \forall \Tz\in \mathrm{d} K_2(\Ty^{2})\\
	&\int_0^L \left\{\frac{4 \rho}{3 \Delta t^2}( 3\Ty^{2}- 8 \Ty^{1}+5\,\bm{y}^{\mathrm{in}}+2 \Delta t\,\bm{v}^{\mathrm{in}})\cdot \Tz+EI ( \Ty^{2})'' \cdot \Tz''-\bm{f}\cdot \Tz\right\} \ds=0,
\end{aligned}\right.
\end{equation}
where \(\bm{y}^{\mathrm{in}}\) is the initial configuration and \(\bm{v}^{\mathrm{in}}=\dot{\bm{y}}(\cdot,0)\) is the initial velocity.

The variational equations \eqref{VP1} and \eqref{VP2}, together with \eqref{VPn} for \(n\geq2\), are precisely the first-order stationarity conditions of the corresponding time-discrete functionals below. Accordingly, the time-discrete states are computed as local minimizers over the admissible set:
\begin{equation}\label{dynamic_min}
\min_{\Ty\in K_{n+1}} E_{n+1}(\Ty),
\end{equation}
where
$$
E_{1}(\Ty)=\int_0^L \left(\frac{2\rho}{3\Delta t^2} |\Ty|^2-\frac{4\rho}{3\Delta t^2}\hat{\Ty}^1\cdot\Ty-\bm{f}\cdot\Ty\right)\ds+\int_0^L \frac{EI}{2} |\Ty''|^2\ds, \quad \hat{\Ty}^1=\bm{y}^{\mathrm{in}}+\Delta t\,\bm{v}^{\mathrm{in}},
$$
$$
E_{2}(\Ty)=\int_0^L \left(\frac{2\rho}{\Delta t^2} |\Ty|^2-\frac{4\rho}{3\Delta t^2}\hat{\Ty}^2\cdot \Ty-\bm{f}\cdot\Ty\right)\ds+\int_0^L \frac{EI}{2} |\Ty''|^2\ds, \quad \hat{\Ty}^2=8\Ty^{1}-5\,\bm{y}^{\mathrm{in}}-2\Delta t\,\bm{v}^{\mathrm{in}},
$$
and for $n\geq 2$
$$
\thinmuskip=2mu \medmuskip=2mu \thickmuskip=3mu
E_{n+1}(\Ty)=\int_0^L \left(\frac{\rho}{\Delta t^2} |\Ty|^2-\frac{\rho}{\Delta t^2}\hat{\Ty}^{n+1}\cdot \Ty-\bm{f}\cdot\Ty\right)\ds+\int_0^L \frac{EI}{2} |\Ty''|^2\ds, \; \hat{\Ty}^{n+1}=5 \Ty^{n}-4 \Ty^{n-1}+ \Ty^{n-2}.
$$

Introducing $\bm{x}=\bm{y}'$ rewrites \eqref{dynamic_min} as an equivalent optimization problem with the same structure as \eqref{Rod optimization problem}. Thus, it can be solved by Algorithms~\ref{alg:trust-region-matrix} and~\ref{alg:pcg-steihaug-matrix}.

\subsection{The case with torsion}

Let $\mathbb{R}^{3\times 3}$ be endowed with the Frobenius inner product $\langle x,z\rangle := \operatorname{Tr}(x^\top z)$ and the associated norm $|x|:=\sqrt{\langle x,x\rangle}$. The special orthogonal group is defined by
\[
    \mathrm{SO}(3) := \left\{ x\in\mathbb{R}^{3\times 3} \,\middle|\, x^\top x=I_3,\ \det(x)=1 \right\}.
\]

To incorporate torsional effects while retaining the assumptions of inextensibility, rigid cross-sections, and a small-strain, large-displacement elastic regime, we consider the following variational model for the equilibrium configurations of a transversely isotropic elastic rod under dead loading; see, e.g., \cite{antman2005nonlinear,simo1986three} for related rod theories:
\begin{equation}\label{E_t}
    \min_{\Ty\in K} \mathscr{E}(\Ty) = \frac{1}{2} \int_0^L \left[ (E-G)I|\Ty_1''|^2 + GI\bigl(|\Ty_2'|^2+|\Ty_3'|^2\bigr) \right] \,\mathrm{d}s - \int_0^L \Tf\cdot\Ty_1\,\mathrm{d}s ,
\end{equation}
where $\Ty=(\Ty_1,\Ty_2,\Ty_3)$ and the set of kinematically admissible configurations is defined by
\begin{equation*}
    K := \left\{ \Ty=(\Ty_1,\Ty_2,\Ty_3)\in Y \,\middle|\, \bigl(\Ty_1'(s),\Ty_2(s),\Ty_3(s)\bigr) \in\mathrm{SO}(3) \ \text{for all }s\in[0,L] \right\},
\end{equation*}
with
\begin{multline}\label{Y_t}
    Y := \Bigl\{ \Ty\in H^2(0,L;\mathbb{R}^3) \times H^1(0,L;\mathbb{R}^3) \times H^1(0,L;\mathbb{R}^3) \,\big|\\ \Ty_1(0)=\Ty_0,\, \bigl(\Ty_1'(0),\Ty_2(0),\Ty_3(0)\bigr)=\Te_0,\, \Ty_1(L)=\Ty_L,\, \bigl(\Ty_1'(L),\Ty_2(L),\Ty_3(L)\bigr)=\Te_L \Bigr\},
\end{multline}
where $\Te_0,\Te_L\in\mathrm{SO}(3)$ and $\Ty_0,\Ty_L\in\mathbb{R}^3$. Here, $G$ is the shear modulus, $EI>0$ is the flexural rigidity, $GI$, with $EI>GI\geq0$, is the torsional rigidity, and $\Tf$ is the distributed external load per unit length. The limiting case $GI=0$ reduces to the torsion-free rod model considered above, where the equilibrium centerline is described by the reduced formulation. Since this case has already been covered, the analysis and numerical experiments below focus on the genuinely torsional case $GI>0$.

We next recall the geometric constructions on $\mathrm{SO}(3)$ required for applying the framework developed in \cite{song2026optimization1}. The set $\mathrm{SO}(3)$ is a Riemannian submanifold of $\mathbb{R}^{3\times3}$, and its tangent space at $x\in\mathrm{SO}(3)$ is
\[
    \mathrm{T}_x\mathrm{SO}(3) = \left\{ x\Omega \,\middle|\, \Omega\in\mathbb{R}^{3\times3}, \ \Omega^\top=-\Omega \right\}.
\]
The orthogonal projection with respect to the Frobenius inner product
\[
    P_x:\mathbb{R}^{3\times3} \longrightarrow \mathrm{T}_x\mathrm{SO}(3)
\]
is given by
\[
    P_xu = u-x\frac{x^\top u+u^\top x}{2}, \qquad u\in\mathbb{R}^{3\times3}.
\]
A retraction on $\mathrm{SO}(3)$ is provided by the polar retraction \cite{higham1986computing}:
\[
    \mathrm{R}_x(v) = (x+v)\bigl(I_3+v^\top v\bigr)^{-1/2}, \qquad v\in\mathrm{T}_x\mathrm{SO}(3).
\]

We define the space \(\mathcal{E} := H^1([0,L]; \mathbb{R}^{3\times 3})\), where the corresponding inner product $(\cdot, \cdot): \mathcal{E} \times \mathcal{E} \to \mathbb{R}$ and norm $\|\cdot\|: \mathcal{E} \to \mathbb{R}$ are given by
\[
({\bm{x}}, {\bm{z}}) := \int_0^L \left\langle {\bm{x}}(s), {\bm{z}}(s) \right\rangle + \left\langle {\bm{x}}'(s), {\bm{z}}'(s) \right\rangle \,\mathrm{d}s, \quad \|\bm{x}\| := \sqrt{\left(\bm{x}, \bm{x}\right)}, \quad \forall \, {\bm{x}}, {\bm{z}} \in \mathcal{E}.
\]
Let $\mathcal{E}_0 := H^1_0([0,L]; \mathbb{R}^{3\times 3}).$

Introducing $\bm{x}=(\bm{x}_1,\bm{x}_2,\bm{x}_3)=(\Ty_1', \Ty_2,\Ty_3)$, we define the feasible set $\mathcal{M}$ as 
\begin{equation*}
    \mathcal{M}=\left\{\bm{x}\in \mathcal{E} \mid \bm{x}(s)\in \mathrm{SO}(3) \text{ for all } s \in [0,L],\, \bm{x}(0)=\Te_0,\,\bm{x}(L)=\Te_L\right\}.
\end{equation*}
Define \(B:\mathcal{E}\to\R^3\) by \(B\bm{x}:=\int_0^L \bm{x}_1(s)\,\ds\), \(\forall \bm{x}=(\bm{x}_1,\bm{x}_2,\bm{x}_3)\in \mathcal{E}\). The adjoint of \(B\) is \(B^*:\R^3\to\mathcal{E}\) given by \(B^*\delta=(\delta,0_{\R^3},0_{\R^3})\).
With these notations, \eqref{E_t}--\eqref{Y_t} is equivalent to 
\begin{equation*}
\min_{\bm{x}\in\mathcal{M}^B} J(\bm{x})=\frac12\int_0^L\!\bigl[(E-G)I|\bm{x}_1'|^2+GI(|\bm{x}_2'|^2+|\bm{x}_3'|^2)+\kappa|\bm{x}(s)|^2\bigr]\,\mathrm{d}s-\int_0^L\!\bigl(\int_0^s\bm{x}_1(\tau)\,\mathrm{d}\tau\bigr)\cdot\bm{f}\,\mathrm{d}s
\end{equation*}
where \(\kappa>0\) and \(\mathcal{M}^B:=\mathcal{M}\cap \{\bm{x}\in \mathcal{E}\mid B\bm{x}=\bm{y}_L-\bm{y}_0\}\).

For any $\bm{x}\in\mathcal{M}$, a linear operator ${\bm{P}}_{\bm{x}}^{\mathrm{SO}}$ on $\mathcal{E}$ is defined pointwise by
\begin{equation*}
	\left({\bm{P}}_{\bm{x}}^{\mathrm{SO}} \bm{u}\right)(s) = P_{\bm{x}(s)} (\bm{u}(s)) = \bm{u}(s) - \bm{x}(s)\frac{\bm{x}(s)^\top \bm{u}(s)+\bm{u}(s)^\top \bm{x}(s)}{2}, \quad s\in [0,L], \quad \forall \bm{u} \in \mathcal{E}.
\end{equation*}

The linear orthogonal projection operator $\bm{Q}:\mathcal{E}\to\mathcal{E}_0$ is given by
\begin{equation*}
	\bm{Q}\bm{u} = \bm{u} - \bm{u}(0)\phi_0 - \bm{u}(L)\phi_L,\,\forall\bm{u}\in\mathcal{E},
\end{equation*}
where $\phi_0(s) := \frac{e^{s-L}-e^{L-s}}{e^{-L}-e^L}$ and $\phi_L(s) := \frac{e^{s}-e^{-s}}{e^L-e^{-L}}$. 
The projection $\bm{P}_{\bm{x}}:\mathcal{E}\to\T_{\bm{x}}\mathcal{M}$ is given by
\[
\bm{P}_{\bm{x}}=\bm{P}_{\bm{x}}^{\mathrm{SO}}\bm{Q}.
\]

For any $\bm{x}\in\mathcal{M}$, the retraction on $\mathcal{M}$ at $\bm{x}$ is given by $\bm{R}_{\bm{x}}:\T_{\bm{x}}\mathcal{M} \rightarrow \mathcal{M}$,
\begin{equation*}
    \bm{R}_{\bm{x}}(\bm{v})(s)=\mathrm{R}_{\bm{x}(s)}(\bm{v}(s))\in \mathrm{SO}(3),\, \forall \bm{v}\in \T_{\bm{x}}\mathcal{M}, \forall s\in[0,L].
\end{equation*}

Depending on the prescribed boundary conditions, the kinematics can be separated into two geometric regimes. In the degenerate case where \(\abs{\bm{y}_0-\bm{y}_L}=L\), the endpoint distance equals the rod length, and the inextensibility constraint enforces a fully extended straight centerline. The remaining admissible deformations are restricted to pure torsion about the centerline. In the nondegenerate case where \(\abs{\bm{y}_0-\bm{y}_L} < L\), the linear operator \(L_{\bm{x}} := B\bm{P}_{\bm{x}}B^*\) is invertible for any \(\bm{x} \in \mathcal{M}^B\). By \cite[Proposition~3.1]{song2026optimization1}, this invertibility ensures that \(\mathcal{M}\) intersects the affine subspace \(\{\bm{u} \in \mathcal{E} \mid B\bm{u} = \bm{y}_L - \bm{y}_0\}\) transversely, and hence \(\mathcal{M}^B\) is a well-defined submanifold of \(\mathcal{E}\). We focus on the nondegenerate case in the computations, while the degenerate case can be treated directly.

\section{Numerical Experiments}\label{sec:numerical_exp}
In this section, we report numerical experiments that assess the accuracy, robustness, and efficiency of Algorithms~\ref{alg:trust-region-matrix}--\ref{alg:pcg-steihaug-matrix} for solving \eqref{E_f}--\eqref{Y_f} and the extensions described in Section~\ref{sec:extensions}. The computational times reported below were obtained using MATLAB R2024a on a laptop running Windows 11 with an Intel(R) Core(TM) i9-14900HX CPU (2.20 GHz) and 32 GB RAM.

Unless otherwise stated, all experiments use \(n_h=64\), corresponding to
\(2n_h+1=129\) finite-element nodes; \(n_h\) is varied only in the mesh-refinement studies. Algorithm~\ref{alg:trust-region-matrix} is terminated if
\[
\eta_k\le \mathrm{tol}_{1}\eta_0
\quad \text{or} \quad \|P_k\|_M \le \mathrm{tol}_{2} .
\]

As discussed in Section~\ref{sec:matrix_TR_subproblem}, the quantity \(\eta_k=\|(\bm{P}_{h,\bm{x}_h^k}^B)^{*}\grad J_h(\bm{x}^k_h)\|\) is the gradient norm of \(J^B_h\) under the projection-induced Riemannian metric introduced in~\cite[Section~6]{song2026optimization1}; on the compact set \(\mathscr{X}_h\), on which \(L_X\) is invertible, it is uniformly equivalent to the ambient-induced gradient norm.

Unless otherwise specified, we set \(\mathrm{tol}_{1}=10^{-8}\) and \(\mathrm{tol}_{2}=10^{-10}\). The initial and maximal trust-region radii are \(\Delta_0=0.5\) and \(\bar{\Delta}=1\), respectively. We also set \(r=0\), so that every trial step with a positive ratio \(\rho_k\) is accepted. In Algorithms~\ref{alg:newton-matrix} and~\ref{alg:pcg-steihaug-matrix}, we set \(\epsilon_{N}=10^{-10}\) and \(\epsilon_{CG}=10^{-10}\), respectively. We set \(N_{\max}=50\) in Algorithm~\ref{alg:newton-matrix}. Throughout, \(\mathrm{m}\), \(\mathrm{N}\), and \(\mathrm{kg}\) denote meters, newtons, and kilograms, respectively.

\subsection{Cantilever in flexion}

\begin{figure}[!t]
	\centering
	\subfloat[Cantilever in flexion.\label{fig:Cantilever}]{\includegraphics[width=0.48\textwidth]{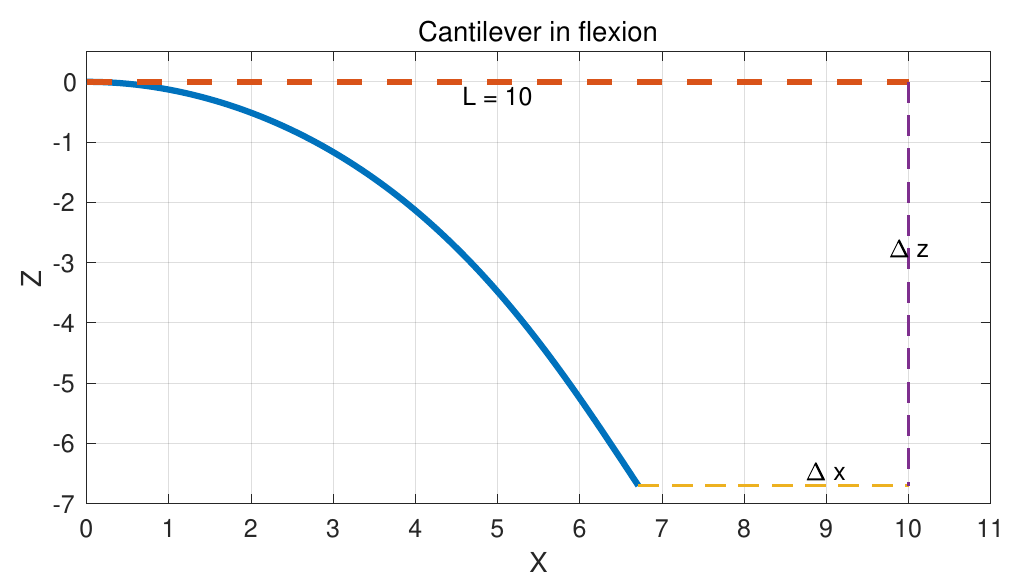}}
	\hfill
	\subfloat[Comparison with an analytical solution. $"--"$: analytical solution; $"\circ"$: computed solution.\label{fig:Cantilever_2}]{\includegraphics[width=0.46\textwidth]{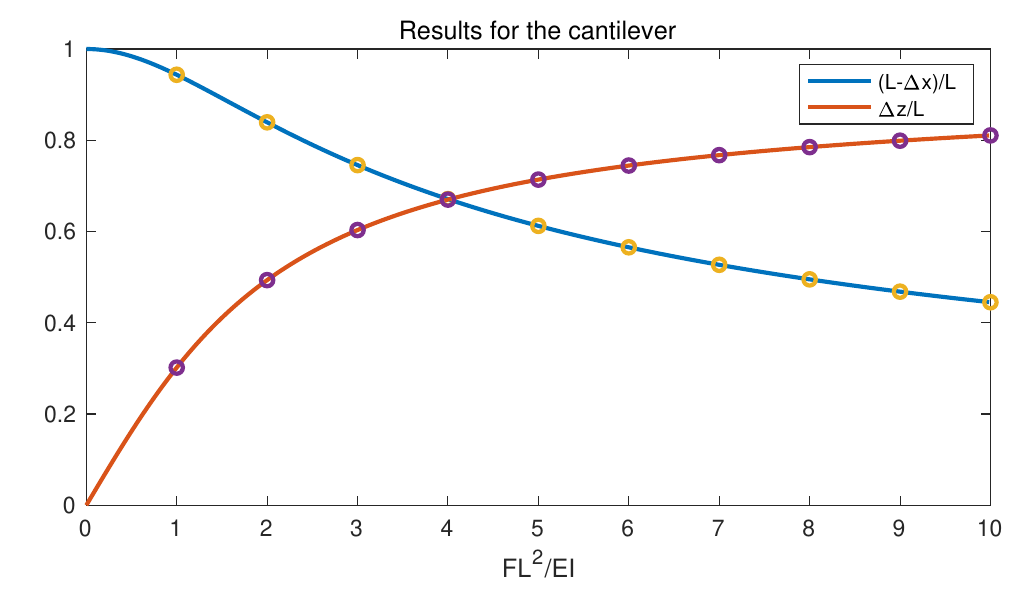}}\\[-0.2em]
	\subfloat[The convergence of the trust-region method. ($F=40\,\mathrm{N}$)]{\includegraphics[width=0.92\textwidth]{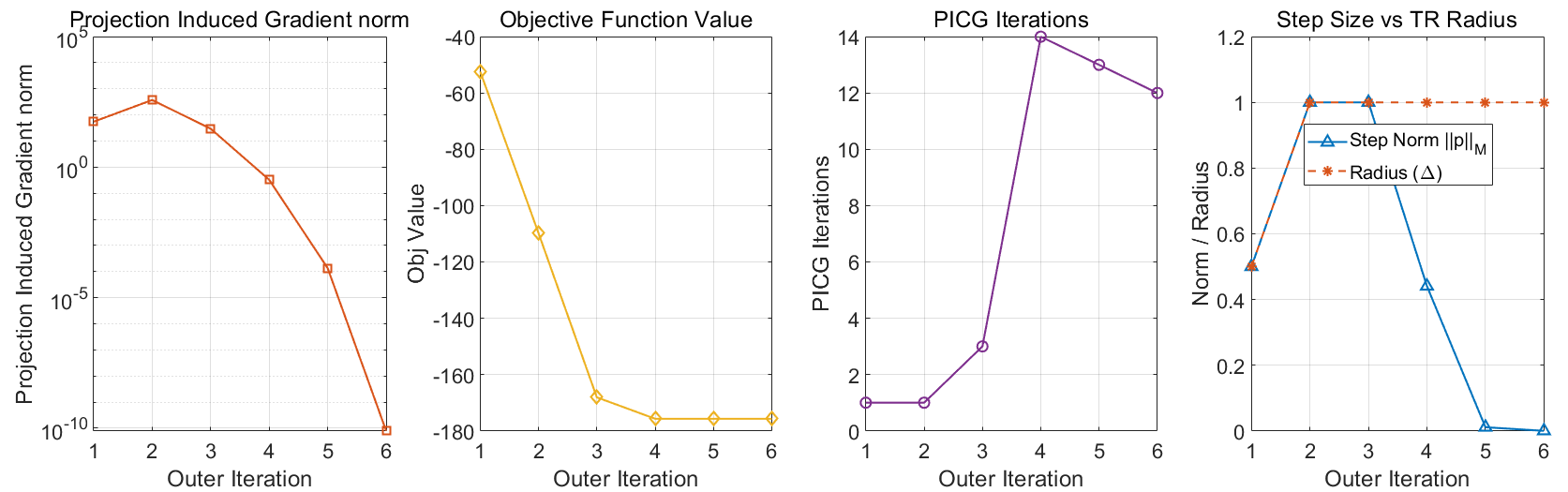}\label{fig:Cantilever_3}}
	\caption{\small Numerical results for cantilever in flexion.}
\end{figure}

The problem of the large bending of a cantilever by a tip load was solved analytically by Bisshopp and Drucker \cite{bisshopp1945large}. They considered a rod of length $L$ and flexural stiffness $EI$, clamped at one end and loaded at the other by a vertical concentrated load $F$. This configuration corresponds to the boundary condition \(\{\Ty(0)=(0,0,0),\, \Ty'(0)=(1,0,0)\}\).
Accordingly, this benchmark uses the one-sided projection described in Section~\ref{subsec:4_1}, with the tangent constraint imposed only at \(s=0\) and without the affine endpoint-position constraint.
They computed the horizontal and vertical displacements, $\Delta x$ and $\Delta z$, of the loaded end (see Figure \ref{fig:Cantilever}).

We apply the numerical method to this problem with $L = 10\ \mathrm{m}$, $EI = 10^3 \ \mathrm{N\cdot m^2}$, and $F = 10, 20$, $\dots$, $100 \ \mathrm{N}$. A straight configuration is used as the initial value. Figure~\ref{fig:Cantilever_2} plots the curves $\Delta z/L$ and $(L-\Delta x)/L$ as functions of the dimensionless load parameter $FL^2/EI$, obtained both analytically and numerically. The computed and analytical solutions agree closely.

Figure~\ref{fig:Cantilever_3} shows the convergence of the trust-region method for the case $F=40\ \mathrm{N}$. For the representative discretization \(n_h=64\), the total computation time is 0.0023 seconds (see Table~\ref{tab:mesh_independence}). The projection-induced gradient norm $\norm{(\bm{P}_{h,\bm{x}_h}^B)^{*}\grad J_h(\bm{x}_h)}$, which measures first-order optimality under the projection-induced Riemannian metric, is reduced to less than $10^{-10}$ after 6 iterations. During the initial iterations, the trust-region constraint is active, and the CG--Steihaug subproblem solver terminates on the boundary with relatively few inner iterations. As the optimization approaches the solution, the trust-region constraint becomes inactive. In these later iterations, the CG--Steihaug iteration solves the local quadratic model more accurately, and the resulting decrease of the projection-induced gradient norm is observed to be superlinear.

For \(F=40\,\mathrm{N}\), we compare the computed centerline \(\Ty_h=C\bm{x}_h\) with the analytical solution of Bisshopp and Drucker. To limit algebraic errors in the spatial convergence study, we set \(\mathrm{tol}_1=10^{-12}\) and \(\mathrm{tol}_2=10^{-14}\). To reduce cancellation, we use nodal differences in the gradient and evaluate the energy increment directly from the trial step. We compute the \(L^2\) and \(L^\infty\) errors elementwise by 16-point Gauss quadrature and numerical maximization, respectively.

Table~\ref{tab:mesh_independence} shows approximately fourth-order convergence in both norms. On every mesh, the trust-region method takes seven outer iterations with the tighter tolerances and six with the default tolerances.

\begin{table}[h]
\centering
\caption{Spatial convergence and solver performance for the cantilever at \(F=40\,\mathrm{N}\). The solver statistics correspond to the default tolerances.}
\label{tab:mesh_independence}
\setlength{\tabcolsep}{3.5pt} 
\small
\begin{tabular}{c c c c c c c c c c } 
\toprule
& \multicolumn{4}{c}{Spatial convergence} & \multicolumn{5}{c}{Solver performance} \\
\cmidrule(lr){2-5}\cmidrule(lr){6-10}
$n_h$  & $L^2$ Error & Rate & $L^\infty$ Error & Rate & $\mathrm{Iter}_{\mathrm{TR}}$ & $\mathrm{Iter}_{\mathrm{CG}}^{\max}$ & $\mathrm{Iter}_{\mathrm{CG}}^{\mathrm{avg}}$ & Time (sec) & Grad. Norm \\
\midrule
8    & $8.0907 \times 10^{-4}$ & -- & $3.4091 \times 10^{-4}$ & -- & 6 & 13 & 7.2 & 0.0013 & $1.8215 \times 10^{-10}$ \\
16   & $5.0710 \times 10^{-5}$ & 4.00 & $2.1350 \times 10^{-5}$ & 4.00 & 6 & 14 & 7.3 & 0.0015 & $1.3700 \times 10^{-10}$ \\
32   & $3.1714 \times 10^{-6}$ & 4.00 & $1.3350 \times 10^{-6}$ & 4.00 & 6 & 14 & 7.3 & 0.0017 & $9.9154 \times 10^{-11}$ \\
64   & $1.9824 \times 10^{-7}$ & 4.00 & $8.3444 \times 10^{-8}$ & 4.00 & 6 & 14 & 7.3 & 0.0023 & $7.8691 \times 10^{-11}$ \\
128  & $1.2391 \times 10^{-8}$ & 4.00 & $5.2154 \times 10^{-9}$ & 4.00 & 6 & 14 & 7.3 & 0.0038 & $9.7672 \times 10^{-11}$ \\
256  & $7.7444 \times 10^{-10}$ & 4.00 & $3.2597 \times 10^{-10}$ & 4.00 & 6 & 14 & 7.3 & 0.0122 & $2.4928 \times 10^{-10}$ \\
512  & $4.8409 \times 10^{-11}$ & 4.00 & $2.0373 \times 10^{-11}$ & 4.00 & 6 & 14 & 7.3 & 0.0353 & $6.5579 \times 10^{-10}$ \\
\bottomrule
\end{tabular}
\end{table}
%cccccccccc

On all seven meshes, the maximum centerline error occurs at the free end. We use the same discretization framework in the remaining experiments.

\subsection{Standard Clamped--Clamped Rod}
We next consider a standard clamped--clamped benchmark for the inextensible elastic rod problem. The unstressed length is \( L = 20 \ \mathrm{m} \), the flexural rigidity is \( EI = 10^3 \ \mathrm{N \cdot m^2} \), and a uniform external force density \( \bm{f} = (-50, -50, -50) \ \mathrm{N/m} \) is applied. The boundary conditions are
\[
\bm{y}(0) = (0,0,0), \quad \bm{y}(L) = (17,0,0), \quad \bm{y}'(0) = (1,0,0), \quad \bm{y}'(L) = (1,0,0).
\]

\begin{figure}[!htbp]
	\centering
	\subfloat[Solution of the rod problem.\label{fig:Standard_1}]{\includegraphics[width=0.7\textwidth]{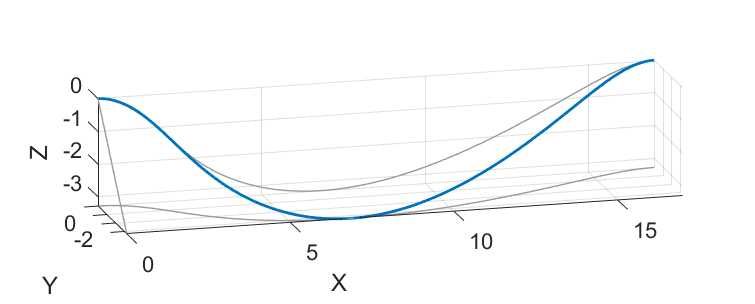}}\\
	\subfloat[The convergence of the trust-region method.]{\includegraphics[width=\textwidth]{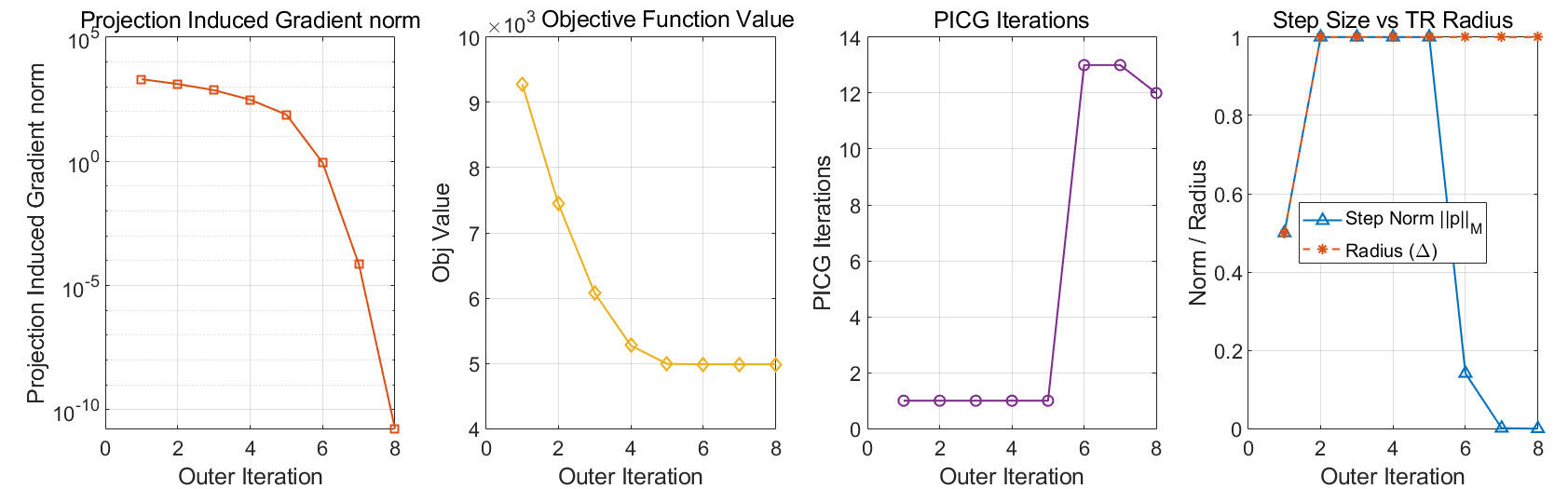}\label{fig:Standard_2}}
	\caption{\small Numerical results for the standard case.}
\end{figure}

Figures~\ref{fig:Standard_1} and~\ref{fig:Standard_2} summarize this experiment. Figure~\ref{fig:Standard_1} shows the three-dimensional equilibrium configuration of the rod, together with its projections onto the coordinate planes.

Figure~\ref{fig:Standard_2} shows the convergence behavior of the trust-region method. The algorithm converges in 8 outer iterations and requires 0.0051 seconds. The objective function decreases monotonically and stabilizes after the fifth iteration. Correspondingly, the projection-induced gradient norm \( \norm{(\bm{P}_{h,\bm{x}_h^k}^B)^{*}\grad J_h(\bm{x}^k_h)} \) drops below \( 10^{-10} \) by the eighth iteration. The later iterations exhibit a superlinear decay, consistent with the local behavior expected from a Newton-type trust-region method.

The relationship between the step size and the trust-region radius shows that the trust-region constraint is active during the first five iterations. After iteration 5, the step size lies strictly inside the trust region, and the method takes unconstrained trust-region steps. This transition is consistent with the inner CG--Steihaug iteration count. Early in the optimization, when the trust-region boundary is active, the CG--Steihaug method terminates early, requiring only a single inner iteration per outer step. Once the step lies inside the trust region during iterations 6 through 8, the CG iteration performs approximately 13 inner iterations per outer step to solve the local quadratic model more accurately. This more accurate solution of the local quadratic model explains the observed local superlinear convergence.

To further assess the robustness of the solver under mesh refinement for this clamped--clamped benchmark, we repeat the computation for several spatial discretization levels and summarize the algorithmic performance in Table~\ref{tab:standard_mesh_dependence}. Since no closed-form solution is available for this three-dimensional case, the table is not used as a spatial error study. Instead, it reports the mesh dependence of the outer trust-region iteration count, the inner CG--Steihaug iteration count, and the final projection-induced gradient norm. The nearly constant iteration counts and small final gradient norms indicate robust solver behavior under refinement. We also report the full-rod inextensibility violation \(\mathcal{V}_{\infty,h}:=\max_{s\in[0,L]}\bigl||\bm{x}_h(s)|-1\bigr|\) and the total arc-length error \(\mathcal{A}_h:=\bigl|\int_0^L|\bm{x}_h(s)|\,\mathrm{d}s-L\bigr|\); their observed rates are close to three and four, respectively.

\begin{table}[H]
\centering
\caption{Mesh-dependence of solver iterations for the standard clamped--clamped case.}
\label{tab:standard_mesh_dependence}
\setlength{\tabcolsep}{2pt}
\scriptsize
\begin{tabular}{c c c c c c c c c c}
\toprule
$n_h$ & $\mathrm{Iter}_{\mathrm{TR}}$ & $\mathrm{Iter}_{\mathrm{CG}}^{\max}$ & $\mathrm{Iter}_{\mathrm{CG}}^{\mathrm{avg}}$ & Time (sec) & Grad. Norm & $\mathcal{V}_{\infty,h}$ & Rate & $\mathcal{A}_h$ & Rate \\
\midrule
16  & 8 & 14 & 5.50 & 0.0031 & $2.1250 \times 10^{-12}$ & $1.6166\times10^{-2}$ & -- & $2.2917\times10^{-3}$ & -- \\
32  & 8 & 14 & 5.38 & 0.0039 & $4.9706 \times 10^{-12}$ & $2.6539\times10^{-3}$ & 2.61 & $1.6121\times10^{-4}$ & 3.83 \\
64  & 8 & 13 & 5.38 & 0.0051 & $1.7287 \times 10^{-11}$ & $3.6923\times10^{-4}$ & 2.85 & $1.0397\times10^{-5}$ & 3.95 \\
128 & 8 & 13 & 5.38 & 0.0082 & $4.4916 \times 10^{-11}$ & $4.9565\times10^{-5}$ & 2.90 & $6.5505\times10^{-7}$ & 3.99 \\
256 & 8 & 13 & 5.38 & 0.0224 & $1.1864 \times 10^{-10}$ & $6.6571\times10^{-6}$ & 2.90 & $4.1024\times10^{-8}$ & 4.00 \\
512 & 8 & 13 & 5.38 & 0.0507 & $3.2641 \times 10^{-10}$ & $8.6250\times10^{-7}$ & 2.95 & $2.5651\times10^{-9}$ & 4.00 \\
\bottomrule
\end{tabular}
\end{table}

\subsection{Nonconservative Loading}

We investigate a flexible rod subject to its own weight and stream-induced nonconservative forces generated by a stream with velocity \(\bm{v}\in \{ (1,0,0),\ (0,0,0),\ (-1,0,0) \}\ \mathrm{m/s}\). The total applied force is defined as \( \bm{f}(\bm{y}) = \bm{f}_w(\bm{y}) + \rho \bm{g} \), where the drag force \( \bm{f}_w(\bm{y}) \) is given by Morison's formulas \eqref{Morison_formulas}, \( \rho \) is the linear mass density of the rod, and \( \bm{g} \) is the gravitational acceleration vector. The physical parameters for the rod and surrounding fluid are specified as follows: length \( L = 32 \ \mathrm{m} \), flexural rigidity \( EI = 4500 \ \mathrm{N \cdot m^2} \), weight per unit length \( \rho|\bm{g}| = 800 \ \mathrm{N/m} \), diameter \( D = 0.277 \ \mathrm{m} \), density \( \rho_w = 1026 \ \mathrm{kg/m^3} \), friction coefficient \( C_f = 0.03 \), and drag coefficient \( C_d = 1.2 \).

The rod is pinned at both ends: the endpoint positions \(\bm{y}(0) = (0, 0, 10)\) and \(\bm{y}(L) = (3.6, 0, 25)\) are prescribed, while the endpoint tangent directions remain free.
Accordingly, this experiment uses the \(\mathcal{M}_1\)-based variant described in Section~\ref{subsec:4_1}.
To initialize the algorithm, we construct a $\mathcal{C}^1$ curve of length \( L \) that satisfies these boundary conditions using a combination of straight lines and circular arcs. The termination tolerance \( \epsilon \), as defined in \eqref{nonconservative terminate}, is set to \(10^{-12}\).
%: the affine endpoint-position constraint is retained, while the discrete base projection uses \(\bm{Q}_h=\operatorname{Id}_{E_h}\)
\begin{figure}[!htbp]
	\centering
	\subfloat[Final configurations.\label{fig:Nonconservative_1}]{\includegraphics[width=0.48\textwidth]{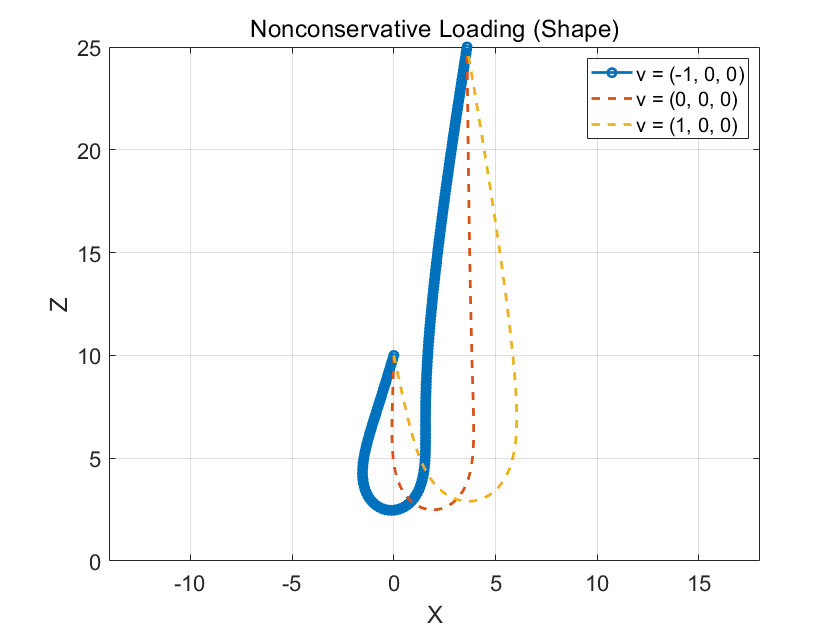}}
    \hfill
    \subfloat[Relative increment.\label{fig:Nonconservative_2}]{\includegraphics[width=0.48\textwidth]{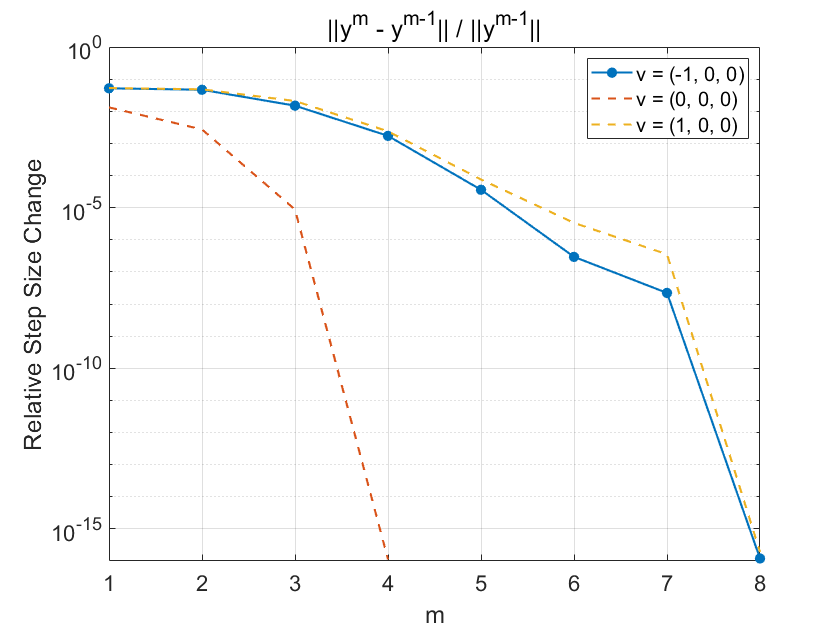}}
	\caption{\small The computed configurations of a flexible rod subject to its own weight and to a horizontal velocity.}
\end{figure}

The numerical results for these three velocity cases are summarized in Figures~\ref{fig:Nonconservative_1}--\ref{fig:Nonconservative_2} and Table~\ref{tab:Nonconservative performance}. Figure~\ref{fig:Nonconservative_1} shows the final rod configurations and the influence of the horizontal stream velocity on the spatial deformation, while Figure~\ref{fig:Nonconservative_2} reports the convergence of the Picard-type fixed-point procedure. For all three velocities, the relative increment reaches the prescribed tolerance within a few iterations, indicating that successive dead-load subproblems solved by the Riemannian trust-region method are effective for these nonconservative loading tests. Table~\ref{tab:Nonconservative performance} further shows that the method requires at most 8 iterations and less than 0.02 seconds across all tested loading scenarios.

\begin{table}[H]
    \centering
    \caption{Solver performance for the nonconservative loading cases.}
    \label{tab:Nonconservative performance}
    {\small
    \begin{tabular}{lccc}
        \toprule
        \textbf{Case} & \textbf{Time (sec)} & \textbf{Iterations} & \textbf{Final Relative Increment}\\
        \midrule
        \( \bm{v} = (1, 0, 0) \)  & 0.0192 & 8 &$1.9076\times10^{-16}$\\
        \( \bm{v} = (0, 0, 0) \)  & 0.0081 & 4 &$1.1177\times10^{-16}$ \\
        \( \bm{v} = (-1, 0, 0) \) & 0.0185 & 8 &$1.1983\times10^{-16}$ \\
        \bottomrule
    \end{tabular}
    }
\end{table}

\subsection{A Dynamical Problem}

We study the dynamic behavior of a pipeline with a length of \( L = 32.6 \ \mathrm{m} \), a flexural rigidity of \( EI = 700 \ \mathrm{N \cdot m^2} \), and a linear mass density of \( \rho = 7.67 \ \mathrm{kg/m} \). The pipeline is clamped at both ends, which imposes the following boundary conditions:
\[
\bm{y}(0) = (0,0,0), \quad \bm{y}'(0) = (1,0,0), \quad \bm{y}(L) = (20,0,0), \quad \bm{y}'(L) = (1,0,0).
\]
Thus, the kinematically admissible set \( K_t \) is defined by
\begin{multline*}
    K_t=\big\{\Ty \mid \Ty\in H^2(0,L;\mathbb{R}^3),\,|\Ty'(s)|=1 \text{~on~} [0,L],\\
    \Ty(0)=(0,0,0),\, \Ty'(0)=(1,0,0),\,\Ty(L)=(20,0,0),\, \Ty'(L)=(1,0,0)\big\}.
\end{multline*}

The initial configuration of the pipeline is determined by solving the static problem \eqref{E_f}--\eqref{Y_f} under the combined effects of gravity and a concentrated vertical force. This concentrated force, with magnitude \( 5 \times 10^4 \ \mathrm{N} \), acts in the upward vertical direction \( \bm{e}_3 := (0,0,1) \) and is applied at the arc-length parameter \( s = 8 \). The total work done by these external forces is
\[
\int_0^L \bm{f} \cdot \bm{y} \, \mathrm{d}s = \int_0^L \rho \bm{g} \cdot \bm{y} \, \mathrm{d}s + 50000 \, \bm{e}_3 \cdot \bm{y}(8).
\]

\begin{figure}[!htbp]
	\centering
    \includegraphics[width=0.6\textwidth]{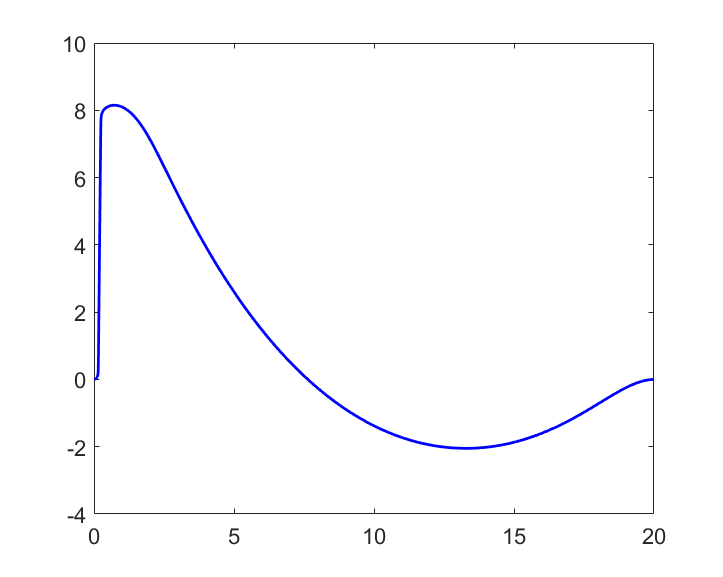}
	\caption{Initial configuration of the pipeline under gravity and a concentrated vertical load.}\label{fig:Dynamic_E}
\end{figure}

Figure~\ref{fig:Dynamic_E} shows the resulting equilibrium configuration. It exhibits localized curvature near the load application point (\(s=8\)) and sags under gravity, providing a deformed initial state for the subsequent free-vibration simulation.

We simulate the free vibrations of the pipeline starting from this deformed equilibrium. At \(t=0\), the concentrated vertical force is removed instantaneously, and the pipeline is released from rest with \(\bm{v}^{\mathrm{in}}=\bm{0}\). For the numerical simulation, we use a spatial step of \( h = L/64 \) and a time step of \( \Delta t = 0.2 \ \mathrm{s} \). For this dynamic case, the termination criteria are slightly relaxed to \( \mathrm{tol}_{1}=10^{-7} \) and \( \mathrm{tol}_{2}=10^{-7} \), while all other algorithmic parameters remain identical to those specified at the beginning of this section.

Figure~\ref{fig:Dynamic_soln} illustrates the dynamic response and displays the pipeline's spatial configurations at intervals of \( 0.2 \ \mathrm{s} \). The sudden release of the load rapidly converts stored bending energy into kinetic energy, leading to the following qualitative two-stage response:

\begin{figure}[h]
	\centering
	\subfloat[The position of the pipe between 0 and 4 s.\label{fig:Dynamic04}]{\includegraphics[width=0.42\textwidth]{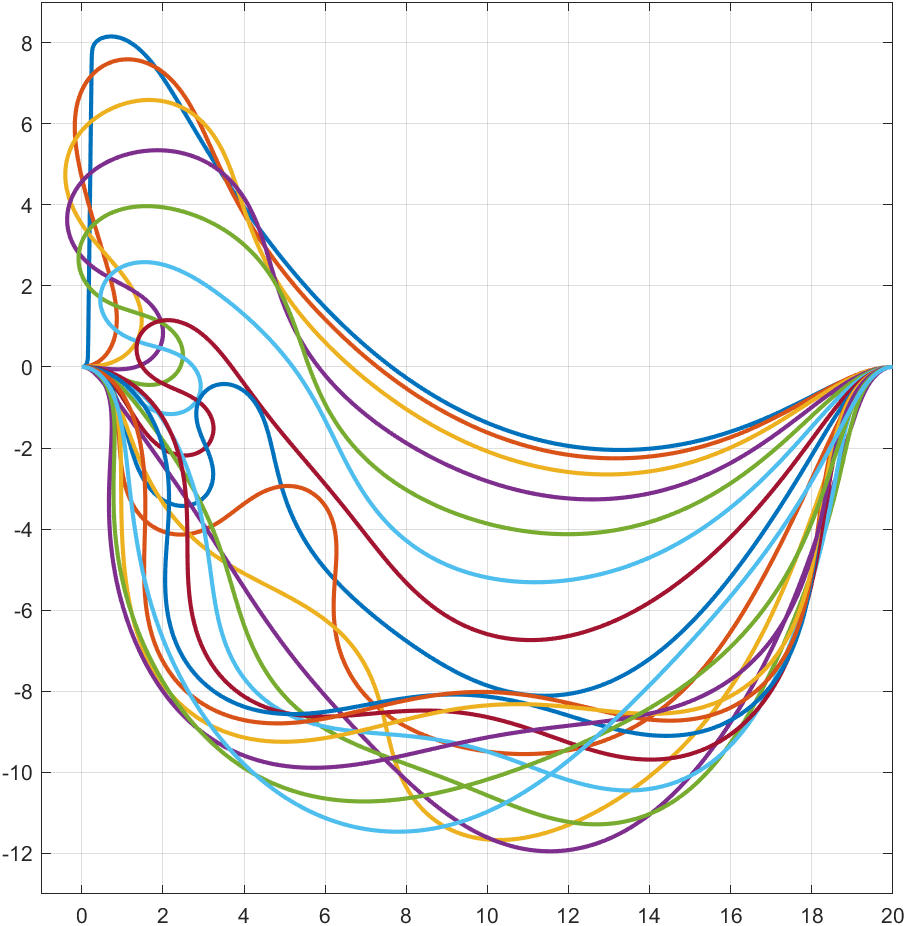}}
    \hfill
    \subfloat[The position of the pipe between 4 and 8 s.\label{fig:Dynamic48}]{\includegraphics[width=0.42\textwidth]{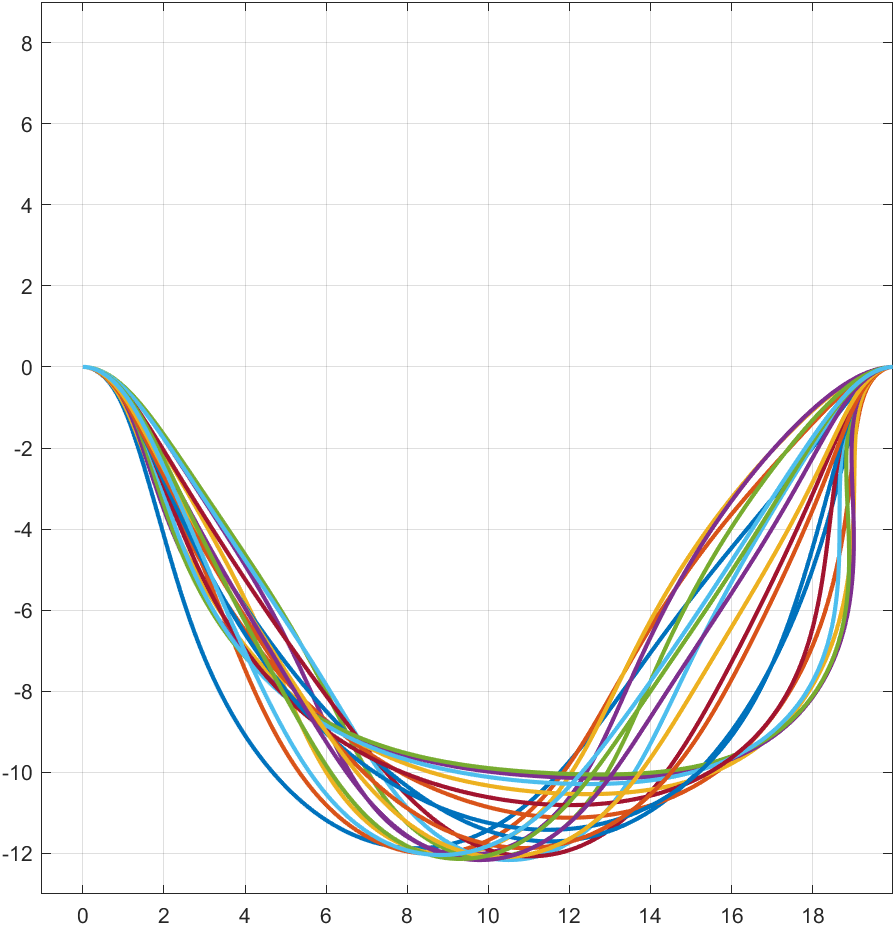}}
	\caption{Solution of the dynamic problem, showing the free oscillations of the pipeline.}\label{fig:Dynamic_soln}
\end{figure}

During the first stage (\( 0 \)--\( 4 \ \mathrm{s} \), Figure~\ref{fig:Dynamic04}), the pipeline experiences a rapid whip-like dynamic response. Because the inextensibility constraint (\( |\bm{y}'(s)| = 1 \)) precludes axial deformation, the system cannot absorb the suddenly released energy through longitudinal strain. Thus, the rapid redistribution of internal forces couples with the bending stiffness and drives transverse vibrations. This transient phase exhibits high-frequency bending waves and large-amplitude deformations, as shown by the spatial trajectories.

During the second stage (\( 4 \)--\( 8 \ \mathrm{s} \), Figure~\ref{fig:Dynamic48}), the high-frequency bending modes rapidly decay, and the system transitions into a gravity-dominated global oscillation. This attenuation is governed by the numerical damping inherent to the Houbolt time-integration scheme \eqref{VPn} \cite{bathe2006finite}. While the damping suppresses spurious high-frequency oscillations, the proposed manifold optimization method preserves the nodal inextensibility constraints and the discrete affine constraint exactly throughout the dynamic evolution. This suggests that, for the tested time-discrete subproblems, the combined framework captures the initial transient and subsequent large-scale oscillations while preserving discrete geometric constraints.

Table~\ref{tab:Dynamic performance} summarizes the average solver performance over the entire simulation. The method requires an average of 3.95 iterations and 0.0051 seconds of CPU time per time step. The average relative projection-induced gradient norm is approximately \( 8.421 \times 10^{-9} \), satisfying the prescribed termination criterion.

\begin{table}[H]
    \centering
    \caption{Average solver performance over the dynamic simulation.}
    \label{tab:Dynamic performance}
    {\small
    \begin{tabular}{@{}ccc@{}}
        \toprule
        \makecell{\textbf{Average number}\\\textbf{of iterations}}
        & \makecell{\textbf{Average relative projection-induced}\\\textbf{gradient norm}}
        & \makecell{\textbf{Average CPU time}\\\textbf{per time step (s)}}\\
        \midrule
        3.95 & $8.4211\times10^{-9}$ & 0.0051\\
        \bottomrule
    \end{tabular}
    }
\end{table}

\begin{figure}[!htbp]
	\centering
    \subfloat[Final relative projection-induced gradient norm.\label{fig:DynamicG}]{\includegraphics[width=0.32\textwidth]{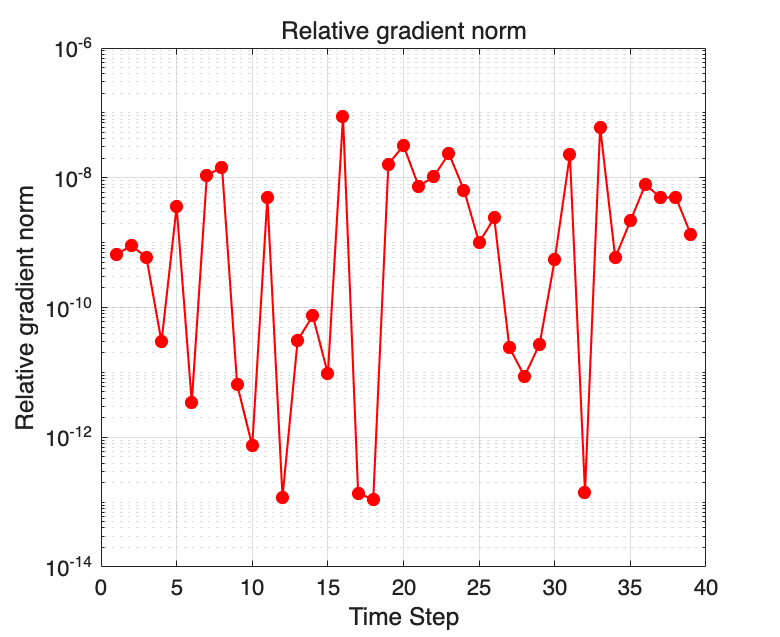}}
    \hfill
	\subfloat[Number of iterations per time step.\label{fig:DynamicIt}]{\includegraphics[width=0.32\textwidth]{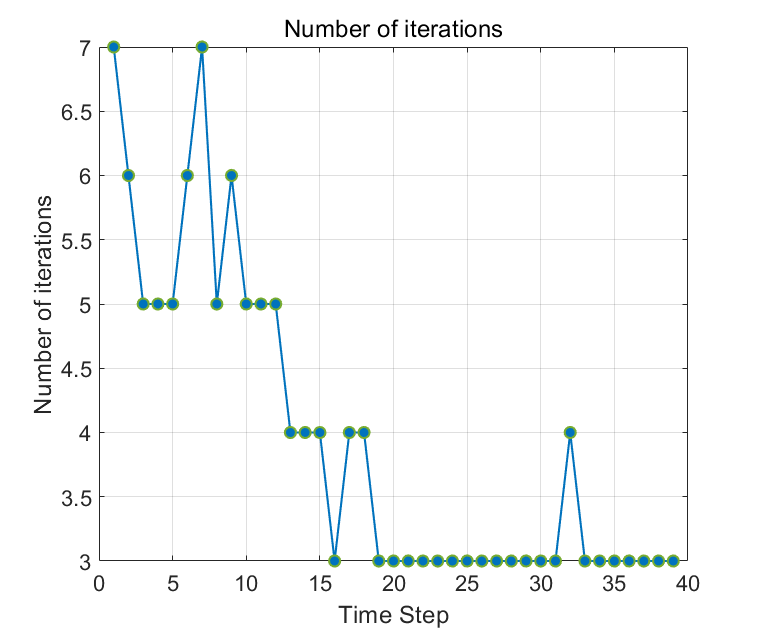}}
    \hfill
    \subfloat[Execution time per time step.\label{fig:Dynamictime}]{\includegraphics[width=0.32\textwidth]{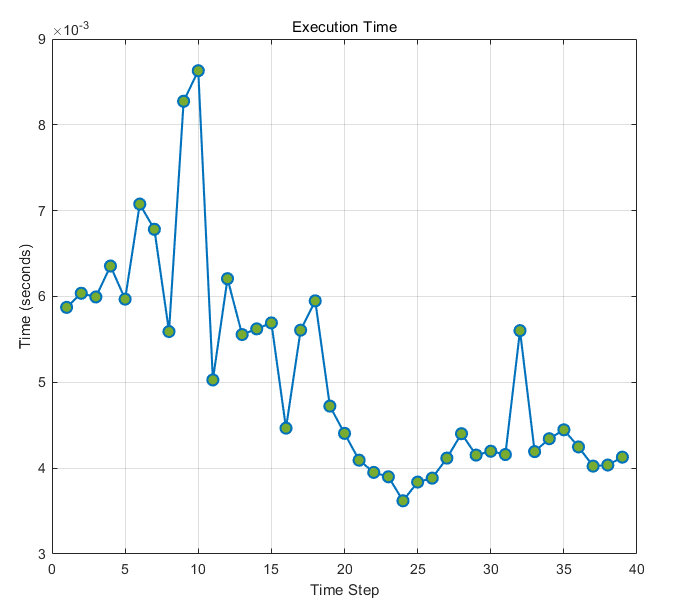}}
	\caption{Computational performance of the dynamic problem solver.}\label{fig:Dynamic_perf}
\end{figure}

Figure~\ref{fig:Dynamic_perf} reports the computational performance over the 39 interior time-discrete subproblems, excluding the prescribed initial configuration and the terminal snapshot used to complete the displayed trajectory, including the final relative projection-induced gradient norms, iteration counts, and CPU times. The final relative gradient norms remain below the prescribed tolerance \(10^{-7}\), ranging from \(1.10\times 10^{-13}\) to \(8.78\times 10^{-8}\). The solver requires up to 7 iterations during the initial phase; after the 20th time step, the iteration count mostly stabilizes at 3, suggesting that the previous time-step solution provides an effective initial guess. The CPU time is strongly correlated with the iteration count, peaking at approximately \( 8.63 \times 10^{-3} \) seconds initially and decreasing to roughly \( 4.3 \times 10^{-3} \) seconds in the later stages. Collectively, these statistics indicate robust and efficient performance of the proposed numerical framework.

%, showing the final relative projection-induced gradient norm, number of iterations, and execution time for each time step

\subsection{A Flexible Rod with Torsion}

We consider a flexible rod initially in a straight, horizontal configuration. We first apply a full twist by rotating one end by an angle of \( \theta_L = 2\pi \). The rod then has a uniform torsion of \( 2\pi/L \) without bending. Since a \(2\pi\)-rotation represents the identity element in \(\mathrm{SO}(3)\), this full-twist state is not distinguished by the endpoint orientations alone. We select this branch through the uniformly twisted initial configuration and then continue it as the axial component of the end-to-end vector is varied. We then move the endpoints of the rod toward each other while keeping the cross-sectional orientations fixed at the boundaries. We fix the normal and binormal directors, denoted here by \( \bm{y}_2 \) and \( \bm{y}_3 \), which gives the following boundary conditions for the centerline \( \bm{y}_1 \) and the directors:
\[
\begin{aligned}
\bm{y}_1(0) &= (0,0,0), & \bm{y}_1(L) &= (d,0,0), & \bm{y}_1'(0) &= \bm{y}_1'(L) = (1,0,0), \\
\bm{y}_2(0) &= \bm{y}_2(L) = (0,1,0), & \bm{y}_3(0) &= \bm{y}_3(L) = (0,0,1).
\end{aligned}
\]
Here, \(d\) is the axial component of the end-to-end vector \(\bm{y}_1(L)-\bm{y}_1(0)\); the corresponding end-to-end distance is \(|d|\).

The objective is to determine the equilibrium configuration of the rod subject to these boundary conditions. The physical parameters are defined as follows: length \(L=20\,\mathrm{m}\), flexural rigidity \(EI=1000\,\mathrm{N\cdot m^2}\), torsional rigidity \(GI=900\,\mathrm{N\cdot m^2}\), and linear weight density \(\rho|\bm{g}|=50\,\mathrm{N/m}\). To compute the configurations at successive values of \(d\), we employ a continuation procedure. At each continuation step, the converged solution from the preceding step provides the starting configuration for a feasibility correction. Algorithm~\ref{alg:newton-matrix} is then applied to the \(\mathrm{SO}(3)\) counterpart of \eqref{eq:newton_target_revised}, with the updated end-to-end vector \(\bm{y}_L-\bm{y}_0=(d,0,0)\). The corrected configuration is discretely feasible for the updated constraints and is used as the initial iterate for the trust-region method. For the first nondegenerate computation, a slightly perturbed uniformly twisted straight configuration is used as the starting configuration for the same correction.

\begin{figure}[h]
	\centering
	\subfloat[$d=19.5\,\mathrm{m}$]{\includegraphics[width=0.31\textwidth]{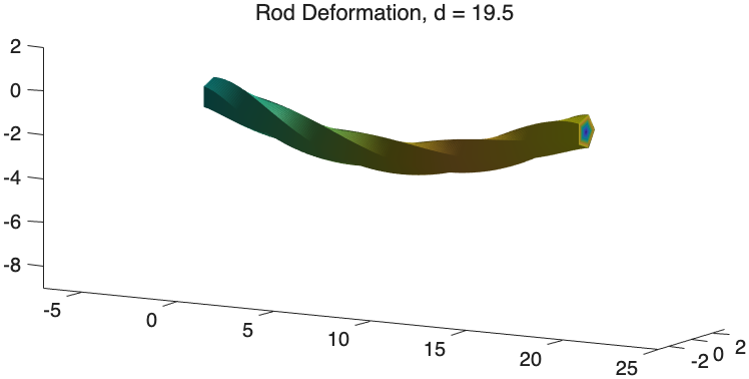}}
    \hfill
    \subfloat[$d=15\,\mathrm{m}$]{\includegraphics[width=0.31\textwidth]{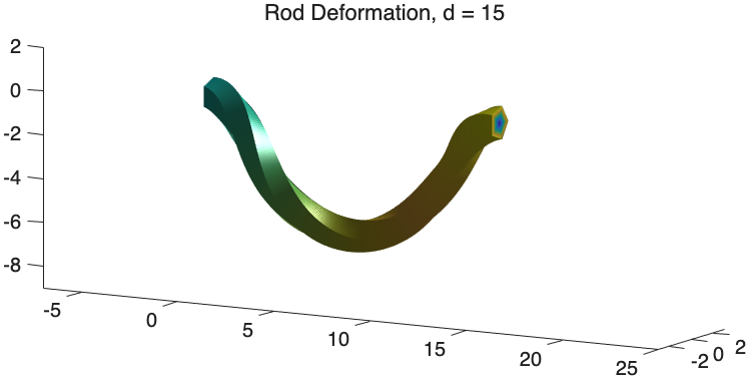}}
    \hfill
    \subfloat[$d=10\,\mathrm{m}$]{\includegraphics[width=0.31\textwidth]{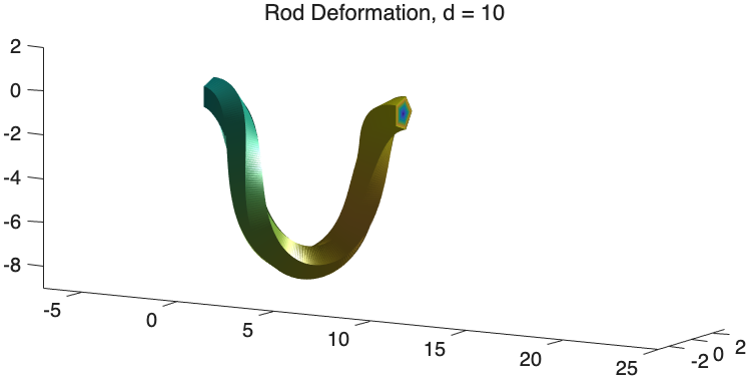}}\\[-0.2em]
    \subfloat[$d=5\,\mathrm{m}$]{\includegraphics[width=0.31\textwidth]{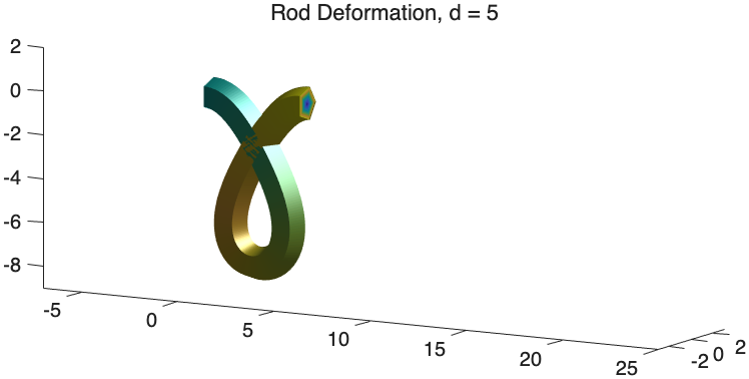}}
    \hfill
    \subfloat[$d=0\,\mathrm{m}$]{\includegraphics[width=0.31\textwidth]{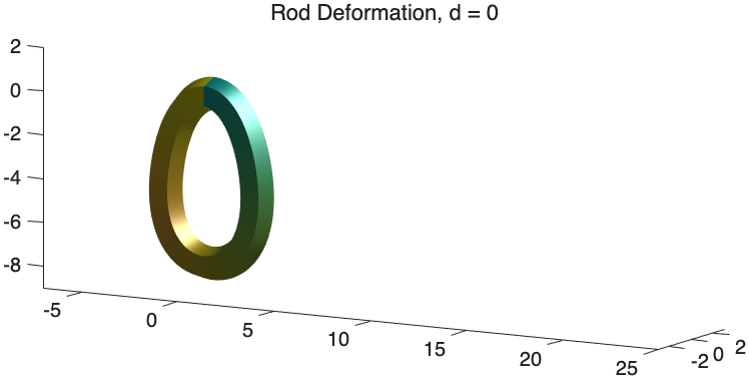}}
    \hfill
    \subfloat[$d=-5\,\mathrm{m}$]{\includegraphics[width=0.31\textwidth]{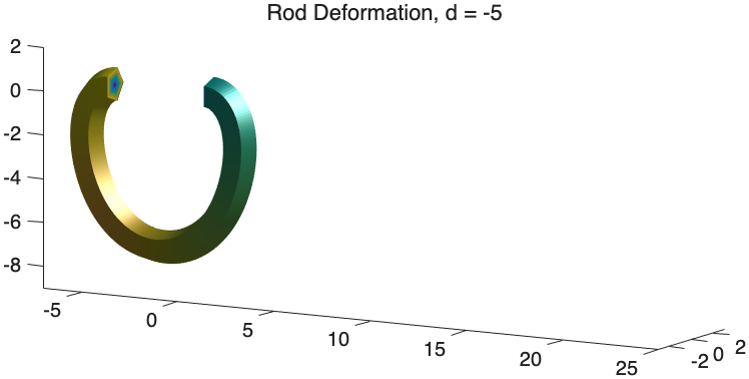}}
	\caption{The computed configurations for \(d\) ranging from \(19.5\,\mathrm{m}\) to \(-5\,\mathrm{m}\).}
    \label{fig:torsion_ranging}
\end{figure}

The configurations computed as  \( d \) decreases from \( 19.5 \ \mathrm{m} \) to \( -5 \ \mathrm{m} \) in decrements of \( 0.5 \ \mathrm{m} \) are presented in Figure \ref{fig:torsion_ranging}. As shown in Figure~\ref{fig:torsion_ranging}, decreasing \(d\) brings the endpoints together along the prescribed axis; they coincide at \(d=0\), and their axial ordering is reversed for \(d<0\). Under the prescribed boundary conditions, the rod undergoes substantial deformation out of its initial horizontal plane and develops a loop-like configuration as \(d\) approaches zero.

\begin{figure}[h]
	\centering
	\subfloat[Trust-region iterations per configuration.\label{fig:SO3_iter}]{\includegraphics[width=0.42\textwidth]{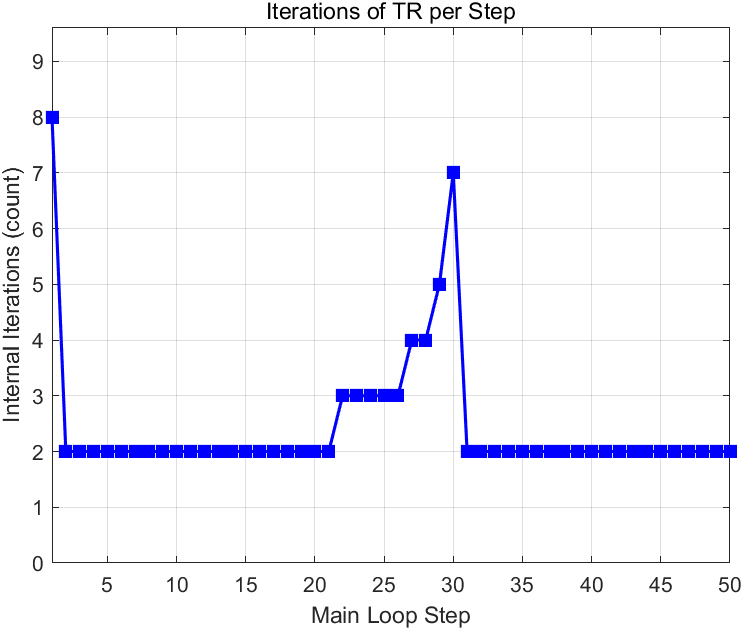}}
    \hfill
    \subfloat[Execution time for each configuration.\label{fig:SO3_time}]{\includegraphics[width=0.42\textwidth]{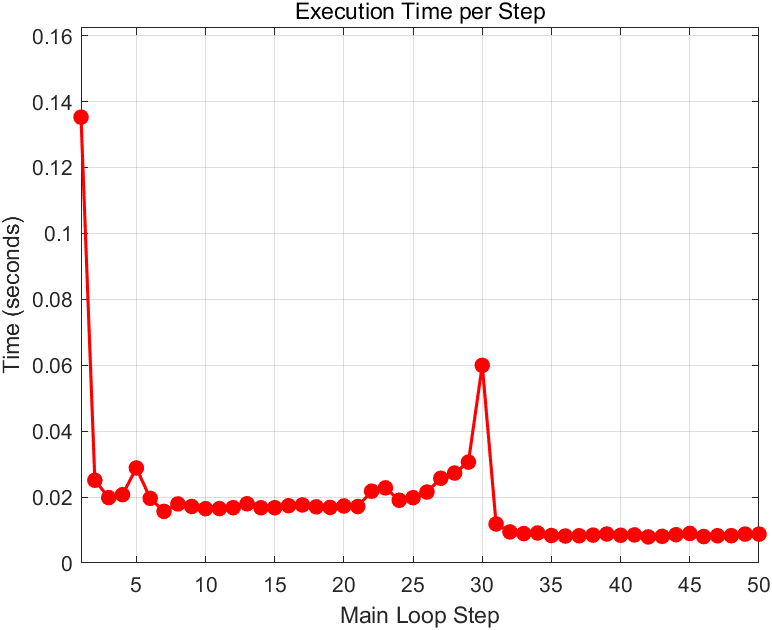}}
	\caption{Iteration statistics and computational cost for the torsion case.}
    \label{fig:iteration_stats}
\end{figure}

The computational performance of the numerical method is summarized in Figure~\ref{fig:iteration_stats}, which displays the number of trust-region iterations and the execution time required per continuation step. Figure~\ref{fig:iteration_stats} shows that the algorithm typically requires two iterations per step. The first continuation step requires eight trust-region iterations and approximately \(0.135\,\mathrm{s}\), whereas subsequent steps benefit from the converged solutions at the preceding steps. The brief increase in iterations, up to 7, and computation time, up to \(0.06 \ \mathrm{s}\), near step 30 corresponds to the onset of loop formation at \( d = 5 \ \mathrm{m} \). This transition is consistent with a twist--writhe exchange and pronounced geometric nonlinearity. Despite this large deformation, the maximum execution time remains below \(0.15 \ \mathrm{s}\) and is typically below \(0.03 \ \mathrm{s}\), indicating robust and efficient behavior in this continuation experiment.

%\newpage

\section{Conclusions}\label{sec:conclusions}

In this paper, we specify the theoretical foundations in \cite{song2026optimization1} for large-displacement equilibria of inextensible elastic rods, and derive a specific Riemannian trust-region method in matrix form. Our algorithmic design inherits the theoretical assertions in \cite{song2026optimization1}, including the affine-transversal structures of the submanifold, the projection and retraction operators, the ambient metric information, and the projection-induced metric. The algorithm is applied to cantilever and clamped–clamped rod benchmarks for the torsion-free dead-load problem, as well as to illustrative extensions involving nonconservative loading, dynamical problems, and torsional effects. The numerical results agree closely with the analytical cantilever solution and produce physically realistic rod configurations across the tested regimes. Moreover, the algorithm is highly parallelizable, efficient, and robust in the reported computations. Indeed, superlinear decay of the projection-induced gradient norm, very fast numerical performance on the scale of millisecond CPU times, and robust numerical behavior under mesh refinement are observed. These results thus validate the advantages of the theoretical framework in \cite{song2026optimization1} for the tested rod problems.

We advocate that, to design an algorithm for an optimization problem on an affine-transversal Hilbert submanifold, it is more preferable to begin by investigating the geometric and analytic properties of the underlying submanifold before spatial discretization, and then to carry on these properties consistently through the discretization and algebraic implementation to eventually realize a concrete algorithm.

\apptocmd{\thebibliography}{%
    \setlength{\itemsep}{-1pt}%
}{}{}
\bibliographystyle{siamplainmc}
{\small
\bibliography{reference.bib}
}

\end{document}